\documentclass[11pt]{amsart}

\usepackage[a4paper,left=33mm,right=33mm,top=32mm,bottom=30mm]{geometry}
\usepackage{amsmath,amssymb,mathrsfs}
\usepackage{tikz-cd}
\usetikzlibrary{positioning,fit,backgrounds,calc}
\usepackage{xcolor}
\definecolor{linkblue}{RGB}{38,68,105}
\definecolor{citegreen}{RGB}{45,88,68}
\usepackage[colorlinks=true,linkcolor=linkblue,citecolor=citegreen,urlcolor=linkblue,pdfborder={0 0 0}]{hyperref}
\newtheorem{theorem}{Theorem}[section]
\newtheorem{proposition}[theorem]{Proposition}
\newtheorem{lemma}[theorem]{Lemma}

\theoremstyle{definition}
\newtheorem{definition}[theorem]{Definition}
\newtheorem{remark}[theorem]{Remark}
\theoremstyle{plain}
\newtheorem{maintheorem}{Theorem}

\numberwithin{equation}{section}

\newcommand{\Q}{\mathbb Q}
\newcommand{\R}{\mathbb R}
\newcommand{\C}{\mathbb C}
\newcommand{\Z}{\mathbb Z}
\newcommand{\MHM}{\operatorname{MHM}}
\newcommand{\IC}{\operatorname{IC}}
\newcommand{\Pol}{\operatorname{Pol}}
\newcommand{\MHT}{\operatorname{MHT}}
\newcommand{\MHC}{\operatorname{MHC}}
\newcommand{\Gr}{\operatorname{Gr}}
\newcommand{\im}{\operatorname{im}}
\newcommand{\Hom}{\operatorname{Hom}}
\newcommand{\ch}{\operatorname{ch}}
\newcommand{\td}{\operatorname{td}}
\newcommand{\id}{\operatorname{id}}
\newcommand{\KU}{\operatorname{KU}}
\newcommand{\Ind}{\operatorname{Ind}}
\newcommand{\Inv}{\operatorname{Inv}}
\newcommand{\DR}{\operatorname{DR}}
\newcommand{\For}{\operatorname{For}}
\newcommand{\Spec}{\operatorname{Spec}}
\newcommand{\Cone}{\operatorname{Cone}}
\newcommand{\fib}{\operatorname{fib}}

\title{Hirzebruch classes and $L$-classes of mixed Hodge modules}

\author{Sheng Tan}

\address{School of Mathematical Sciences, Capital Normal University, Beijing 100048, China}
\email{tansheng2018@outlook.com}

\thanks{This work is supported by NSFC (Grant No.~12601116) and BJNSF (Grant No.~1264052).}

\date{}



\begin{document}

\begin{abstract}
Let $X$ be a proper complex algebraic variety. We prove the identity $\operatorname{MHT}_{1,*}=L_*\circ\operatorname{Pol}$ on the Grothendieck group of mixed Hodge modules on $X$, where $\operatorname{MHT}_{1,*}$ denotes the normalized Hirzebruch transformation at $y=1$ and $\operatorname{Pol}$ the signed real polarization homomorphism. In particular, if $X$ is of pure dimension, we obtain the Brasselet--Sch\"urmann--Yokura equality $IT_{1,*}(X)=L_*(X)$. By induction on the dimension of the support, we reduce the proof to intermediate extensions of polarized variations of Hodge structure across a simple normal crossing divisor on a smooth projective variety. Using root stacks, we express the Hodge--Chern class of such an extension in terms of the images of products of logarithmic residues, taking into account their induced Hodge filtrations and the characters of the root groups. The same residue images occur in an equivariant signature formula which we derive by means of a self-dual Rees deformation of the intersection complex. In odd weight, we compare the two classes on framed fibers that detect rational homology and treat the remaining degree by taking the product with $\mathbb P^2$. A smooth Kodaira fibration then reduces the case of even weight to that of odd weight.
\end{abstract}

\maketitle

\tableofcontents


\section{Introduction}\label{sec:intro}

Let $X$ be a compact complex veriety. By the Hirzebruch--Riemann--Roch theorem \cite{Hir66}, a characteristic number can be expressed in terms of Hodge numbers by Hirzebruch's $\chi_y$-genus 
\[
\chi_y(X)=\sum_{a,b}(-1)^b h^{a,b}(X)y^a
=\int_X T_y^*(TX)\cap[X].
\]
Here, $h^{a,b}(X) = \dim H^b(X,\Omega_X^a)$, and the normalized Hirzebruch class $T_y^*$ is the multiplicative characteristic class associated with the power series
\[
Q_y(x)=\frac{x(1+y)}{1-e^{-x(1+y)}}-xy.
\]
At $y=-1,0,1$, this class specializes to the total Chern class, the Todd class, and the Thom--Hirzebruch $L$-class, respectively. The corresponding genera are the topological Euler characteristic, the holomorphic Euler characteristic, and the signature (taken to be zero in odd complex dimension). Since $T_1^*(TX)=L(TX)$, the last specialization recovers the Hodge index theorem, which expresses the signature of the middle cohomology pairing in terms of Hodge numbers. For the normalization and the classical specializations, see \cite{BSY10,FP24}.

Brasselet, Sch\"urmann, and Yokura \cite{BSY10} extended Hirzebruch classes to singular varieties by means of the motivic Hirzebruch transformation
\[
T_{y,*}:K_0(\mathrm{var}/X)\to H_{2*}^{\mathrm{BM}}(X;\Q)[y],
\]
where $K_0(\mathrm{var}/X)$ is the relative Grothendieck group of complex algebraic varieties over $X$, generated by classes of morphisms $[f:Y\to X]$ modulo the additivity relations for closed subvarieties and their open complements. This transformation commutes with proper pushforward and satisfies $T_{y,*}([\id_X])=T_y^*(TX)\cap[X]$ when $X$ is smooth.

To allow for nonconstant coefficients, we work in Saito's category $\MHM(X)$ of algebraic graded polarizable rational mixed Hodge modules \cite{Saito88,Saito90}. The Hodge--Chern transformation $\MHC_y$ records, in the Grothendieck group of coherent sheaves, the classes of the graded pieces of the filtered de Rham complex. Composing with the normalized Todd transformation, we obtain the Hirzebruch transformation $\MHT_{y,*}$ on $K_0(\MHM(X))$ \cite{BFM75,Sch11}. The two constructions are related by the Hodge realization
\[
\chi_{\mathrm{Hdg}}:K_0(\mathrm{var}/X)\to K_0(\MHM(X)),\qquad [f:Y\to X]\mapsto[f_!\Q_Y^H],
\]
where $\Q_Y^H$ denotes the constant Hodge complex \cite[Corollary~4.10]{Sch11}. After extending the coefficients in the target to $\Q[y,y^{-1},(1+y)^{-1}]$, we have $T_{y,*}=\MHT_{y,*}\circ\chi_{\mathrm{Hdg}}$ \cite{BSY10,Sch11}.

At $y=1$ the distinction between constant and intersection coefficients is essential. If $X$ has pure dimension $n$, write
\[
T_{y,*}(X)=\MHT_{y,*}([\Q_X^H]),\qquad
IT_{y,*}(X)=\MHT_{y,*}([\IC_X^H[-n]]).
\]
The first is the motivic Hirzebruch class of $X$, and the second uses the Hodge structure on intersection cohomology. The Goresky--MacPherson homology class $L_*(X)$ is defined by the self-duality of the intersection complex \cite[\S5.3]{GM80}. It is a special case of the $L$-class transformation for constructible complexes with nondegenerate pairings \cite{CS91}. The natural class to compare with $L_*(X)$ is therefore $IT_{1,*}(X)$. In fact, $T_{1,*}(X)$ can differ from $L_*(X)$ even when the ordinary and intersection cohomology groups agree globally \cite{FPS26}.

For proper $X$, the Hodge index theorem for intersection cohomology implies that $IT_{1,*}(X)$ and $L_*(X)$ have the same degree. It remains to compare their positive-dimensional components, which vanish under pushforward to a point. The Brasselet--Sch\"urmann--Yokura conjecture asserts the equality
\[
IT_{1,*}(X)=L_*(X)
\]
for every proper pure-dimensional complex algebraic variety. For the relation with the original conjecture for rational homology manifolds, see \cite[Remark~5.4]{BSY10}. The intersection cohomology formulation for projective varieties also appears in \cite[Remark~4.5]{CMS08}. The passage from genera to homology classes is discussed in \cite{AMS25}.


\subsection{Main theorem}

Polarizations allow us to formulate the comparison for arbitrary mixed Hodge modules. Fern\'andez de Bobadilla, Pallar\'es, and Saito constructed a homomorphism
\[
\Pol:K_0(\MHM(X))\to\Omega_\R(X)
\]
which is compatible with proper direct image \cite[Theorem~3]{FPS25}. Here $\Omega_\R(X)$ is the cobordism group of real constructible complexes with nondegenerate symmetric or skew-symmetric pairings. If $P$ is a pure Hodge module of weight $W$ with polarization $S_P$, then $\Pol([P])$ is represented by the underlying real perverse sheaf with pairing $\epsilon_WS_P$, where $\epsilon_W=(-1)^{W(W+1)/2}$. In the mixed case one sums over the graded pieces of the weight filtration. We follow the conventions for pairings and $L$-classes in \cite{AMS25}. 

The following is the main theorem in this paper. 

\begin{maintheorem}\label{thm:A}
For every proper complex algebraic variety $X$ and every $m\in K_0(\MHM(X))$,
\[
\MHT_{1,*}(m)=L_*\Pol(m)
\]
in $H_{2*}(X;\Q)$. In particular, if $X$ is pure-dimensional, then $IT_{1,*}(X)=L_*(X)$.
\end{maintheorem}

The second assertion follows by taking $m=[\IC_X^H[-\dim X]]$, resolving the Brasselet--Sch\"urmann--Yokura conjecture. On a rational homology manifold, $\IC_X^H[-\dim X]\simeq\Q_X^H$, so we recover the equality $T_{1,*}(X)=L_*(X)$ proved for projective rational homology manifolds in \cite{FP24} and for proper ones in \cite{FPS25}. The two transformations were known to agree on $\im\chi_{\mathrm{Hdg}}$ and, more generally, on the $K_0(\MHM(\mathrm{pt}))$-submodule it generates in $K_0(\MHM(X))$ \cite[Corollaries~4.2 and 4.11]{AMS25}. More generally, this agreement extends to all of $K_0(\MHM(X))$ by Theorem~\ref{thm:A}, resolving the question raised in the diagram of \cite[Introduction]{AMS25}: the following diagram commutes 
\[
\begin{tikzcd}[column sep=large,row sep=large]
K_0(\MHM(X)) \arrow[r,"\MHT_{y,*}"] \arrow[d,"\Pol"'] &
H_*(X)\otimes \Q[y^{\pm1}] \arrow[d,"{\operatorname{ev}_{y=1}}"] \\
\Omega_{\R}(X) \arrow[r,"L_*"'] &
H_*(X)\otimes \Q .
\end{tikzcd}
\]
Here $H_*(X)=H_{2*}(X;\Q)$. For an intermediate extension, we must therefore compare the Hirzebruch class defined by its Hodge filtration with the $L$-class defined by its polarization.

The conjecture was also known for finite quotients of smooth projective varieties \cite{CMSS12}, compact toric varieties, Schubert and matroid Schubert varieties, and compact algebraic surfaces and threefolds \cite{AMS25}. For irreducible Cohen--Macaulay subvarieties of a Grassmannian, Banagl, Sch\"urmann, and Wrazidlo used Gysin coherence to prove the equality after pushforward to the ambient space. For Schubert varieties this pushforward is injective, so the classes agree on the varieties themselves \cite{BSW26}. Aligholi \cite{Ali26,Ali26b} treated finite quotients under an equivariant $K$-theoretic hypothesis and proved that the conjecture is preserved under symmetric products of pure-dimensional projective varieties.


\subsection{Boundary monodromy and signatures}

Induction on the dimension of the support reduces the proof of Theorem~\ref{thm:A} to the following case. Let $Z$ be a smooth projective variety of complex dimension $n$, $D=\sum_{i=1}^mD_i$ a reduced simple normal crossing (SNC) divisor, and $j:U=Z\setminus D\hookrightarrow Z$ the inclusion. Let $\mathbb V$ be an admissible polarized variation of rational Hodge structure of integer weight $w$ on $U$ with quasi-unipotent boundary monodromy. Denote its unshifted Hodge complex by $\mathbb V^H$ and put
\[
M'=j_{!*}(\mathbb V^H[n])[-n].
\]

\begin{maintheorem}[Theorem~\ref{thm:SNC-final}]\label{thm:B}
For every such $(Z,D,\mathbb V)$ and every integer weight $w$,
\[
\MHT_{1,*}([M'])=L_*\Pol([M'])\quad\text{in }H_{2*}(Z;\Q).
\]
\end{maintheorem}

For variations on smooth compact varieties, the comparison in every weight follows from Atiyah--Meyer type formulas \cite{CLMS09,AMS25}. When the boundary monodromy is nontrivial, we must also account for the boundary terms of the intermediate extension. Locally, if the monodromies are unipotent with logarithms $N_1,\ldots,N_r$, the vertex indexed by $J$ in the normal diagram carries the image of $\prod_{j\in J}N_j$. The filtered de Rham complex involves the corresponding residue images, whereas the intersection pairing depends also on the attaching maps between strata.

We compare the two classes by evaluating them on transverse framed fibers. For the signature calculation, suppose that $w$ is \emph{odd} and put $Q=\epsilon_wS_{\mathbb V}$, where $S_{\mathbb V}$ is the polarization. Let $P$ be a closed oriented manifold of real dimension $2p$, with $p\geq3$ odd, and fix a smooth embedding $e=(f,g):P\hookrightarrow Z^{\mathrm{an}}\times S^{2b}$ with a complex framing of its normal bundle. Assume that $f$ is transverse to the boundary strata. Under these parity assumptions, the middle intersection pairing on $P$ induced by $Q$ is symmetric.

Choose the root orders, all at least two, so that the monodromies become unipotent on the cover. After enlarging $D$ to an SNC divisor $B$, we can present the resulting root stack as $[Y/H]$, with $Y$ smooth projective and $H$ a product of finite cyclic groups (Lemma~\ref{lem:finite-root-cover}). The variation extends across the auxiliary divisors, whose inertia groups act trivially on the coefficients. We require $f$ to be transverse to the enlarged boundary. On $P_Y=P\times_ZY$, let $C_J$ be the intersection of the pulled-back reduced root divisors indexed by a subset $J$ of the enlarged label set $I$, with $C_\varnothing=P_Y$. These manifolds carry the induced $H$-equivariant stable complex structures.

Write $\widetilde{\mathbb V}$ for the induced variation on the boundary complement of $P_Y$ and $I_J^{P_Y}$ for the pullback to $C_J$ of the image of the corresponding product of residues. With the shifted Hodge filtration $F_J$ of Definition~\ref{def:root-residue-classes}, put
\[
J_J^{P_Y}=\sum_a(-1)^a[\Gr_{F_J}^aI_J^{P_Y}]\in\KU_H^0(C_J).
\]
The class $[D_{\mathrm{sig},C_J}]$ is the signature class for the induced stable complex structure (Definition~\ref{def:signature-orientations}). We write $\Ind_H$ for the equivariant index and $\Inv_H$ for the multiplicity of the trivial representation. The equivariant signature $\operatorname{Sig}_H$ is the difference of the complexified positive and negative representations of the middle form.

\begin{maintheorem}[Theorem~\ref{thm:signature-formula}]\label{thm:C}
In the setup above, the form induced by $Q$ on the middle intersection cohomology of $P_Y$ with coefficients in $\widetilde{\mathbb V}_\R$ has equivariant signature
\begin{equation}\label{eq:intro-signature}
\operatorname{Sig}_H(P_Y,\widetilde{\mathbb V},Q)
=\sum_{J\subseteq I}(-1)^{|J|}\Ind_H\left(J_J^{P_Y}\cap[D_{\mathrm{sig},C_J}]\right)
\quad\text{in }R_\C(H)\otimes\Q.
\end{equation}
The signature of the middle intersection form on $P$ is
\[
\sigma_Q(P,f^*\mathbb V_\R)=\Inv_H\operatorname{Sig}_H(P_Y,\widetilde{\mathbb V},Q).
\]
\end{maintheorem}

Even when $P$ is not algebraic, the formula expresses its intersection signature in terms of the residue Hodge bundles. If all nilpotent residues vanish, only the term $J=\varnothing$ remains. In general, higher intersections contribute through the images of products of residues, with their full root-group actions.


\subsection{Filtered intersection complexes}

The residue images in Theorem~\ref{thm:C} also occur in the filtered de Rham complex of the intermediate extension. On a normal polydisk with unipotent monodromy, write $(\mathcal E,\nabla,F)$ for the Deligne extension and $R_i$ for its nilpotent residues. On $D_J=\bigcap_{j\in J}D_j$, put
\[
I_J=\im\left(\prod_{j\in J}R_j\right),\qquad F_J^aI_J=I_J\cap F^{a-|J|}(\mathcal E|_{D_J}).
\]
For $J=\varnothing$, the image is $\mathcal E$. The residue images and their Hodge graded pieces are locally free (Lemma~\ref{lem:residue-bundles}). Let $\mathcal K$ be the complex of logarithmic forms whose iterated residues along each $D_J$ have coefficients in $I_J$. We equip it with the induced Hodge filtration of Definition~\ref{def:filtered-residue-complex}. Write $\mathcal M$ for the filtered left $\mathcal D$-module underlying the intermediate extension and $\DR_0$ for its unshifted de Rham complex.

For quasi-unipotent monodromy, choose the root stack $\rho:\mathcal R\to Z$ of $(Z,D)$ so that the monodromies become unipotent after pullback. Write $d_J:\mathcal R_J\hookrightarrow\mathcal R$ for the inclusions of the root-divisor intersections and $I_J,F_J$ for the corresponding residue images and filtrations. Put $J_{J,y}=\sum_a(-y)^a[\Gr_{F_J}^aI_J]$ and $\lambda_y(E)=\sum_k[\Lambda^kE]y^k$.

\begin{maintheorem}\label{thm:D}
\begin{enumerate}
\item On a normal polydisk with unipotent monodromy, the meromorphic inclusion $\mathcal K\to\DR_0(\mathcal M)$ induces quasi-isomorphisms
\[
\Gr_F^a\mathcal K\simeq\Gr_F^a\DR_0(\mathcal M),\qquad a\in\Z.
\]
\item For quasi-unipotent boundary monodromy, the Hodge--Chern class is
\begin{equation}\label{eq:intro-coherent}
\MHC_y([M'])=\rho_*\sum_{J\subseteq[m]}(-1)^{|J|}d_{J*}\left(J_{J,y}\lambda_y\Omega^1_{\mathcal R_J}\right)
\end{equation}
in $G_0(Z)[y,y^{-1}]$, independently of the allowed root orders.
\end{enumerate}
\end{maintheorem}

The local comparison descends from the root charts. In each form degree, the successive quotients of the residue filtration consist of ordinary forms on the intersections with coefficients in $I_J$ equipped with the shifted filtration $F_J$ (Propositions~\ref{prop:filtered-IC}, \ref{prop:root-graded}, and~\ref{prop:residue-layers}). Taking alternating sums proves \eqref{eq:intro-coherent}. In Section~\ref{sec:hodge} we also express the class on the ordinary intersections, keeping track of conormal twists and root characters before taking invariants, and deduce the formula for the normalized Hirzebruch class at $y=1$ (Theorem~\ref{thm:ordinary-formula}). In particular, the same residue images occur in \eqref{eq:intro-coherent} and \eqref{eq:intro-signature}.


\subsection{Self-dual Rees deformations}

To pass from coherent $K$-theory to signatures, we also need the pairings on the normal coefficients. In odd weight, consider $\mathcal P=\IC'_{P_Y}(\widetilde{\mathbb V}_\R)[p]$ with its Verdier pairing. We apply the Rees construction for compatible filtrations (cf.~\cite[Chapter~15]{SSMHM}) to its monodromy filtrations in the perverse heart. For nested sets of normal labels, the centered filtrations of the corresponding sums of logarithms are compatible. The pairing extends to the Rees family since each filtration satisfies $W_a^\perp=W_{-a-1}$. Both arrows in each normal direction entering a given sum lower the filtration degree, so their Rees matrices are divisible by the corresponding parameter. We choose a finite open cover whose indices form a chain on every nonempty intersection, with all active normal labels in the smallest member. Thus all active arrows vanish whenever one of the parameters is zero.

\begin{maintheorem}[Theorem~\ref{thm:global-paired-family}]\label{thm:E}
Along the parameter paths of Definition~\ref{def:rees-path}, the Rees families on the intersections of this cover form an $H$-equivariant homotopy-coherent \v{C}ech diagram of constructible complexes with perfect symmetric Verdier pairings. At $\boldsymbol t=\mathbf1$, they recover $\mathcal P$ with its original pairing and transport. On a face with a zero parameter over the corresponding open set $O$, they split as an orthogonal direct sum
\[
\bigoplus_J(i_{J,O})_*\bigl(V_J[p-|J|]\bigr),\qquad i_{J,O}:C_J\cap O\hookrightarrow O,
\]
where $J$ ranges over the active supports and each $V_J$ is a flat real coefficient bundle on $C_J\cap O$. The transition maps preserve the labelled summands and their pairings.
\end{maintheorem}

Throughout the deformation, the comparison maps respect the localization diagrams, including stalks, costalks, and attaching homotopies. Compatibility with restrictions and higher compositions on the cover (Theorem~\ref{thm:global-paired-family}) allows us to use the local splittings in equivariant $K$-homology.

We compute the signed classes of the specialized coefficients using the Hodge filtrations on the residue images. By truncating the logarithmic heights, we construct smooth $H$-equivariant real forms $E_{h,J}$ of $I_J^{P_Y}$ on which $F_J$ defines fiberwise polarized Hodge structures of weight $w+|J|$. For the pairing $s_J$ induced by the normal trace, we obtain
\[
\beta_H(E_{h,J},s_J)=(-1)^{|J|}J_J^{P_Y}\quad\text{in }\KU_H^0(C_J).
\]
Here $\beta_H$ denotes the signed class of Definition~\ref{def:signature-orientations}. Via the local isometries of Theorem~\ref{thm:global-paired-family}, this formula computes the signed classes of the specialized flat coefficients (see also Lemma~\ref{lem:polarized-images} and Proposition~\ref{prop:hodge-cap}).

To deduce Theorem~\ref{thm:C} from the splitting in Theorem~\ref{thm:E}, we apply the comparison between real $L$-theory and complex $K$-theory \cite{LNS23} to equivariant constructible complexes. Comparing the geometric and signature orientations near the fixed point sets, we obtain the equivariant signature as a sum of indices on the supports $C_J$ with the signed coefficients computed above.


\begin{figure}[t]
\centering

\definecolor{flowviolet}{RGB}{112,48,116}
\definecolor{flowvioletfill}{RGB}{250,246,250}
\definecolor{flowblue}{RGB}{63,137,165}
\definecolor{flowbluefill}{RGB}{245,250,252}
\definecolor{flowgold}{RGB}{205,121,22}
\definecolor{flowgoldfill}{RGB}{255,252,225}
\definecolor{flowpanel}{RGB}{247,247,247}

\begin{tikzpicture}[
    >=Latex,
    flow/.style={->,draw=gray!75,line width=.6pt,shorten <=1pt,shorten >=1pt},
    box/.style={rounded corners=3pt,line width=.7pt,align=center,font=\footnotesize,
        inner xsep=4pt,inner ysep=4pt,minimum width=5.7cm,minimum height=1.15cm,
        execute at begin node=\strut,execute at end node=\strut},
    violetbox/.style={box,draw=flowviolet,fill=flowvioletfill},
    bluebox/.style={box,draw=flowblue,fill=flowbluefill},
    mainbox/.style={box,draw=flowgold,fill=flowgoldfill,line width=.95pt,
        font=\small,minimum width=8.8cm,minimum height=1.65cm}
]

\node[violetbox] (D) at (-3.3,0)
    {\hyperref[thm:D]{\textbf{Theorem~\ref*{thm:D}}}\\[1pt]Residue formula for $\MHC_y([M'])$};
\node[violetbox] (E) at (3.3,0)
    {\hyperref[thm:E]{\textbf{Theorem~\ref*{thm:E}}}\\[1pt]Self-dual Rees deformation};
\node[bluebox,below=5.5mm of D] (G)
    {\hyperref[lem:gysin-square]{\textbf{Gysin pullback} (Lemma~\ref*{lem:gysin-square})}\\[1pt]
    Indices on the intersections $C_J$};
\node[violetbox,below=5.5mm of E] (C)
    {\hyperref[thm:C]{\textbf{Theorem~\ref*{thm:C}}}\\[1pt]Equivariant signature formula};

\coordinate (top) at ($(G.south)!0.5!(C.south)$);
\node[bluebox,below=8mm of top,minimum width=12.3cm,minimum height=1.6cm] (F)
    {\textbf{Comparison on framed fibers} (\hyperref[prop:odd-high]{Proposition~\ref*{prop:odd-high}})\quad ($w$ and $p$ odd, $p\geq3$)\\[3pt]
    $m_v\langle\MHT_{1,2q}([M']),v\rangle
    \mathrel{\hyperref[prop:hodge-signature-test]{=}}
    \sigma_Q(P,f^*\mathbb V_\R)
    \mathrel{\hyperref[lem:framed-detection]{=}}
    m_v\langle(L_*\Pol([M']))_{2q},v\rangle$};

\node[bluebox,anchor=north,yshift=-5.5mm,minimum height=1.56cm] (odd) at (G |- F.south)
    {\textbf{Odd weights}\\[1pt]
    Duality for even $p$ (\hyperref[lem:parity]{Lemma~\ref*{lem:parity}})\\[1pt]
    $p=1$ via $Z\times\mathbb P^2$ (\hyperref[lem:projective-plane]{Lemma~\ref*{lem:projective-plane}})};
\node[bluebox,anchor=north,yshift=-5.5mm,minimum height=1.56cm] (even) at (C |- F.south)
    {\textbf{Even weights} (\hyperref[thm:SNC-final]{Theorem~\ref*{thm:SNC-final}})\\[1pt]
    Kodaira fibration $h$ (\hyperref[lem:Kodaira]{Lemma~\ref*{lem:Kodaira}})\\[1pt]
    $\mathbb V\boxtimes R^1h_*\Q$ has odd weight};

\coordinate (bottom) at ($(odd.south)!0.5!(even.south)$);
\node[mainbox,below=8mm of bottom] (B)
    {\hyperref[thm:B]{\textbf{THEOREM~\ref*{thm:B}}}\\[1pt]Smooth projective pairs with SNC boundary\\[1pt]
    $\MHT_{1,*}([M'])=L_*\Pol([M'])$};
\node[bluebox,below=5.5mm of B,minimum width=7.7cm,minimum height=1.56cm] (S)
    {\textbf{Induction on the dimension of the support}\\[1pt]
    Projective modification (\hyperref[lem:projective-representative]{Lemma~\ref*{lem:projective-representative}})\\[1pt]
    Localization on the boundary \eqref{eq:boundary-correction}--\eqref{eq:delta-induction}};
\node[mainbox,below=5.5mm of S] (A)
    {\hyperref[thm:A]{\textbf{THEOREM~\ref*{thm:A}}}\\[1pt]$X$ proper,\quad $m\in K_0(\MHM(X))$\\[1pt]
    $\MHT_{1,*}(m)=L_*\Pol(m)$};

\foreach \src/\dst in {D/G,E/C,odd/even,B/S,S/A}
    \draw[flow] (\src) -- (\dst);
\draw[flow] (odd.north |- F.south) -- (odd.north);
\foreach \leftbox/\rightbox/\target in {G/C/F,odd/even/B}{
    \coordinate (join) at ([yshift=4.5mm]\target.north);
    \draw[gray!75,line width=.6pt,rounded corners=2pt]
        (\leftbox.south) |- (join) -| (\rightbox.south);
    \draw[flow] (join) -- (\target.north);
}

\begin{scope}[on background layer]
    \node[fill=flowpanel,rounded corners=6pt,inner sep=4mm,
          fit=(D)(E)(G)(C)(F)(odd)(even)(B)(S)(A)] {};
\end{scope}
\end{tikzpicture}
\caption{Outline of the proof of Theorem~\ref{thm:A}.}
\label{fig:proof-overview}
\end{figure}
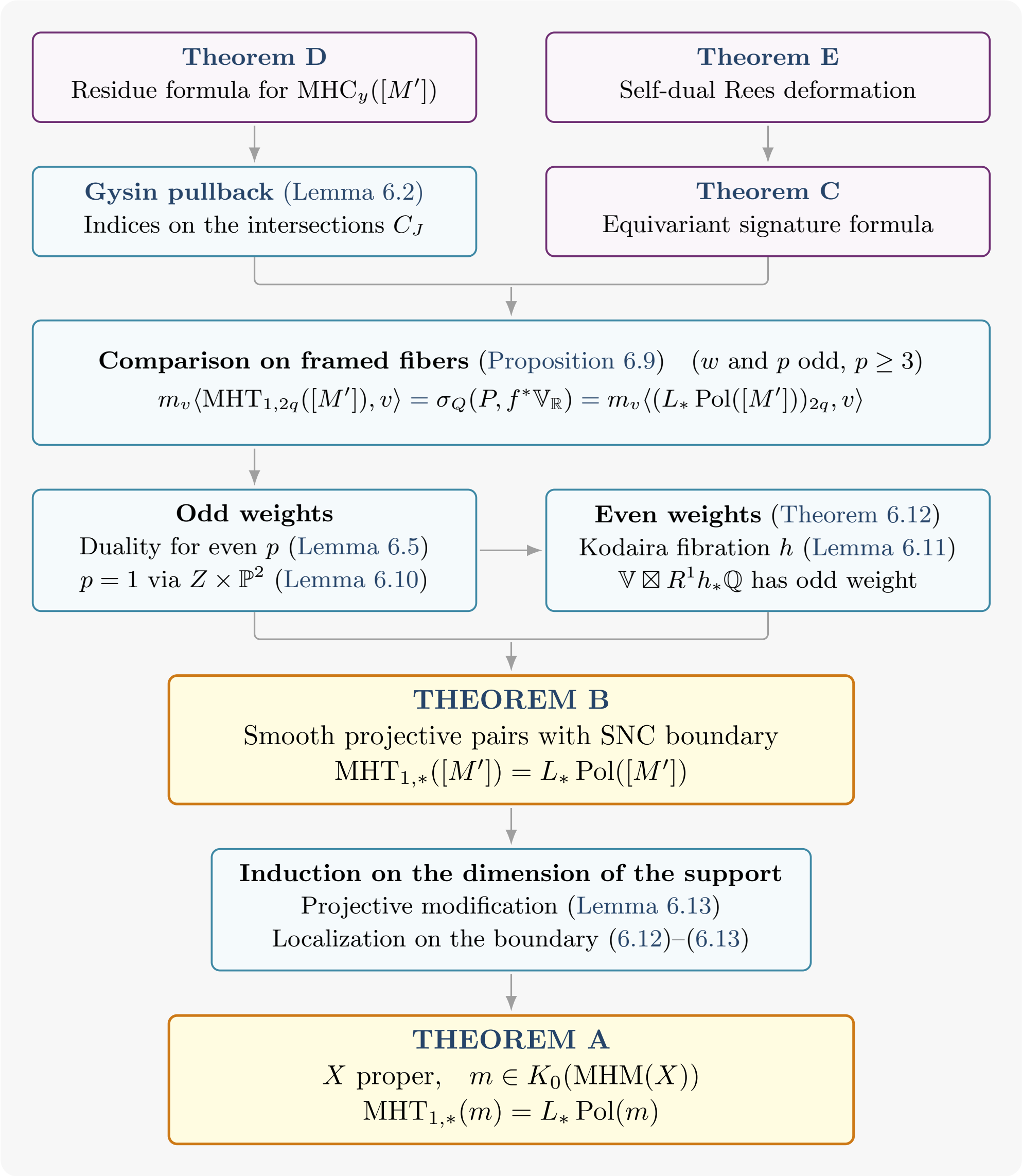

\subsection{Outline of the proof}

The main steps in the proof of Theorem~\ref{thm:A} are illustrated in Figure~\ref{fig:proof-overview}. Suppose that $w$ is odd and fix $v\in H^{2q}(Z;\Q)$ with $p=n-q\geq3$ odd. Using stable rational cohomotopy, we choose a transverse framed fiber $P$ and a nonzero integer $m_v$. Combining Theorems~\ref{thm:C} and~\ref{thm:D} with the Gysin formula, we obtain
\[
m_v\left\langle\MHT_{1,2q}([M']),v\right\rangle
=\sigma_Q(P,f^*\mathbb V_\R)
=m_v\left\langle(L_*\Pol([M']))_{2q},v\right\rangle.
\]
The second equality uses the restricted intersection pairing with the signs prescribed by the definition of the $L$-class. When $w$ is odd, the components with even $p$ vanish by duality. The product with $\mathbb P^2$, followed by pushforward along the projection, settles the remaining case $p=1$. To treat even $w$, we take the exterior product with the weight-one variation $K=R^1h_*\Q$ of a smooth Kodaira fibration $h:T\to B$ chosen so that $\chi_1([R\Gamma(B,K^H[1])])=48$ (Lemma~\ref{lem:Kodaira}). Pushing the odd-weight comparison on $Z\times B$ forward to $Z$ and dividing by $48$, we obtain Theorem~\ref{thm:B} in even weight.

Finally, a pure Hodge module with irreducible strict support agrees generically with the direct image of an intermediate extension on a smooth projective modification with SNC boundary. The comparison holds for this direct image by Theorem~\ref{thm:B} and proper covariance. By localization, the difference of the two classes comes from the Grothendieck group of mixed Hodge modules on a support of smaller dimension. Induction and additivity along the weight filtration complete the proof of Theorem~\ref{thm:A}.

The paper is organized as follows. We fix our conventions in Section~\ref{sec:preliminaries} and establish the filtered comparison in Section~\ref{sec:hodge}. In Sections~\ref{sec:paired} and~\ref{sec:equiv} we construct the Rees deformation and prove the equivariant signature formula, respectively. We finish the proof of the main theorem in Section~\ref{sec:completion}. The appendix treats some technical lemmas on holonomy comparisons and homotopy transfer.

\subsection*{AI disclosure}

The author used ChatGPT 6 (OpenAI) to assist in developing and checking parts of the proofs, reviewing the relevant literature, and revising the early manuscript. The author takes full responsibility for the mathematical content and the exposition of this paper.


\section{Preliminaries}\label{sec:preliminaries}

Throughout the paper, all varieties are separated schemes of finite type over $\C$. Homology is taken with rational coefficients unless otherwise specified. We denote Borel--Moore homology by $H_*^{\mathrm{BM}}$. For a proper variety $X$, it agrees with ordinary homology, and we write $H_{2*}(X;\Q)=\bigoplus_qH_{2q}(X;\Q)$. We use the natural complex orientations of complex normal bundles. When several normal directions occur, we order them according to the divisor labels.


\subsection{Mixed Hodge modules}

For a complex algebraic variety $X$, let $\MHM(X)$ be the abelian category of algebraic graded polarizable rational mixed Hodge modules, and let $D^b\MHM(X)$ be its bounded derived category. The rational realization functor
\[
\operatorname{rat}:\MHM(X)\to\operatorname{Perv}(X;\Q)
\]
is exact and faithful, where $\operatorname{Perv}(X;\Q)$ is the category of algebraically constructible rational perverse sheaves on the analytic space of $X$. The derived realization functor is compatible with the six operations \cite[\S4]{Saito90}. We use $\mathbb D$ for both Verdier duality and Hodge-module duality, and a subscript $\R$ for extension of scalars from $\Q$ to $\R$.

Let $X$ be a smooth variety and $M\in\MHM(X)$. Write $(\mathcal M,F_\bullet\mathcal M)$ for its underlying regular holonomic left $\mathcal D_X$-module with a good increasing Hodge filtration, $K_\Q=\operatorname{rat}(M)$ for its rational perverse sheaf, and $W_\bullet M$ for its finite increasing weight filtration. The rational structure of $M$ gives an isomorphism
\[
\alpha_M:\DR(\mathcal M^{\mathrm{an}})\xrightarrow{\sim}K_\Q\otimes_\Q\C,
\]
where $\DR$ is the de Rham functor.
For a singular variety $X$, mixed Hodge modules are defined using local closed embeddings into smooth varieties, and the resulting category is independent of the chosen embeddings \cite[\S2.1 and \S4.1]{Saito90}.

Let $Z\subseteq X$ be an irreducible subvariety of dimension $d$. A polarizable variation $\mathbb V$ of weight $w$ on a smooth dense open subset of $Z$, with quasi-unipotent monodromy at infinity, determines a unique polarizable pure Hodge module on $X$ of weight $w+d$ with strict support $Z$ \cite[Theorem~3.21]{Saito90}. Its rational realization is the intersection complex of the underlying local system. Every polarizable pure Hodge module decomposes into such modules, while mixed Hodge modules have finite weight filtrations with pure graded pieces.

For $A\in D^b\MHM(X)$, its class in the Grothendieck group $K_0(\MHM(X))$ is
\[
[A]=\sum_j(-1)^j[\mathcal H^j(A)]\in K_0(\MHM(X)),
\]
where $\mathcal H^j(A)$ is the $j$th cohomology object in $\MHM(X)$, whose rational realization is the $j$th perverse cohomology of $\operatorname{rat}(A)$. We write $\Q_X^H$ for the constant Hodge complex, whose rational realization is $\Q_X$. By Saito's comparison theorem (see \cite[Remark~4.8(1)]{Sch11}), the mixed Hodge structure on $H^k(X;\Q)$ induced by $\Q_X^H$ agrees with the one constructed by Deligne \cite{Deligne71,Deligne74}.

\begin{definition}\label{def:hodge-intermediate}
Let $U$ be smooth of dimension $n$ and let $\mathbb V$ be an admissible polarizable rational variation of pure Hodge structure of weight $w$ on $U$. We write $\mathbb V^H\in D^b\MHM(U)$ for the corresponding object, so that $\mathbb V^H[n]$ is a pure Hodge module of weight $n+w$. If $j:U\hookrightarrow X$ is the inclusion of a smooth dense open subset of a pure $n$-dimensional variety and the variation has quasi-unipotent local monodromy at infinity, then
\[
\IC_X^H(\mathbb V)=j_{!*}(\mathbb V^H[n])
\]
is its perverse intermediate extension \cite[Theorem~3.21]{Saito90}. On an irreducible support this is the unique pure Hodge module with that strict support and generic variation. For the constant variation we write $\IC_X^H$. Thus $\IC_X^H[-n]\simeq\Q_X^H$ when $X$ is smooth. 
\end{definition}

\begin{remark}
    We distinguish the weight $w$ on the coefficient from weight $W=n+w$ on the module throughout.
\end{remark}

\begin{remark}
    For a cochain complex $K$, we use the shift convention $K[n]^j=K^{j+n}$ and $d_{K[n]}=(-1)^nd_K$. We use the natural isomorphism $K[n]\otimes K[n]\simeq(K\otimes K)[2n]$, with sign $(-1)^{n(d-n)}$ when the first factor has original degree $d$. For a cochain map $u:A\to B$, we use
    \begin{equation}\label{eq:prelim-cone}
    \Cone(u)^j=B^j\oplus A^{j+1},\quad d_{\Cone(u)}=\begin{pmatrix}d_B&u\\0&-d_A\end{pmatrix},\quad\fib(u)=\Cone(u)[-1].
    \end{equation}
    Cohomological shifts do not change Tate twists. The Tate Hodge structure $\Q(t)$ has type $(-t,-t)$, and we fix the convention for its real line using the complex orientation.
\end{remark}

\begin{definition}\label{def:de-rham-normalization}
Let $X$ be a smooth variety of dimension $n$, and let $\mathcal D_X$ be the sheaf of algebraic differential operators with its increasing order filtration $F_a\mathcal D_X$. For a filtered left $\mathcal D_X$-module $(\mathcal M,F_\bullet)$, its unshifted de Rham complex is
\[
\DR_0(\mathcal M)=\left[\mathcal M\xrightarrow{d^0}\mathcal M\otimes\Omega_X^1\xrightarrow{d^1}\cdots\xrightarrow{d^{n-1}}\mathcal M\otimes\Omega_X^n\right],
\]
concentrated in degrees $0,\ldots,n$. In local coordinates $x_1,\ldots,x_n$, the differential is given by
\[
d^k(m\otimes\omega)=\sum_{i=1}^n(\partial_{x_i}m)\otimes(dx_i\wedge\omega)+m\otimes d\omega,
\]
where $m$ is a local section of $\mathcal M$ and $\omega$ is a local $k$-form. The filtration on the de Rham complex is
\begin{equation}\label{eq:body-de-rham}
\DR_0(\mathcal M)^k=\mathcal M\otimes\Omega_X^k,\quad F^a\DR_0(\mathcal M)^k=F_{k-a}\mathcal M\otimes\Omega_X^k.
\end{equation}
The perverse normalization is $\DR(\mathcal M)=\DR_0(\mathcal M)[n]$. In particular, if $M$ is a Hodge module with underlying left module $\mathcal M$ and $M'=M[-n]$, then $\DR(M')=\DR_0(\mathcal M)$.
\end{definition}

Let $\omega_X=\Omega_X^n$ be the canonical bundle of $X$. The corresponding right $\mathcal D_X$-module $\mathcal M^{\mathrm r}=\omega_X\otimes\mathcal M$ has filtration
\begin{equation}\label{eq:body-right}
F_l\mathcal M^{\mathrm r}=\omega_X\otimes F_{l+n}\mathcal M,\quad\DR^{\mathrm r}(\mathcal M^{\mathrm r})=\DR_0(\mathcal M)[n].
\end{equation}
For a filtered differential complex $K$, its right linearization has terms $K^k\otimes_{\mathcal O_X}\mathcal D_X$. The right Spencer functor is a quasi-inverse to this construction \cite{Fio04}. We establish the strictness required for the logarithmic complex in Section~\ref{sec:hodge}. On a possibly singular variety, the graded de Rham complexes $\Gr_a^F\DR(A)$ are intrinsically defined as objects of the bounded derived category of coherent sheaves \cite[Theorem~5.1]{Sch11}. See \cite[\S7 and \S18, Part~1]{Schnell14} for the conventions on right $\mathcal D$-modules and the filtration on minimal extensions.

We use the following compatibility of intermediate extension with exterior products. Let $j:U\hookrightarrow Z$ be an open embedding, and let $N$ be a smooth pure Hodge module on a smooth variety $T$ of dimension $t$. Since $N$ is smooth, $\operatorname{rat}(N)$ is locally a finite direct sum of copies of $\Q_T[t]$. Thus exterior product with $\operatorname{rat}(N)$ is a finite direct sum of smooth pullbacks shifted by $t$ and is perverse exact. The exactness and faithfulness of rational realization, together with compatibility with the six operations \cite[Theorems~4.1 and~4.3]{Sch11}, imply that exterior product with $N$ is exact for Hodge modules and commutes with $j_!$ and $j_*$. Consequently, it also commutes with the image defining $j_{!*}$, including its rational structure and Hodge filtration. When $T$ is proper, pushforward along $Z\times T\to Z$ amounts to tensoring with the full complex $R\Gamma(T,N)$.


\subsection{Characteristic classes}

Let $G_0(X)$ and $K^0(X)$ be the Grothendieck groups of coherent sheaves and algebraic vector bundles, respectively. When a finite group $H$ acts on $X$, we write $G_0^H(X)$ and $K_H^0(X)$ for the corresponding equivariant groups. The map $\For$ sends algebraic vector bundles to their underlying complex topological bundles, and similarly in the equivariant setting. Let $\ch$ be the Chern character and $\psi^2$ the ordinary second Adams operation. For a vector bundle $E$, set $\lambda_y(E)=\sum_k[\Lambda^kE]y^k$. We use the same notation on smooth stacks.

\begin{definition}\label{def:hodge-classes}
For $A\in D^b\MHM(X)$, we define the Hodge--Chern transformation by
\begin{equation}\label{eq:body-MHC}
\MHC_y([A])=\sum_{a,j}(-1)^j[\mathcal H^j(\Gr_{-a}^F\DR(A))](-y)^a\in G_0(X)[y,y^{-1}].
\end{equation}
Here $F$ is the increasing filtration on $\DR(A)$. Let $\td_*:G_0(X)\to H_{2*}^{\mathrm{BM}}(X;\Q)$ be the Todd transformation in the sense of \cite{BFM75}. Let $\mathcal S_{1+y}$ be the operator that acts on $H_{2q}^{\mathrm{BM}}(X;\Q)$ by multiplication by $(1+y)^{-q}$. The normalized Hirzebruch transformation is defined by
\begin{equation}\label{eq:prelim-MHT}
\MHT_{y,*}=\mathcal S_{1+y}\td_*\MHC_y,\quad\MHT_{1,2q}=2^{-q}(\td_*\MHC_1)_{2q}.
\end{equation}
We write $\mathcal S_2$ for the specialization of $\mathcal S_{1+y}$ at $y=1$ \cite{BSY10,Sch11}. The motivic Hirzebruch class of $X$ is defined by
\[
    T_{y,*}(X)=\MHT_{y,*}([\Q_X^H]). 
\]
If $X$ has pure dimension $n$, its intersection Hirzebruch class is defined by 
\[
    IT_{y,*}(X)=\MHT_{y,*}([\IC_X^H[-n]]).
\]
\end{definition}

Let $L$ be the multiplicative characteristic class defined by the power series $x/\tanh x$. For a smooth variety $X$ of dimension $n$, we have
\begin{equation}\label{eq:body-smooth-todd}
\mathcal S_2\td_*\bigl(B\lambda_1\Omega_X^1\bigr)=\ch(\psi^2 B)L(TX)\cap[X],\quad B\in K^0(X).
\end{equation}
To see this, let $x_1,\ldots,x_n$ be the Chern roots of $TX$. Before normalization, the Todd transformation gives
\[
\ch(B)\prod_{i=1}^n\frac{x_i(1+e^{-x_i})}{1-e^{-x_i}}\cap[X].
\]
Multiplying the component in homological degree $2q$ by $2^{-q}$ amounts to doubling each cohomological Chern root and multiplying the resulting expression by $2^{-n}$. Under this substitution, each tangent factor becomes $x_i/\tanh x_i$, while $\ch(B)$ becomes $\ch(\psi^2 B)$. This proves \eqref{eq:body-smooth-todd}. The usual formula for smooth varieties can be recovered by taking $B=\mathcal O_X$.

\begin{definition}\label{def:signed-realization}
Let $\Omega_\R(X)$ be the cobordism group of real constructible complexes equipped with nondegenerate symmetric or skew-symmetric pairings into the dualizing complex. We follow the conventions for pairings in \cite{FPS25} and use the homological $L$-class transformation $L_*$ of \cite[\S3.3]{AMS25}. For a proper variety $X$ of pure dimension, $L_*(X)$ is the image of the intersection complex with its canonical self-duality pairing under $L_*$. If $X$ is smooth, then $L_*(X)=L(TX)\cap[X]$.

For $W\in\Z$, set $\epsilon_W=(-1)^{W(W+1)/2}$. Let $P$ be a pure Hodge module of weight $W$ with polarization $S_P$. The polarization transformation is given by
\begin{equation}\label{eq:prelim-Pol}
\Pol([P])=[(\operatorname{rat}(P)_\R,\epsilon_WS_P)]\in\Omega_\R(X).
\end{equation}
This class is independent of the choice of polarization, and the transformation extends additively through the finite weight filtration \cite[Theorem~3]{FPS25}.
\end{definition}

Let $S$ be a polarization of a pure real Hodge structure of weight $w$, and let $C_H$ be its Weil operator. Then $S$ is $(-1)^w$-symmetric. We use the convention that $S(x,C_Hy)$ is positive definite, so the Weil operator acts on the second input.

Let $E$ be a real vector bundle with a nondegenerate alternating form $b(x,y)=g(x,Jy)$, where $g$ is a positive definite metric and $J^2=-1$. The corresponding class in complex $K$-theory is
\[
\beta_b=[E_\C^{J=-i}]-[E_\C^{J=i}].
\]
For a nondegenerate symmetric form, the corresponding class is the difference of the complexified positive and negative subbundles. We compute the signs arising from normal orientations and cochain shifts in the intersection complex with its pairing in Sections~\ref{sec:paired} and~\ref{sec:completion}.

\begin{definition}\label{def:hodge-character}
For a bounded complex $a$ of mixed Hodge structures, its Hodge character is defined by
\[
\chi_y(a)=\sum_{k,b}(-1)^k\dim_\C\Gr_F^bH^k(a)_\C\,(-y)^b.
\]
In particular, $\chi_1(\Q(t))=(-1)^t$.
\end{definition}

Both $\MHT_{1,*}$ and $L_*\Pol$ commute with proper pushforward \cite{Sch11,FPS25,AMS25}. On a point, both transformations agree with the Hodge character $\chi_1$. We will use the following formulas for exterior products with classes on a point.

\begin{lemma}\label{lem:point-module}
For $m\in K_0(\MHM(X))$ and $a\in K_0(\MHM(\mathrm{pt}))$, we have
\begin{equation}\label{eq:point-module}
\MHT_{1,*}(ma)=\chi_1(a)\MHT_{1,*}(m),\quad L_*\Pol(ma)=\chi_1(a)L_*\Pol(m),
\end{equation}
where $ma$ is the exterior product of the two classes, viewed as a class on $X$ under $X\times\mathrm{pt}\simeq X$. These formulas also hold for classes represented by bounded complexes of mixed Hodge modules.
\end{lemma}

\begin{proof}
The first identity follows from the compatibility of the Hodge--Chern transformation with exterior products and the Todd normalization \cite[Corollary~5.10]{Sch11}. For the second identity, we first consider pure Hodge modules of weights $W_1$ and $W_2$. The signs associated with their polarizations satisfy $\epsilon_{W_1+W_2}/(\epsilon_{W_1}\epsilon_{W_2})=(-1)^{W_1W_2}$. If $W_2$ is even, this ratio is one. If $W_2$ is odd, both the signature of the pairing on the point and $\chi_1$ vanish. Tensoring a self-dual constructible complex with a finite-dimensional real vector space equipped with a nondegenerate symmetric form multiplies the signatures of its framed fibers by the signature of that form. A nondegenerate alternating form on a point is metabolic and contributes zero. The normalization on a point and the resulting identity follow from \cite[Corollary~4.5 and Lemmas~4.7--4.8]{AMS25}. Finally, both identities to arbitrary mixed classes and bounded complexes are extended by finite weight filtrations and alternating sums of cohomology classes.
\end{proof}

For $A\in D^b\MHM(X)$ and integers $s,t$, it folows from Lemma~\ref{lem:point-module} that 
\begin{equation}\label{eq:prelim-shift-twist}
\begin{aligned}
\MHT_{1,*}([A[s](t)])&=(-1)^{s+t}\MHT_{1,*}([A]),\\
L_*\Pol([A[s](t)])&=(-1)^{s+t}L_*\Pol([A]).
\end{aligned}
\end{equation}
Indeed, a cohomological shift by $s$ multiplies the Grothendieck class by $(-1)^s$, while a Tate twist by $t$ corresponds to exterior product with $[\Q(t)]$, for which $\chi_1(\Q(t))=(-1)^t$.


\section{Filtered intersection complexes}\label{sec:hodge}

In this section, let $X$ be a smooth complex algebraic variety of dimension $n$, and let $D=\sum_{i=1}^mD_i$ be a reduced simple normal crossing (SNC) divisor with smooth components $D_i$. Let $j:U=X\setminus D\hookrightarrow X$ be the open inclusion, and let $\mathbb V$ be an admissible polarizable rational variation of Hodge structure of weight $w$ on $U$ with quasi-unipotent monodromy. Write $\mathbb V^H$ for its Hodge complex, let $M=j_{!*}(\mathbb V^H[n])$ be its perverse intermediate extension, and put $M'=M[-n]$. We first consider the local case on a polydisk where the monodromies are unipotent.


\subsection{The filtered logarithmic complex}

Choose coordinates $t_1,\ldots,t_r,z_1,\ldots,z_{n-r}$ on a small polydisk $B$ such that $D_i\cap B=\{t_i=0\}$ for $1\leq i\leq r$. Let $(\mathcal E,\nabla,F)$ be the canonical Deligne extension of $\mathbb V|_{B\setminus D}$ with nilpotent residues and decreasing Hodge filtration. Let $R_i=\operatorname{Res}_{D_i}\nabla$ be the residue endomorphism of $\mathcal E|_{D_i}$. In a suitable local frame of $\mathcal E$, these endomorphisms are represented by constant commuting nilpotent matrices, again denoted by $R_i$, and the connection takes the form
\[
\nabla=d+\sum_{i=1}^rR_i\,\frac{dt_i}{t_i}.
\]
For $J\subseteq[r]:=\{1,\ldots,r\}$, set 
\[
    D_J=\bigcap_{j\in J}D_j,\quad R_J=\prod_{j\in J}R_j, \quad I_J=\im R_J\subseteq\mathcal E|_{D_J}.
\]
If $J=\varnothing$, we use the conventions $D_\varnothing=B$ and $I_\varnothing=\mathcal E$. We equip $I_J$ with the filtration 
\[
    F_J^aI_J=I_J\cap F^{a-|J|}\left(\mathcal E|_{D_J}\right).
\]

\begin{definition}[Filtered residue complex]\label{def:filtered-residue-complex}
For $0\leq k\leq n$, define
\[
\mathcal K^k=\left\{\alpha\in\mathcal E\otimes\Omega_B^k(\log D)\ \middle|\ \operatorname{Res}_{D_J}(\alpha)\in I_J\otimes\Omega_{D_J}^{k-|J|}(\log(D|_{D_J}))\text{ for every }J\subseteq[r]\right\},
\]
where $\operatorname{Res}_{D_J}(\alpha)$ denotes the iterated logarithmic residue of $\alpha$ along $D_J$.
The differential on $\mathcal K^\bullet$ is induced by $\nabla$, and we equip the complex with the filtration
\begin{equation}\label{eq:K-filtration}
F^a\mathcal K^k=\mathcal K^k\cap\bigl(F^{a-k}\mathcal E\otimes\Omega_B^k(\log D)\bigr).
\end{equation}
In the local frame chosen above, set $\ell_i=dt_i/t_i$ and $\ell_J=\bigwedge_{j\in J}\ell_j$, with the factors ordered increasingly. Then
\begin{equation}\label{eq:local-K}
\mathcal K^k=\sum_{J\subseteq[r]}\mathcal O_B\otimes I_J\,\ell_J\wedge\Omega_B^{k-|J|}.
\end{equation}
Here the $I_J$ are regarded as subspaces of the same coefficient space, so their intersections are taken in that space.
\end{definition}

\begin{lemma}\label{lem:residue-bundles}
For every $J\subseteq[r]$, the sheaves $I_J$, $F_J^aI_J$, and $\Gr_{F_J}^aI_J$ are locally free on $D_J$. Moreover, the product of residues $R_J:\mathcal E|_{D_J}\to I_J$ is strict with respect to $F$ on the source and the shifted filtration $F_J$ on the target:
\begin{equation}\label{eq:strict-residue}
R_J(F^a\mathcal E|_{D_J})=I_J\cap F^{a-|J|}(\mathcal E|_{D_J}).
\end{equation}
These properties are preserved under changes of local coordinates that respect the divisor labels and changes of trivialization of $\mathcal E$.
\end{lemma}

\begin{proof}
The residues $R_i$ commute by the integrability of $\nabla$. The associated limiting mixed Hodge structures are constructed using the theory of nilpotent orbits \cite{CKS87,CK89,Kash86,Saito90}. Moreover, $R_J$ is strict with respect to their Hodge filtrations after shifting the target filtration by $|J|$; see \cite[Proposition~3.12, Remark~3.15(1), and \S3.18]{Saito90}.

In a frame adapted to the nilpotent orbit, we can write $F=G(t,z)F_\infty$, where $G$ is holomorphic and
\[
[G,R_i]|_{D_i}=0.
\]
This follows from \cite[(2.5) and Proposition~2.6]{CK89}, with the tangential variables treated as parameters. Consequently, $G|_{D_J}$ commutes with $R_J$ and maps $\im R_J\cap F_\infty^{a-|J|}H$ isomorphically onto $F_J^aI_J$. Therefore we obtain \eqref{eq:strict-residue} by the strictness of $R_J$ on the limiting mixed Hodge structures.

The dimensions of these spaces are constant on $D_J$, including its intersections with the remaining divisors. Hence $I_J$, $F_J^aI_J$, and $\Gr_{F_J}^aI_J$ are locally free. Finally, changes of frame conjugate the residues and respect the Hodge filtration, while changes of normal coordinates preserve the residue endomorphisms. Thus the assertions are compatible with the original transition maps.
\end{proof}

For the following calculation, let $H$ be a finite-dimensional complex vector space and let $I_J^0\subseteq H$, for $J\subseteq[r]$, be subspaces satisfying $I_\varnothing^0=H$ and $I_J^0\subseteq I_K^0$ whenever $K\subseteq J$. For each $S\subseteq[r]$, set 
\[
    t_S=\prod_{i\in S}t_i,\quad  L_S=\sum_{J\subseteq S}t_{S\setminus J}\mathcal O_B\otimes I_J^0.
\]
Let $e_i$ denote evaluation at $t_i=0$.

\begin{lemma}\label{lem:monomial-criterion}
Suppose that the coefficient of $\ell_S$ has an expansion $f=\sum_\alpha t^\alpha f_\alpha(z)$, and set $Z(\alpha,S)=\{i\in S:\alpha_i=0\}$. Then
\begin{equation}\label{eq:coefficient-condition}
f\in L_S\quad\Longleftrightarrow\quad f_\alpha(z)\in I_{Z(\alpha,S)}^0\quad\text{for all }\alpha.
\end{equation}
Let $F_\infty$ be any finite decreasing filtration on $H$. Then the same equivalence holds for the induced filtration on $L_S$, with $I_Z^0$ replaced by $I_Z^0\cap F_\infty^aH$, and for the associated graded, with $I_Z^0$ replaced by $\Gr_{F_\infty}^aI_Z^0$.
\end{lemma}

\begin{proof}
A term from the summand indexed by $J$ can contribute to the coefficient of $t^\alpha$ only if $Z(\alpha,S)\subseteq J$. Since $I_J^0\subseteq I_{Z(\alpha,S)}^0$, the condition is necessary. Conversely, the operators
\[
Q_{Z,S}=\prod_{i\in Z}e_i\prod_{i\in S\setminus Z}(1-e_i)
\]
commute and sum to the identity as $Z$ ranges over the subsets of $S$. For each $Z\subseteq S$, the series $Q_{Z,S}f$ takes values in $I_Z^0$ and is divisible by $t_{S\setminus Z}$. Then a convergent $I_Z^0$-valued germ is obtained by dividing by this monomial. Thus $Q_{Z,S}f$ belongs to the corresponding summand of $L_S$, proving the sufficiency.

At each filtration level $a$, the same argument applies with $I_Z^0$ replaced by $I_Z^0\cap F_\infty^aH$. To pass to the associated graded, choose a linear section of
\[
I_Z^0\cap F_\infty^aH\to\Gr_{F_\infty}^aI_Z^0
\]
for each of the finitely many pairs $(Z,a)$. Applying these sections to the corresponding $Q_{Z,S}$ components gives convergent lifts to the required filtration levels, since the coefficient spaces are finite-dimensional. The kernel of the quotient map is the next filtration level. The sections for different $Z$ need not be compatible, since the projections $Q_{Z,S}$ already separate the monomials according to which exponents vanish.
\end{proof}

For $0\leq b\leq r$, denote by $P_b\mathcal K^k$ the forms in $\mathcal K^k$ expressible with at most $b$ normal logarithmic factors. These subsheaves form a filtration of $\mathcal K^k$, although the differential need not preserve it.

\begin{proposition}\label{prop:residue-layers}
For every $k$ and $b$, the ordered residue gives a strict short exact sequence
\begin{equation}\label{eq:residue-layers}
0\to P_{b-1}\mathcal K^k\to P_b\mathcal K^k\to\bigoplus_{|J|=b}(i_J)_*\bigl(I_J\otimes\Omega_{D_J}^{k-b}\bigr)\to0,
\end{equation}
where $i_J:D_J\hookrightarrow B$ is the inclusion. Here the induced filtration on the summand indexed by $J$ is $F_J^{a-k+b}I_J\otimes\Omega_{D_J}^{k-b}$ in total filtration degree $a$.
\end{proposition}

\begin{proof}
For the coefficient module $L_S$ in Lemma~\ref{lem:monomial-criterion}, the filtration by logarithmic degree is
\[
P_bL_S=\sum_{J\subseteq S,\, |J|\leq b}t_{S\setminus J}\mathcal O_B\otimes I_J^0.
\]
The decomposition according to vanishing exponents shows that $P_bL_S$ consists of terms with $|Z(\alpha,S)|\leq b$, and its quotient by $P_{b-1}L_S$ consists of terms with $|Z(\alpha,S)|=b$. For $Z=J$, the coefficient of an ordinary $(k-b)$-form with values in $I_J^0$ is given by restricting to $D_J$ and dividing by $t_{S\setminus J}$. Conversely, extend such a coefficient independently of the variables in $J$ and multiply by $t_{S\setminus J}$. This gives a convergent lift, while the kernel consists of the terms with fewer logarithmic factors.

We next pass from $F_\infty$ to the moving filtration $F=GF_\infty$. For every $J$, multiplication by $G$ commutes with restriction to $D_J$ and preserves $I_J$ there, by Lemma~\ref{lem:residue-bundles}. Thus $G$ preserves all residue conditions, and $G\mathcal K^k=\mathcal K^k$. Since coefficientwise multiplication preserves ordinary differential forms and the number of logarithmic factors, we also have $GP_b\mathcal K^k=P_b\mathcal K^k$. Consequently,
\[
G\left(P_b\mathcal K^k\cap\bigl(F_\infty^{a-k}H\otimes\Omega_B^k(\log D)\bigr)\right)=F^aP_b\mathcal K^k.
\]
By Lemma~\ref{lem:monomial-criterion}, we obtain strictness for the moving filtration. On a residue with $|J|=b$, the coefficient filtration is $I_J\cap F^{a-k}\mathcal E=F_J^{a-k+b}I_J$, as asserted. Finally, a change of coordinates $t_i\mapsto u_it_i$ adds $d\log u_i$ to $\ell_i$ and therefore introduces only terms of lower logarithmic degree. Hence the quotient maps glue.
\end{proof}

We next compare this logarithmic complex with the filtered de Rham complex of the original Hodge module. Write $\mathcal D_B$ for the sheaf of differential operators on $B$, and use left $\mathcal D_B$-modules to describe the minimal extension.

\begin{lemma}\label{lem:filtered-meromorphic-map}
Let $(\mathcal M,F_\bullet)$ be the filtered left $\mathcal D_B$-module underlying the minimal extension $M|_B$. Then in the local coordinates introduced above,
\begin{equation}\label{eq:module-minimal}
\mathcal M=\mathcal D_B\mathcal E\subseteq\mathcal E(*D),\quad F_l\mathcal M=\sum_{a\geq0}F_a\mathcal D_B(F^{a-l}\mathcal E).
\end{equation}
Moreover, the natural inclusion of meromorphic forms $\phi:\mathcal K\to\DR_0(\mathcal M)$ is a filtered morphism.
\end{lemma}

\begin{proof}
The formula \eqref{eq:module-minimal} for the minimal extension follows from \cite[\S3.10 and (3.18.2)]{Saito90}. We show that the inclusion $\phi:\mathcal K\to\DR_0(\mathcal M)$ respects the filtrations \eqref{eq:K-filtration} and \eqref{eq:body-de-rham}. Suppose $\alpha\in F^a\mathcal K^k$ has at most $b$ normal logarithmic factors. By Proposition~\ref{prop:residue-layers}, its residues of logarithmic degree $b$ are sums of terms $u\gamma$, where $\gamma$ is an ordinary $(k-b)$-form and
\[
u\in I_J\cap F^{a-k}\mathcal E|_{D_J},
\]
with $|J|=b$. 
By the strictness of $R_J$ in \eqref{eq:strict-residue}, we can choose a local section $s\in F^{a-k+b}\mathcal E$ with $R_Js=u$ on $D_J$. In the local frame chosen above, we have
\begin{equation}\label{eq:iterated-lift}
\prod_{j\in J}\nabla_{\partial_{t_j}}s=\sum_{A\subseteq J}t_A^{-1}R_A\partial_{J\setminus A}s.
\end{equation}
Multiply \eqref{eq:iterated-lift} by $dt_J\wedge\gamma$, with the coordinate forms in label order. The summand indexed by $A=J$ has residue $u\gamma$. Every other summand contains fewer logarithmic normal factors and belongs to the corresponding product image, since $R_A$ occurs in its coefficient. The result lies in $F_{k-a}\mathcal M\otimes\Omega_B^k$, since it is obtained by a differential operator of order $b$ applied to a section of $F^{a-k+b}\mathcal E$. It also belongs to $F^a\mathcal K^k$, because $t_J\prod_{j\in J}\nabla_{\partial_{t_j}}=\prod_{j\in J}(t_j\nabla_{\partial_{t_j}})$ and logarithmic Griffiths transversality applies to each factor.

We subtract the lifted highest residues from $\alpha$. By the strict exact sequence of residues, the difference lies in $F^aP_{b-1}\mathcal K^k$. Repeating this step with decreasing $b$, we reach an ordinary form with coefficient in $F^{a-k}\mathcal E$, which maps into $F_{k-a}\mathcal M\otimes\Omega_B^k$. This proves filteredness in every degree. Compatibility with differentials follows because both differentials are induced by the same meromorphic connection.
\end{proof}

\begin{lemma}\label{lem:strict-spencer}
Let $\mathcal L$ be the right linearization of $\mathcal K[n]$, with
\begin{equation}\label{eq:linearization}
\mathcal L^{k-n}=\mathcal K^k\otimes_{\mathcal O_B}\mathcal D_B,\quad F_l\mathcal L^{k-n}=\sum_{a\geq0}F^{a-l}\mathcal K^k\otimes F_a\mathcal D_B.
\end{equation}
Before shifting by $n$, its differential is given by
\begin{equation}\label{eq:spencer-differential}
d_{\mathcal L}(\alpha\otimes P)=\nabla\alpha\otimes P+\sum_{i=1}^n(dx_i\wedge\alpha)\otimes\partial_iP,
\end{equation}
where $(x_1,\ldots,x_n)=(t_1,\ldots,t_r,z_1,\ldots,z_{n-r})$ and $\partial_i=\partial/\partial x_i$. Then $\mathcal L$ has no cohomology in negative degrees, and its differentials are strict with respect to both $F$ and the auxiliary order filtration $G_b\mathcal L^{k-n}=\mathcal K^k\otimes F_{b+k}\mathcal D_B$. Its degree-zero cohomology is a holonomic right $\mathcal D_B$-module.
\end{lemma}

\begin{proof}
The differential \eqref{eq:spencer-differential} is balanced over $\mathcal O_B$ by the identity $[\partial_i,f]=\partial_i f$, and its square is zero by flatness. The differential is multiplied by $(-1)^n$ after shifting by $n$. Since the connection term lowers the auxiliary order filtration $G$ by one, the associated graded complex for $G$ is a symbol complex. As in \cite[proof of Proposition~3.11]{Saito90}, its normal and tangential parts have Koszul differentials. We next verify exactness for the coefficient modules $L_S$.

Let $\xi_i$ be the commuting symbol of $\partial_{t_i}$. The normal part has the form
\begin{equation}\label{eq:normal-symbol}
\mathcal C^b=\bigoplus_{|S|=b}L_S[\xi_1,\ldots,\xi_r]e_S,\quad d_{\mathrm{sym}}=\sum_{i=1}^rt_i\xi_i e_i\wedge.
\end{equation}
We construct a contraction below the top exterior degree. For a monomial $t^\alpha\xi^\beta ce_S$, we define 
\[
h_i(t^\alpha\xi^\beta ce_S)=(-1)^{\#\{s\in S:s<i\}}t^{\alpha-\mathbf e_i}\xi^{\beta-\mathbf e_i}ce_{S\setminus\{i\}}
\]
if $i\in S$ and $\alpha_i,\beta_i>0$, and $h_i=0$ otherwise. 
Let $E_i$ be zero on summands with $i\notin S$; for $i\in S$, it is projected onto monomials with $\alpha_i=0$ or $\beta_i=0$. By \eqref{eq:coefficient-condition}, $h_i$ maps the coefficient module into $L_{S\setminus\{i\}}$, since the zero-exponent condition is unchanged when $i$ is removed from $S$ and $\alpha_i>0$. These operators preserve the fixed filtration $F_\infty$ and its associated graded pieces. They also preserve convergence, since division by $t_i$ applies only to germs vanishing along $t_i=0$, while division by $\xi_i$ applies to polynomials of positive $\xi_i$-degree. Direct calculation yields
\[
d_ih_i+h_id_i=1-E_i,\quad d_jh_i+h_id_j=0\quad(i\ne j),
\]
where $d_i=t_i\xi_i e_i\wedge$. Since the $E_i$ commute with the other normal factors, we obtain
\begin{equation}\label{eq:normal-contraction}
h=\sum_{i=1}^rE_1\cdots E_{i-1}h_i,\quad d_{\mathrm{sym}}h+hd_{\mathrm{sym}}=1-E_1\cdots E_r.
\end{equation}
If $|S|<r$, at least one $E_i$ annihilates the corresponding exterior summand. Thus the normal symbol complex is exact below degree $r$, both for $F_\infty$ and for its associated graded pieces.

At operator order $b+k$ in degree $k-n$, the coefficient at Hodge level $F_l$ belongs to $F^{b+k-l}\mathcal K^k$ and hence to $F^{b-l}\mathcal E$, independently of $k$. Multiplication by $G$ from Proposition~\ref{prop:residue-layers} preserves the coefficient modules and commutes with the scalar maps $t_i\xi_i$. The preceding calculation therefore applies to the moving filtration. The tangential symbols $\xi_{r+1},\ldots,\xi_n$ form a polynomial regular sequence over each coefficient module, so their Koszul complex adds no negative cohomology. Consequently,
\begin{equation}\label{eq:double-symbol-exact}
H^j(\Gr_l^F\Gr_b^G\mathcal L)=0\quad(j<0),
\end{equation}
and the same vanishing holds after forgetting $F$.

We now apply the standard descent on operator order, as in \cite[Proposition~3.11]{Saito90}. By \eqref{eq:double-symbol-exact}, the leading symbol of a negative-degree cycle is a boundary. Subtracting the differential of a lifted primitive lowers its order. The process terminates because $G$ is bounded below and only finitely many orders occur at each fixed Hodge level. This proves the vanishing of negative cohomology. The same descent removes terms of order greater than $b$ from a primitive whose differential lies in $G_b$, proving strictness for $G$. And the strictness for $F$ follows by applying the argument to the Hodge graded pieces.

Thus $H^0(\mathcal L)$ inherits its quotient filtrations. The associated graded module of $H^0(\mathcal L)$ for its good order filtration is supported on
\[
\bigcup_{J\subseteq[r]}T_{D_J}^*B=\{t_i\xi_i=0\ (1\leq i\leq r),\ \xi_j=0\ (j>r)\}.
\]
Indeed, each $t_i\xi_i$ acts by a boundary in the top normal symbol module, and the tangential symbols vanish by the Koszul relations. Every component of the right side is an $n$-dimensional conormal bundle. Hence the coherent right $\mathcal D_B$-module $H^0(\mathcal L)$ is holonomic. 
This completes the proof. 
\end{proof}

\begin{lemma}\label{lem:spencer-augmentation}
Let $\mathcal M^{\mathrm r}=\omega_B\otimes\mathcal M$ with filtration \eqref{eq:body-right}, where $\mathcal M$ is the minimal extension described in \eqref{eq:module-minimal}. Evaluation of top forms defines a morphism of filtered right $\mathcal D_B$-complexes $\varepsilon:\mathcal L\to\mathcal M^{\mathrm r}$, which induces a strict filtered isomorphism
\[
H^0(\mathcal L)\xrightarrow{\ \simeq\ }\mathcal M^{\mathrm r}.
\]
Under the right Spencer realization, $\DR^{\mathrm r}(\varepsilon)$ agrees with the map $\phi[n]$ of Lemma~\ref{lem:filtered-meromorphic-map}.
\end{lemma}

\begin{proof}
Let $\omega=dx_1\wedge\cdots\wedge dx_n$ and $\alpha=\sum_i s_i\,\iota_{\partial_i}\omega\in\mathcal K^{n-1}$. Then
\[
\nabla\alpha=\sum_i(\nabla_{\partial_i}s_i)\omega,\quad dx_i\wedge\alpha=s_i\omega.
\]
Before the common shift, evaluation of \eqref{eq:spencer-differential} gives
\[
\varepsilon^0(d_{\mathcal L}(\alpha\otimes P))=\sum_i\left((\omega\otimes\nabla_{\partial_i}s_i)P+(\omega\otimes s_i)\partial_iP\right)=0,
\]
where the last equality follows from the right-module identity $(\omega\otimes s)\partial_i=-\omega\otimes\nabla_{\partial_i}s$. Thus $\varepsilon$ is a morphism of complexes. By Lemma~\ref{lem:filtered-meromorphic-map}, we also have
\[
\varepsilon^0(F_l\mathcal L^0)\subseteq\sum_{a\geq0}F_{l-a}\mathcal M^{\mathrm r}\cdot F_a\mathcal D_B\subseteq F_l\mathcal M^{\mathrm r},
\]
so $\varepsilon$ is filtered. Finally, $\varepsilon^0((s\omega)\otimes P)=(\omega\otimes s)P$ for $s\in\mathcal E$ and $P\in\mathcal D_B$. Since $\mathcal M=\mathcal D_B\mathcal E$, these images generate $\mathcal M^{\mathrm r}$, proving surjectivity.

For an induced right module $N\otimes_{\mathcal O_B}\mathcal D_B$, the right Spencer complex contracts to $N$ by the usual Koszul resolution. The filtered Spencer correspondence \cite[Theorems~3.7 and 4.9]{Fio04} therefore gives a filtered quasi-isomorphism
\begin{equation}\label{eq:spencer-equivalence}
\DR^{\mathrm r}(\mathcal L)\simeq\mathcal K[n].
\end{equation}
For $I=\{i_1<\cdots<i_j\}\subseteq[n]$, write $dx_I=dx_{i_1}\wedge\cdots\wedge dx_{i_j}$ and $\partial_I=\partial_{i_1}\wedge\cdots\wedge\partial_{i_j}$. Then we have
\[
dx_I\wedge\iota_{\partial_{i_j}}\cdots\iota_{\partial_{i_1}}\omega=\omega.
\]
Thus, for a local term $\alpha=s\,\iota_{\partial_{i_j}}\cdots\iota_{\partial_{i_1}}\omega$, evaluation followed by contraction gives
\[
(s\omega\otimes1)\otimes\partial_I\ \mapsto\ (\omega\otimes s)\otimes\partial_I\ \mapsto\ s\,\iota_{\partial_{i_j}}\cdots\iota_{\partial_{i_1}}\omega=\alpha.
\]
Moreover, by \eqref{eq:K-filtration},
\[
\alpha\in F^a\mathcal K^{n-j}\quad\Longrightarrow\quad dx_I\wedge\alpha\in F^{a+j}\mathcal K^n.
\]
Hence the filtration shifts agree, and under \eqref{eq:spencer-equivalence}, $\DR^{\mathrm r}(\varepsilon)$ coincides with $\phi[n]$.

By Lemma~\ref{lem:strict-spencer}, $\mathcal N=H^0(\mathcal L)$ is holonomic. The local description of $\mathcal K$ implies that $\DR^{\mathrm r}(\mathcal N)$ is the intersection complex of the given variation \cite[\S2]{EZ07}. The same holds for $\DR^{\mathrm r}(\mathcal M^{\mathrm r})$ by the minimal-extension property. Since the comparison is the identity over $B\setminus D$, uniqueness of the intermediate extension implies that $\DR^{\mathrm r}(H^0\varepsilon)$ is an isomorphism. Consequently, the holonomic kernel of $H^0\varepsilon$ has zero de Rham complex. If this kernel were nonzero, its restriction to a dense smooth open subset of an irreducible component of its support would be a nonzero connection by Kashiwara equivalence, and hence would have nonzero local horizontal sections. This is a contradiction. Therefore $H^0\varepsilon$ is an isomorphism.

It remains to check the strictness for the Hodge filtration. By Lemma~\ref{lem:filtered-meromorphic-map}, the quotient filtration from $\mathcal L$ is contained in $F_\bullet\mathcal M^{\mathrm r}$. For ordinary top forms, we have
\[
F^a(\omega_B\otimes\mathcal E)=\omega_B\otimes F^{a-n}\mathcal E.
\]
Indeed, since $\omega=(t_1\cdots t_r)\ell_1\wedge\cdots\wedge\ell_r\wedge dz_1\wedge\cdots\wedge dz_{n-r}$, a section $s\in\mathcal E$ satisfies
\[
s\omega\in F^a\mathcal K^n\quad\Longleftrightarrow\quad (t_1\cdots t_r)s\in F^{a-n}\mathcal E\quad\Longleftrightarrow\quad s\in F^{a-n}\mathcal E.
\]
The last equivalence holds because $\mathcal E/F^{a-n}\mathcal E$ is locally free. By \eqref{eq:module-minimal} and the right-module filtration \eqref{eq:body-right},
\[
F_l\mathcal M^{\mathrm r}=\sum_{b\geq0}(\omega_B\otimes F^{b-l-n}\mathcal E)\cdot F_b\mathcal D_B\subseteq\varepsilon^0(F_l\mathcal L^0).
\]
The reverse inclusion follows from filteredness. Hence the quotient filtration agrees with $F_\bullet\mathcal M^{\mathrm r}$, proving the strictness.
\end{proof}

\begin{proposition}\label{prop:filtered-IC}
Let $(\mathcal M,F_\bullet\mathcal M)$ be the filtered left $\mathcal D_B$-module underlying the restriction of $M=j_{!*}(\mathbb V^H[n])$ to $B$. Then
\begin{equation}\label{eq:minimal-filtration}
\mathcal M=\mathcal D_B\mathcal E,\quad F_\ell\mathcal M=\sum_{a\geq0}F_a\mathcal D_B\bigl(F^{a-\ell}\mathcal E\bigr).
\end{equation}
The meromorphic inclusion defines a morphism $\mathcal K\to\DR_0(\mathcal M)$, where the de Rham complex on the right is in degrees $0,\ldots,n$. For every $a\in\Z$, this morphism induces a quasi-isomorphism
\[
\Gr_F^a\mathcal K\simeq\Gr_F^a\DR_0(\mathcal M).
\]
Over $B\setminus D$, this morphism induces the identity on the given variation and agrees with the original intermediate-extension map to $Rj_*\mathbb V$.
\end{proposition}

\begin{proof}
The inclusion is filtered by Lemma~\ref{lem:filtered-meromorphic-map}. By Lemmas~\ref{lem:strict-spencer} and \ref{lem:spencer-augmentation}, $\mathcal L$ is a strict filtered right $\mathcal D_B$-resolution of $\mathcal M^{\mathrm r}$. Applying $\DR^{\mathrm r}$ and using \eqref{eq:spencer-equivalence}, we obtain a quasi-isomorphism on every Hodge graded piece of $\mathcal K[n]$ and $\DR^{\mathrm r}(\mathcal M^{\mathrm r})$. By Lemma~\ref{lem:spencer-augmentation}, this morphism is $\phi[n]$. The stated quasi-isomorphism follows by the conventions \eqref{eq:body-de-rham}--\eqref{eq:body-right}.

The comparison maps are compatible with the original meromorphic connection.
A change of normal parameter $t_i'=u_it_i$ replaces $dt_i/t_i$ by $dt_i/t_i+d\log u_i$, and each additional term has fewer logarithmic factors. The inclusions $I_J\subseteq I_{J\setminus\{i\}}$ show that the residue conditions and their strict filtrations are preserved. Changes of coefficient frame conjugate every $R_i$ and preserve the corresponding filtrations and residue images under the transition maps. Thus the local filtered equivalences agree on overlaps. Their rational realization is the identity on $\mathbb V$ and respects its canonical morphism to $Rj_*\mathbb V$. This proves the final assertion.
\end{proof}


\subsection{Root stacks and the Hodge--Chern class}

We return to the smooth algebraic pair $(X,D)$ introduced at the beginning of this section, with quasi-unipotent monodromy around the components of $D$. We compute the Hodge--Chern transformation $\MHC_y$ using the following root-stack data. For a vector bundle $E$, write $\lambda_y(E)=\sum_k[\Lambda^kE]y^k$.

For each $D_i$, choose $r_i\geq1$ such that the $r_i$th power of the corresponding monodromy operator is unipotent. Let $p:\mathcal R\to X$ be the smooth Deligne--Mumford stack obtained by taking the $r_i$th root of the line bundle $\mathcal O_X(D_i)$ and its canonical section $s_i$ for each $i$. The corresponding tautological line bundle $\mathcal L_i$ has a section $s_{E_i}$ vanishing along a reduced root divisor $E_i$, and $(\mathcal L_i^{r_i},s_{E_i}^{r_i})=p^*(\mathcal O_X(D_i),s_i)$. We write 
\[
    \mathcal R_J=\bigcap_{j\in J}E_j, \quad D_J=\bigcap_{j\in J}D_j, \quad d_J:\mathcal R_J\hookrightarrow\mathcal R, \quad p_J:\mathcal R_J\to D_J,
\]
for $J\subseteq[m]$. By convention, $\mathcal R_\varnothing = \mathcal R$, $D_\varnothing = X$. In the directions indexed by $J$, the stack $\mathcal R_J$ includes the root gerbes; the remaining root divisors are also present.

A local chart of $\mathcal R$ is
\begin{equation}\label{eq:root-chart}
\left[\Spec\left(B[t_1,\ldots,t_m]/(t_i^{r_i}-f_i)_i\right)\big/\prod_{i=1}^m\mu_{r_i}\right],
\end{equation}
where $B$ is a local ring of $X$ and $f_i=0$ is a local equation for $D_i$. For each $i$, the group $\mu_{r_i}=\{\zeta\in\C^*:\zeta^{r_i}=1\}$ acts on $t_i$ by multiplication. The root chart is smooth because the noninvertible $f_i$ are part of a regular coordinate system. Pushforward of vector bundles along the finite coarse map $p_J$ is computed by restriction of scalars followed by averaging over the entire product group. It is exact and takes bundles to bundles; the same description applies in the directions with nontrivial root gerbes. These facts follow directly from the free basis $\prod_i t_i^{b_i}$, $0\leq b_i<r_i$, and the invariant idempotent. The root-stack description is standard, see~\cite{Bor08}.

On the covering space of each root chart, the pulled-back variation has unipotent local monodromy around the root divisors. Let $(\mathcal E,\nabla,F)$ be its nilpotent Deligne extension, equipped with the induced action of the root group. The Deligne lattice and its Hodge filtration are algebraic for an admissible algebraic variation; this follows from their construction on a smooth compactification and GAGA \cite[\S3]{Sch11}.

\begin{definition}[Residue classes]\label{def:root-residue-classes}
    For $J\subseteq[m]$, define
    \[
        I_J=\im\left(\prod_{j\in J}\operatorname{Res}_{E_j}\nabla\right), \quad F_J^aI_J=I_J\cap F^{a-|J|}\left(\mathcal E|_{\mathcal R_J}\right), \quad J_{J,y}=\sum_a(-y)^a\left[\Gr_{F_J}^aI_J\right].
    \]
    Here $\operatorname{Res}_{E_j}\nabla$ is the residue endomorphism of $\mathcal E|_{E_j}$, given locally by the coefficient of $dt_j/t_j$ in $\nabla$. The products are taken after restriction to $\mathcal R_J$, and the meridians are taken with positive orientation.
\end{definition}

The images, their intersections with the filtration, and the associated graded quotients are coherent algebraic sheaves. By Lemma~\ref{lem:residue-bundles}, their analytifications are locally free. Then it follows from faithful flatness of analytification and the Fitting ideal criterion that these sheaves are algebraic vector bundles.

The residue conditions also define a complex $\mathcal K_{\mathcal R}$ of coherent algebraic sheaves. Indeed, each condition is the kernel of the composite of an algebraic residue map with the quotient map modulo $I_J$. We equip this complex with the filtration induced by $F^{a-k}\mathcal E\otimes\Omega_{\mathcal R}^k(\log E)$ in degree $k$. We show that the meromorphic inclusion into the de Rham complex of the algebraic minimal extension is filtered. On a root chart, for each fixed source filtration level, the source and the relevant target piece are coherent and admit a common finite pole bound. By Lemma~\ref{lem:filtered-meromorphic-map}, the image in the corresponding coherent quotient vanishes after analytification and hence vanishes algebraically. The cone of the induced map on each Hodge graded piece is a bounded coherent complex. Its analytification is acyclic by Proposition~\ref{prop:filtered-IC}, so faithful flatness implies that it is algebraically acyclic. The same argument establishes algebraic strictness of the residue sequences.

For descent, suppose two local equations for $D_i$ satisfy $f_{i,\beta}=u_if_{i,\alpha}$. After passing to a common \'etale refinement, choose $v_i$ such that $v_i^{r_i}=u_i$. The corresponding root coordinates then satisfy $t_{i,\beta}=v_it_{i,\alpha}$. The original coefficient isomorphism extends uniquely to an isomorphism of the Deligne lattices compatible with their connections and Hodge filtrations. This isomorphism intertwines all residue products and the meromorphic comparison maps. On triple overlaps, the compositions differ by exactly the deck transformation determined by the root coordinates. Thus the algebraic complexes, filtrations, residue sequences, and comparison maps descend to $\mathcal R$ with their original root characters.

\begin{lemma}\label{lem:root-invariant-extension}
Let $q:Y'\to X'$ be the finite covering map on a local chart \eqref{eq:root-chart}, with group $G=\prod_i\mu_{r_i}$. Set $U'=X'\setminus D$, let $\mathbb V$ be the original variation on $U'$, and let $\widetilde{\mathbb V}$ be its pullback to $q^{-1}(U')$. Let $j'$ denote the corresponding open inclusion upstairs. Then:
\begin{enumerate}
\item The natural restriction isomorphism on $U'$ extends to an isomorphism of Hodge modules
\begin{equation}\label{eq:root-perverse}
j_{!*}(\mathbb V^H[n])\xrightarrow{\sim}\bigl(q_*j'_{!*}(\widetilde{\mathbb V}^H[n])\bigr)^G.
\end{equation}
This isomorphism agrees with the original polarization after normalizing the trace pairing on the finite cover by a positive scalar.
\item For every integer $a$, the pushforward of the strict filtered logarithmic model upstairs, followed by the exact functor of taking $G$-invariants, computes $\Gr_F^a\DR(M')$ downstairs, with the original root characters and their transition maps. Here $\DR(M')=\DR(M)[-n]=\DR_0(\mathcal M)$, where $\mathcal M$ is the filtered left $\mathcal D_X$-module underlying $M$.
\end{enumerate}
\end{lemma}

\begin{proof}
Since $q$ is finite, $q_*$ is perverse $t$-exact. Taking $G$-invariants is also exact, by the averaging projector $|G|^{-1}\sum_{g\in G}g$. These operations therefore commute with the perverse image defining the intermediate extension. Since $q$ is a $G$-torsor over $U'$, the invariant direct image of the upstairs map $j'_!\widetilde{\mathbb V}^H[n]\to j'_*\widetilde{\mathbb V}^H[n]$ recovers $j_!\mathbb V^H[n]\to j_*\mathbb V^H[n]$. Then \eqref{eq:root-perverse} is deduced from the functoriality of mixed Hodge modules \cite[\S4.3]{Saito90}.

On $U'$, the trace pairing on the invariant direct image is $|G|$ times the original polarization. The original pairing is given by dividing this trace pairing by $|G|$, and this agreement extends across the branch divisor by the uniqueness of polarized intermediate extensions \cite[Theorem~3.21]{Saito90}.

Lastly, the comparison on each Hodge graded piece upstairs is provided by Proposition~\ref{prop:filtered-IC}. Then the corresponding comparison after applying $q_*$ can be deduced by Saito's direct-image theorem \cite[Theorem~2.14]{Saito90} and the compatibility of graded de Rham complexes with proper pushforward \cite[Theorem~5.1]{Sch11}. Since $q$ is finite, coherent pushforward is exact, and taking $G$-invariants is exact and commutes with the graded pieces. Hence the second statement follows by applying \eqref{eq:root-perverse}. Changes of root trivialization conjugate the $G$-action and residue maps, so the comparison preserves the original root characters and transition maps.
\end{proof}

\begin{remark}
The compatibility of intermediate extension with finite pushforward and group invariants in \eqref{eq:root-perverse} is a special case of \cite[Lemma~5.6]{CMSS12}. The argument above also records the polarization normalization and the behavior of the Hodge-graded logarithmic model under root coordinates change.
\end{remark}

\begin{proposition}\label{prop:root-graded}
For every $a\in\Z$, there is a natural isomorphism in $D^b_{\mathrm{coh}}(X)$:
\begin{equation}\label{eq:graded-root-descent}
p_*\Gr_F^a\mathcal K_{\mathcal R}\simeq\Gr_F^a\DR(M'),
\end{equation}
where $\mathcal K_{\mathcal R}$ is defined by the residue conditions in \eqref{eq:local-K} on the root charts. The isomorphism agrees with the identity on the original variation over $U$ and is compatible with all maps in the graded complex.
\end{proposition}

\begin{proof}
On a chart \eqref{eq:root-chart}, the finite map $q:\Spec B'\to\Spec B$ is projective and restricts to a principal cover over $U$, with the root group as its deck group. Direct image under a finite map is perverse $t$-exact, and taking invariants is exact in the category of rational mixed Hodge modules. Hence taking the perverse image of $j_!\to j_*$ commutes with the composite of these functors. The invariant direct image of the intermediate extension upstairs is therefore the original $M$, with its prescribed isomorphism over the open subset. The strict local quasi-isomorphism of Proposition~\ref{prop:filtered-IC}, together with proper compatibility of graded de Rham complexes \cite[Theorem~5.1]{Sch11}, implies the desired isomorphism on this chart. The transition maps of the root line bundles and the intermediate-extension maps give the isomorphisms between charts on overlaps, so the comparison descends globally. 
\end{proof}

\begin{proposition}\label{prop:stack-coherent}
The Hodge--Chern class of $M'$ is given by 
\begin{equation}\label{eq:stack-coherent}
\MHC_y([M'])=p_*\sum_{J\subseteq[m]}(-1)^{|J|}d_{J*}\left(J_{J,y}\lambda_y\Omega^1_{\mathcal R_J}\right)
\end{equation}
in $G_0(X)[y,y^{-1}]$. 
\end{proposition}

\begin{proof}
For each form degree $k$, use the strict filtration \eqref{eq:residue-layers} on $\mathcal K_{\mathcal R}^k$ to compute its contribution in coherent $K$-theory. For the summand indexed by $J$, set $b=|J|$, $k=b+\ell$, and $a=h+\ell$, where $a$ is the total Hodge index. Its contribution is
\[
(-1)^k(-y)^a[\Gr_{F_J}^{h}I_J\otimes\Omega_{\mathcal R_J}^{\ell}]=(-1)^b(-y)^h y^\ell[\Gr_{F_J}^{h}I_J\otimes\Omega_{\mathcal R_J}^{\ell}].
\]
Summing over $h,\ell,J$ gives the right-hand side of \eqref{eq:stack-coherent}. By Proposition~\ref{prop:root-graded}, the resulting class agrees with that of the original filtered de Rham complex, and exact pushforward to the coarse space gives the displayed equality. 
\end{proof}

To make the ordinary boundary contributions explicit, we compute in coherent $K$-theory the pushforward of a vector bundle on a root stratum. For $T\subseteq S\subseteq[m]$, let $\mathcal B$ be a vector bundle on $\mathcal R_T$ and set $\mathcal B_S^0=(p_S)_*(\mathcal B|_{\mathcal R_S})$. Denote by $i_{T,S}:D_S\hookrightarrow D_T$ the closed inclusion.

\begin{lemma}\label{lem:root-ramification}
For $T\subseteq S\subseteq A\subseteq[m]$, the restriction of $\mathcal B_S^0$ from $D_S$ to $D_A$ satisfies
\begin{equation}\label{eq:thickening}
\mathcal B_S^0|_{D_A}=\sum_{0\leq b_j<r_j,\ j\in A\setminus S}(p_A)_*\left(\mathcal B|_{\mathcal R_A}\otimes\bigotimes_{j\in A\setminus S}\mathcal L_j^{-b_j}\right)
\end{equation}
in $K^0(D_A)$. 
Consequently
\begin{equation}\label{eq:ramification-formula}
(p_T)_*\bigl(\mathcal B\lambda_y\Omega^1_{\mathcal R_T}\bigr)=\sum_{A\supseteq T}y^{|A|-|T|}(i_{T,A})_*\Biggl(\sum_{1\leq b_j<r_j,\ j\in A\setminus T}(p_A)_*\Bigl(\mathcal B|_{\mathcal R_A}\otimes\bigotimes_{j\in A\setminus T}\mathcal L_j^{-b_j}\Bigr)
\cdot\lambda_y\Omega_{D_A}^1\Biggr)
\end{equation}
in $G_0(D_T)[y]$. 
An empty tuple in either sum contributes once, and a required range $1\leq b_j<r_j$ is empty when $r_j=1$.
\end{lemma}

\begin{proof}
Locally, restriction from $D_S$ to $D_A$ amounts to quotienting by $t_j^{r_j}$ for $j\in A\setminus S$. Since these parameters form a regular sequence and $\mathcal B$ is locally free, successive filtrations by $(t_j)$ have quotients
\[
\mathcal B|_{\mathcal R_A}\otimes\bigotimes_{j\in A\setminus S}\mathcal L_j^{-b_j},\quad 0\leq b_j<r_j.
\]
This is the character filtration arising from the root-stack description of parabolic sheaves \cite{BV12}. Then \eqref{eq:thickening} follows from exactness of finite pushforward and taking invariants. Since the filtration is defined by the ideals of the root divisors, the calculation is global.

For a smooth normal crossing pair $(Y,D_Y)$ with strata $Y_J$, the residue exact sequences and inclusion--exclusion imply
\[
\lambda_y\Omega_Y^1(\log D_Y)=\sum_J y^{|J|}(i_J)_*\lambda_y\Omega_{Y_J}^1,\quad \lambda_y\Omega_Y^1=\sum_J(-y)^{|J|}(i_J)_*\lambda_y\Omega_{Y_J}^1(\log D_Y|_{Y_J}).
\]
On $\mathcal R_S$, the logarithmic cotangent bundle is pulled back from $D_S$, since $df_i/f_i=r_i\,dt_i/t_i$. Applying the second identity on $\mathcal R_T$ and expanding the logarithmic forms downstairs using the first identity and the projection formula, we obtain the coefficient of $\lambda_y\Omega_{D_A}^1$:
\[
y^{|A|-|T|}\sum_{T\subseteq S\subseteq A}(-1)^{|S|-|T|}\mathcal B_S^0|_{D_A}.
\]
Substitute \eqref{eq:thickening}. For each tuple $(b_j)_{j\in A\setminus T}$, the alternating coefficient becomes
\[
\sum_{H\subseteq\{j\in A\setminus T:b_j=0\}}(-1)^{|H|}=
\begin{cases}
1,&b_j>0\text{ for every }j,\\
0,&\text{otherwise}.
\end{cases}
\]
The surviving terms give \eqref{eq:ramification-formula}.
\end{proof}

\begin{definition}\label{def:boundary-coefficients}
For $J\subseteq S\subseteq[m]$, set
\begin{equation}\label{eq:AS-def}
A_{J,S,y}=\sum_{1\leq b_i<r_i,\ i\in S\setminus J}(p_S)_*\left(J_{J,y}|_{\mathcal R_S}\otimes\bigotimes_{i\in S\setminus J}\mathcal L_i^{-b_i}\right),\quad C_{S,y}=\sum_{J\subseteq S}(-1)^{|J|}y^{|S|-|J|}A_{J,S,y}.
\end{equation}
\end{definition}

The restriction $J_{J,y}|_{\mathcal R_S}$ is a class of vector bundles, although $I_J$ need not admit a flat connection on $\mathcal R_J$.

\begin{theorem}\label{thm:ordinary-formula}
With the preceding notation, the following statements hold.
\begin{enumerate}
\item The Hodge--Chern class on $X$ is
\begin{equation}\label{eq:ordinary-MHC}
\MHC_y([M'])=\sum_{S\subseteq[m]}(i_S)_*\bigl(C_{S,y}\lambda_y\Omega^1_{D_S}\bigr).
\end{equation}
\item The normalized Hirzebruch class is
\begin{equation}\label{eq:BZ}
\MHT_{1,*}([M'])=\sum_{S\subseteq[m]}(i_S)_*\left(\ch(\psi^2\For C_S)L(TD_S)\cap[D_S]\right),
\end{equation}
where $C_S=C_{S,1}$, and $\psi^2$ is the ordinary second Adams operation in complex topological $K$-theory.
\item If all local monodromy operators are unipotent and every $r_i=1$, then $C_{S,y}=(-1)^{|S|}J_{S,y}$ and \eqref{eq:BZ} contains the products of residues for all subsets $S$. 
\end{enumerate}
The sums in \eqref{eq:ordinary-MHC} and \eqref{eq:BZ} are independent of the allowed root orders. 
\end{theorem}

\begin{proof}
Apply Lemma~\ref{lem:root-ramification} to each $J_{J,y}$ in \eqref{eq:stack-coherent}, multiply by $(-1)^{|J|}$, and collect the terms supported on each ordinary intersection $D_S$. Their coefficient is $C_{S,y}$, which proves the first assertion. For a smooth complex variety $Y$ and a bundle class $B$, the Todd normalization gives
\begin{equation}\label{eq:todd-normalization}
\mathcal S_2\td_*(B\lambda_1\Omega_Y^1)=\ch(\psi^2\For B)L(TY)\cap[Y].
\end{equation}
This is the smooth normalization of \eqref{eq:body-smooth-todd}. Since closed pushforward preserves homological degree, the second assertion holds. The third follows because the ranges $1\leq b_i<r_i$ are empty when $r_i=1$. Finally, independence of the two sums is deduced by the canonical isomorphism \eqref{eq:graded-root-descent} for every root order tuple.
\end{proof}


\subsection{A smooth finite cover of the root stack}

The preceding calculation is intrinsic to the root stack. For the signature comparison in Section~\ref{sec:equiv}, we need a smooth variety with a finite group action. The original root stack need not admit such a presentation by a finite cover, so we enlarge the boundary. We then show that the additional divisors make no contribution to \eqref{eq:BZ}.

\begin{lemma}\label{lem:finite-root-cover}
Suppose $X$ is connected, smooth, and projective of positive dimension $n$, and the $D_i$ are smooth irreducible components of an SNC divisor. There is an enlarged reduced SNC divisor $B\supseteq D$, with positive root orders equal to $r_i$ on $D_i$, such that:
\begin{enumerate}
\item Its root stack admits a presentation $\mathcal R_B=[Y/H]$, where $Y$ is a smooth projective scheme, $H$ is finite, and $F:Y\to X$ is finite flat. The presentation gives concrete models for the tautological line bundles and their sections.
\item The pullback of the original variation extends from $Y\setminus F^{-1}(B)$ to $Y\setminus F^{-1}(D)$ and has unipotent monodromy along $(F^{-1}D)_{\mathrm{red}}$. Its canonical logarithmic extension has zero residue in every additional divisor direction. Adding these divisors does not change the intermediate extension on $X$.
\end{enumerate}
\end{lemma}

\begin{proof}
We use Kawamata's covering construction \cite[Theorem~17]{Kaw81} and its interpretation in terms of root stacks \cite[Lemma~4.2]{Sim11}. Put $I=\{i:r_i>1\}$. For each $i\in I$, choose an ample line bundle $A_i$ such that $A_i^{r_i}\otimes\mathcal O_X(-D_i)$ is very ample. By Bertini's theorem, we can choose $n$ smooth divisors $E_{ij}$ in this linear system so that
\[
B=D+\sum_{i\in I}\sum_{j=1}^nE_{ij}
\]
is reduced and SNC. We take the $r_i$th root along each $E_{ij}$.

Let $p:\mathcal R_B\to X$ be the root-stack projection, and let $M_i$ and $N_{ij}$ be the tautological line bundles associated with $D_i$ and $E_{ij}$. Since $\mathcal O_X(D_i+E_{ij})\simeq A_i^{r_i}$, the line bundle
\[
T_{ij}=M_i\otimes N_{ij}\otimes p^*A_i^{-1}
\]
has a specified trivialization of its $r_i$th power. Its normalized frames form a finite étale $\mu_{r_i}$-torsor $P_{ij}\to\mathcal R_B$. Taking their fiber product gives an $H$-torsor $Y\to\mathcal R_B$, where
\[
H=\prod_{i\in I}(\mu_{r_i})^n.
\]

We check that $Y$ has no stabilizers. At a point of $X$, write $\alpha_i$ and $\beta_{ij}$ for the inertia coordinates associated with $D_i$ and $E_{ij}$, taking the value $1$ when the corresponding divisor is absent. Their action on $P_{ij}$ has character $\alpha_i\beta_{ij}$. If $D_i$ contains the point, at least one $E_{ij}$ does not, since $n+1$ components of an SNC divisor cannot meet on an $n$-fold. Thus $\alpha_i\beta_{ij}=1$ for every $j$ forces $\alpha_i=1$ and then $\beta_{ij}=1$ for every $j$. The same conclusion holds when $D_i$ is absent. Hence the inertia acts freely on the torsor fibers.

The local root charts now show that $Y$ is a scheme finite flat over $X$ and that $\mathcal R_B=[Y/H]$. Since $Y\to\mathcal R_B$ is étale, $Y$ is smooth. It is projective because it is finite over $X$. The tautological line bundles and their sections pull back to $Y$, proving the first two assertions.

On $Y$, the local monodromy around the inverse image of $D_i$ is the $r_i$th power of the original monodromy operator and is therefore unipotent. The original variation is smooth across $E_{ij}\setminus D$, so its pullback extends across the additional divisors on $Y\setminus F^{-1}(D)$. At an intersection with $F^{-1}(D)$, the canonical extension remains logarithmic in the original boundary directions and has zero residue in each additional divisor direction. The auxiliary inertia acts trivially on the coefficients because the variation is pulled back from $X\setminus D$. Uniqueness and transitivity of intermediate extension show that adding the auxiliary divisors leaves the intermediate extension on $X$ unchanged.
\end{proof}

\begin{lemma}\label{lem:auxiliary}
    Let $B$ be the enlarged divisor of Lemma~\ref{lem:finite-root-cover}, and let $C_{S,y}^B$ be the coefficients defined by \eqref{eq:AS-def} using all components of $B$. Then the following statements hold:
    \begin{enumerate}
        \item If $S$ contains an additional component, then $C_{S,y}^B=0$.
        \item If $S$ contains only original components, then $C_{S,y}^B$ equals the coefficient $C_{S,y}$ of the original divisor after forgetting the additional roots.
    \end{enumerate}
    Both equalities hold after pushforward to the coarse space and taking invariants under the entire root group.
\end{lemma}

\begin{proof}
    Let $v$ be an index of an additional divisor. The residue $R_v$ of the extended coefficient is zero, so $I_J=0$ whenever $v\in J$. Suppose $v\in S\setminus J$. Both $I_J$ and its filtration come from the root stack with the $v$th root forgotten: the connection has neither an exponent nor a residue in this direction, and inertia acts trivially on the coefficients, including at crossings. For $1\leq b_v<r_v$, the corresponding term in \eqref{eq:AS-def} is therefore the invariant part of the pushforward of a pulled-back bundle tensored with $\mathcal L_v^{-b_v}$. Its $\mu_{r_v}$-character is nontrivial, so the projector onto invariants under the full group annihilates it. When $r_v=1$, the sum is empty. This proves (1).
    
    For (2), the original pushforward is given by pushing a bundle pulled back from the stack with the additional roots forgotten to the coarse space, since the invariant part of the pushforward of the structure sheaf in each forgotten root direction is the structure sheaf. Thus the equality for every original $J\subseteq S$ is established by the projection formula. Then (2) follows from substituting these equalities into \eqref{eq:AS-def}.
\end{proof}


\section{Rees deformations of self-dual intersection complexes}\label{sec:paired}

On a smooth manifold transverse to the divisor, the local structure of the intersection complex is described by a quiver whose vertices correspond to the images of products of residues introduced in \S\ref{sec:hodge}. In this section, using the monodromy filtrations, we construct a Rees family of self-dual complexes which recovers the original intersection complex when all parameters are equal to one. On a face where a parameter vanishes, the arrows in the remaining normal directions vanish, and the resulting complex decomposes into a direct sum of complexes supported on the intersections of divisor components. We then relate the pairing on each summand to the Hodge filtration on the corresponding residue image. This relation will be used to establish the signature formula in \S\ref{sec:equiv}.

Throughout this section, $p=2k+1\geq3$ and $\mathbb V$ is a polarized rational variation of Hodge structure of odd weight $w$ with unipotent local monodromy. Denote its underlying real local system by $\mathbb V_\R$ and its polarization by $S_{\mathbb V}$. We put $Q=\epsilon_wS_{\mathbb V}$, where $\epsilon_w=(-1)^{w(w+1)/2}$, and use the Weil operator on the second argument in the positivity condition. Thus $Q$ is alternating. If $T$ is an oriented smooth real $2p$-manifold with a normal crossing divisor, $\IC'_T(\mathbb V_\R)$ denotes the unshifted middle-perversity intersection complex; its perverse normalization is $\IC'_T(\mathbb V_\R)[p]$. The form $Q$ and integration over the oriented smooth strata induce its pairing. We write $\mathbb D$ for Verdier duality. We allow components of the divisor across which the variation extends smoothly.


\subsection{The normal complex and its Verdier pairing} \label{subsec:normal-verdier}

Let $C$ be a closed oriented smooth manifold of real dimension $2(p-r)$, where $1\leq r\leq p$. For Hermitian line bundles $L_1,\ldots,L_r$ on $C$, take a disk neighborhood $T$ of the zero section of $\bigoplus_iL_i$, with projection $\pi:T\to C$. Write $[r]=\{1,\ldots,r\}$. In local fiber coordinates $z_i$ and for $J\subseteq [r]$, put
\[
    T_i=\{z_i=0\}, \quad T_J=\bigcap_{j\in J}T_j, \quad T^\circ=T\setminus\bigcup_iT_i.
\]
In particular, $T_\varnothing=T$ and $T_{[r]}=C$. We orient $T$ by placing the complex normal directions in the order $L_1,\ldots,L_r$, followed by the given orientation of $C$. On the unit circle bundle of each $L_i$, choose a connection form $\eta_i$ such that its integral over each positively oriented fiber is one. Write $d\eta_i=\pi^*\Omega_i$, where $\Omega_i$ is the curvature form of the chosen connection on $L_i$.

Let $N_i$ be the logarithm of monodromy of $\mathbb V_\R$ around the $i$th positive meridian. The monodromy operators commute on each normal torus, and hence so do their logarithms. Let $P_{\theta_i}$ denote parallel transport through $\theta_i$ turns in the $i$th normal direction. The corrected transport $P_{\theta_i}\exp(-\theta_iN_i)$ is periodic of period one. These corrected transports, together with radial parallel transport, identify the coefficient spaces over each punctured fiber of $\pi$, giving a smooth real vector bundle $E$ on $C$. Differentiating the exponential gives the term $-N_i\,d\theta_i$ in the fiber direction. Thus, the flat connection on $T^\circ$ takes the form
\[
\pi^*\nabla_E-\sum_{i=1}^r\eta_iN_i,
\]
where $\nabla_E$ is a connection on $E$. The logarithms $N_i$ and the form $Q$ are parallel with respect to $\nabla_E$, and each $N_i$ is skew-adjoint with respect to $Q$. By flatness and the identity $d\eta_i=\pi^*\Omega_i$, we have
\[
0=\left(\pi^*\nabla_E-\sum_{i=1}^r\eta_iN_i\right)^2
=\pi^*\left(\nabla_E^2-\sum_{i=1}^r\Omega_iN_i\right).
\]
Consequently,
\[
\nabla_E^2=\sum_{i=1}^r\Omega_iN_i.
\]

We use the logarithms $N_1,\ldots,N_r$ to construct a representation of the $r$-dimensional cube with arrows in both directions along each edge.

\begin{definition}\label{def:normal-diagram}
The vertices of the quiver are indexed by the subsets $J\subseteq[r]$. At each vertex $J$, we define a vector bundle $M_J$ with a bilinear form $q_J$ by
\begin{equation}\label{eq:normal-images}
N_J=\prod_{j\in J}N_j,\quad M_J=\im N_J,\quad q_J(N_Jx,N_Jy)=(-1)^{|J|}Q(x,N_Jy).
\end{equation}
For $J=\varnothing$, we take $M_\varnothing=E$ and $q_\varnothing=Q$. For each $i\notin J$, the arrows between the vertices $J$ and $J\cup\{i\}$ are given by
\[
M_J\mathrel{\substack{\xrightarrow{\hspace{.5em}c_i\hspace{.5em}}\\[-0.6ex]\xleftarrow[\hspace{.5em}v_i\hspace{.5em}]{}}}M_{J\cup\{i\}},
\]
where $c_i=N_i|_{M_J}$ and $v_i$ is the inclusion.
\end{definition}

Since $N_J^*=(-1)^{|J|}N_J$, we have $\ker N_J=(\im N_J)^\perp$. It follows that $q_J$ is well defined, nondegenerate, and $(-1)^{|J|+1}$-symmetric. For each $i\notin J$, we have
\begin{equation}\label{eq:cube-relations}
q_{J\cup\{i\}}(c_ix,y)=-q_J(x,v_iy),\quad v_ic_i=N_i|_{M_J},\quad c_iv_i=N_i|_{M_{J\cup\{i\}}}.
\end{equation}
All squares involving distinct indices commute, whether they involve two forward arrows, two backward arrows, or one forward and one backward arrow. The induced connection $\nabla_J$ on $M_J$ has curvature $\nabla_J^2=\sum_i\Omega_iN_i^J$, where $N_i^J=v_ic_i$ for $i\notin J$ and $N_i^J=c_iv_i$ for $i\in J$. We write $N_i$ for $N_i^J$ whenever the vertex $J$ is clear from the context.

The same relations make sense for families of diagrams. In the local complexes below, a subset $O\subseteq[r]$ specifies the directions in which the normal disk is punctured.

For a vector bundle $M$ on $C$, denote by $\Omega_C^a(M)$ the sheaf of smooth $M$-valued $a$-forms on $C$, with the convention that $\Omega_C^a(M)=0$ unless $0\leq a\leq\dim_\R C$. Given formal exterior generators $e_1,\ldots,e_r$, we write $e_S=e_{i_1}\wedge\cdots\wedge e_{i_s}$ for $S=\{i_1<\cdots<i_s\}\subseteq[r]$, with $e_\varnothing=1$.

\begin{definition}\label{def:partial-inversion}
For a subset $O\subseteq[r]$, we define the complex $(K_O,D_O)$ as follows. Its degree-$k$ term is
\[
K_O^k=\bigoplus_{S\subseteq[r]}\Omega_C^{k+r-|S|}(M_{S\setminus O})e_S.
\]
We set $(c_i^O,v_i^O)=(c_i,v_i)$ if $i\notin O$ and $(c_i^O,v_i^O)=(N_i,\id)$ if $i\in O$. For $i\in[r]$ and $S\subseteq[r]$, put $\varepsilon(i,S)=(-1)^{\#\{s\in S:s<i\}}$. The differential $D_O^k:K_O^k\to K_O^{k+1}$ is defined componentwise by
\begin{align*}
(D_O^kx)_S
={}&\nabla x_S+(-1)^{k+r-|S|+1}\sum_{i\in S}\varepsilon(i,S)c_i^O(x_{S\setminus\{i\}})\\
&+(-1)^{k+r-|S|}\sum_{i\notin S}\varepsilon(i,S)\Omega_i\wedge v_i^O(x_{S\cup\{i\}}),
\end{align*}
where $x=\sum_{S\subseteq[r]}x_Se_S\in K_O^k$ and $\nabla$ denotes the exterior covariant derivative on the corresponding coefficient bundle.
\end{definition}

Denote by $d_O$ the operator of exterior multiplication with the forward maps $c_i^O$, and by $J_i$ the contraction operator associated with $v_i^O$. We use the sign convention that an odd operator acquires a factor of $(-1)^a$ when it passes a form of degree $a$. With this convention, we can write the differential as
\begin{equation}\label{eq:cartan}
D_O^k=\left.\left(\nabla+d_O-\sum_i\Omega_iJ_i\right)\right|_{K_O^k}.
\end{equation}
For $i\notin O$, the restriction map $K_O\to K_{O\cup\{i\}}$ is given on the $S$-summand by the identity if $i\notin S$ and by $v_i$ if $i\in S$. The commutativity of the squares and the relations in \eqref{eq:cube-relations} imply that this is a chain map. Taking into account the exterior signs, we also obtain
\[
d_O^2=0,\quad J_i^2=0,\quad J_iJ_j+J_jJ_i=0,\quad d_OJ_i+J_id_O=N_i.
\]
Since all the arrows are parallel and $d\Omega_i=0$, the cross terms involving $\nabla$ vanish. It follows that
\[
\begin{aligned}
D_O^2
&=\nabla^2-\sum_i\Omega_i(d_OJ_i+J_id_O)
+\sum_{i,j}\Omega_i\wedge\Omega_jJ_iJ_j\\
&=\sum_i\Omega_iN_i-\sum_i\Omega_iN_i=0.
\end{aligned}
\]

Choose local circle coordinates $\theta_i$ and write $\eta_i=d\theta_i+a_i$, where the pullbacks of $a_i$ from $C$ are understood. The connection $\nabla_0=\nabla-\sum_i a_iN_i$ is flat. Consider the operator
\begin{equation}\label{eq:cartan-change}
\mathcal C_a=\prod_{i=1}^r(1+a_iJ_i).
\end{equation}
The factors in this product have degree zero and commute with one another. Using the identity $[\nabla_0+d_O,a_iJ_i]=\Omega_iJ_i-a_iN_i$, we obtain
\[
\begin{aligned}
\mathcal C_a(\nabla_0+d_O)\mathcal C_a^{-1}
&=\nabla_0+d_O-\sum_i(\Omega_iJ_i-a_iN_i)\\
&=\nabla+d_O-\sum_i\Omega_iJ_i=D_O.
\end{aligned}
\]

For a nilpotent endomorphism $N$, define
\[
h(N)=\frac{e^N-\id}{N}=\sum_{m\geq 0}\frac{N^m}{(m+1)!}.
\]
Since $N$ is nilpotent, the sum is finite. Moreover, $h(N)$ has constant term one and hence is invertible. In the quiver description below, we denote the monodromy by $T_i=e^{N_i}$ and set $h_i=h(N_i)$. Thus $h_i$ is invertible and $N_ih_i=T_i-\id$.

On each edge $J\subset J\cup\{i\}$, define
\[
\operatorname{can}_i=c_i,\quad \operatorname{var}_i=h_iv_i.
\]
It follows from \eqref{eq:cube-relations} that
\[
\operatorname{var}_i\operatorname{can}_i=T_i|_{M_J}-\id,\quad
\operatorname{can}_i\operatorname{var}_i=T_i|_{M_{J\cup\{i\}}}-\id.
\]
The resulting squares commute, and both $\id+\operatorname{var}_i\operatorname{can}_i$ and $\id+\operatorname{can}_i\operatorname{var}_i$ are invertible. Thus the diagram satisfies the conditions in the description of perverse sheaves on a normal polydisk given by Galligo, Granger and Maisonobe \cite[\S{IV}.1 and Propositions~IV.3.1--IV.3.2]{GGM85a}. Although their construction is given over $\C$ in terms of sectors and quiver maps, the same construction works over $\R$ for a real diagram, and the local isomorphisms can be checked after complexification. We describe the construction in the case of a disk in order to make explicit the attaching map and the sign of the pairing.

To describe the attaching maps and the Verdier pairing explicitly, we first consider the case of a single disk and then iterate the construction in the normal directions.
In the case of a single disk, the quiver has two vertices with coefficients $E$ and $F=M_{\{1\}}$. Write $c=c_1$, $v=v_1$, and $N=vc=N_1$. The stalk complex at the center and the logarithmic link complex are
\[
K=[E\xrightarrow{c}F],\quad B=[E\xrightarrow{N}E],
\]
both concentrated in degrees $-1$ and $0$. The relation $vc=N$ gives a chain map $\alpha=(\id,v):K\to B$, which is the attaching map.

Denote by $j$ and $i$ the inclusions of the punctured disk and its center, respectively, and by $\mathcal V$ the local system on the punctured disk shifted by $[1]$. The realization of the quiver on the disk is given by
\begin{equation}\label{eq:elementary-fiber}
\mathcal P^{(1)}=\fib\left(Rj_*\mathcal V\oplus i_*K\xrightarrow{(-\operatorname{res},\alpha)}i_*B\right),
\end{equation}
where $\fib$ denotes the homotopy fiber. The map $\operatorname{res}$ is obtained by restriction to the circle followed by the inverse of the comparison map $(\id,h(N))$ from $B$ to the circle cochain complex (Lemma~\ref{lem:holonomy-gluing}).

We now return to the general case of $r$ normal directions. Denote the closed and open inclusions by $i_C:C\to T$ and $j_C:T\setminus C\to T$, respectively. To describe the link and costalk along $C$, we introduce the following two complexes.

\begin{definition}\label{def:normal-attaching}
The restriction maps among the complexes $K_O$ give rise to an augmented \v{C}ech complex. We define
\[
L=\operatorname{Tot}_{\check C}(K_O:O\ne\varnothing),\quad
Z=\fib(K_\varnothing\to L),
\]
where $K_\varnothing\to L$ is the augmentation map. We call $L$ and $Z$ the link complex and the costalk complex, respectively.
\end{definition}


\begin{proposition}\label{prop:paired-cube}
The complexes $K_O$, together with their restriction maps, determine a constructible complex $\mathcal P$ on $T$ with the following properties:
\begin{enumerate}
\item We have $i_C^*\mathcal P\simeq K_\varnothing$ and $i_C^!\mathcal P\simeq Z$. For each nonempty subset $O\subseteq[r]$, the link complex obtained by puncturing the directions indexed by $O$ is $K_O$. The link along $C$ is represented by the total complex $L$.
\item The complex $\mathcal P[p-r]$ admits a perfect symmetric Verdier pairing whose restriction to $T^\circ$ agrees with the pairing induced by $Q$. This pairing is compatible with the original coefficient maps, restrictions to normal strata, and degreewise locally split exact diagrams.
\item If $c_i=v_i=0$ for every $i$, then $\mathcal P[p-r]$ decomposes as a direct sum indexed by $J\subseteq[r]$. The summand indexed by $J$ is supported on $T_J$, with coefficient $M_J$, shift $[p-|J|]$, and pairing $(-1)^{\binom{|J|}{2}}q_J$.
\end{enumerate}
\end{proposition}

\begin{proof}
(1) In a flat frame, the term of normal degree $a$ before shifting is the direct sum of the sheaves indexed by $J$ with $|J|=a$, and the differential is the signed sum of the forward arrows \cite[\S\S{III.3} and IV.2]{GGM85a}. Restricting these sheaves to $C$ gives the corresponding coefficients $M_J$. Taking the normal shift $[r]$ and the de Rham resolution along $C$, we obtain $K_\varnothing$ in this frame.

When the $i$th disk is punctured, the corresponding two-term complex is replaced by the circle complex with differential $T_i-\id$. Under the comparison map $(\id,h_i)$, the differential $N_i$ becomes $T_i-\id$, and the attaching map $(\id,v_i)$ becomes $(\id,h_iv_i)$. Applying this comparison in the order of the normal coordinates gives $K_O$ in a flat frame, with the exterior signs and restriction maps specified in Definition~\ref{def:partial-inversion}.

We now show that the local realizations glue to a complex on $T$. Recall that the arrows are parallel along $C$. In each local frame, the operator in \eqref{eq:cartan-change} conjugates the flat differential to $D_O$ and commutes with the restriction maps. The comparison with circle cochains is given by the angular forms and the corrected parallel transport on the normal bundles. The calculation with angular forms in the proof of Lemma~\ref{lem:paired-transfer} shows that these comparisons are compatible on overlaps. Hence the local complexes glue to a constructible complex $\mathcal P$ on $T$.

The open sets $T\setminus T_i$ cover $T\setminus C$, and the complexes associated with their nonempty intersections are precisely the $K_O$. It follows that
\[
i_C^*Rj_{C*}j_C^*\mathcal P\simeq L=\operatorname{Tot}_{\check C}(K_O:O\ne\varnothing).
\]
Applying $i_C^*$ to the localization triangle, we obtain the triangle
\[
i_C^!\mathcal P\to i_C^*\mathcal P\to i_C^*Rj_{C*}j_C^*\mathcal P
\]
and therefore
\[
i_C^!\mathcal P\simeq\fib(K_\varnothing\to L)=Z.
\]

(2) Consider the dual diagram
\begin{equation}\label{eq:diagram-dual}
(\mathbb DM)_J=M_J^\vee,\quad c_i^{\mathbb D}=-v_i^*,\quad v_i^{\mathbb D}=c_i^*.
\end{equation}
By \eqref{eq:cube-relations} and the opposite symmetries of the forms on adjacent vertices, the maps $q_J^\flat:M_J\to M_J^\vee$, $x\mapsto q_J(x,-)$, define an isomorphism of diagrams $q^\flat:M\to\mathbb DM$. We show that its realization gives the required Verdier pairing.

Consider the realization \eqref{eq:elementary-fiber} on a single disk and a second diagram $E'\xrightarrow{c'}F'\xrightarrow{v'}E'$. Denote by $W_0$ the dualizing complex in the remaining directions. For closed pairings $a:E\otimes E'\to W_0$ and $b:F\otimes F'\to W_0$, the adjunction relations are
\begin{equation}\label{eq:elementary-adjoint}
b(cx,y)=-a(x,v'y),\quad b(x,c'y)=a(vx,y).
\end{equation}
For our vertex forms, the second follows from the first by transposition. Taking the costalk in \eqref{eq:elementary-fiber} gives
\begin{equation}\label{eq:one-costalk}
E\xrightarrow{(c,-\id)}F\oplus E\xrightarrow{(-v,-N)}E
\end{equation}
in degrees $-1,0,1$. The projection $(f,e)\mapsto f+ce$ contracts this complex onto $[F\xrightarrow{-v}E]$ in degrees $0,1$. Define its pairing with the stalk $K'=[E'\xrightarrow{c'}F']$ by
\[
\beta((f,e),g)=b(f+ce,g)=b(f,g)-a(e,v'g),\quad \beta(u,y)=a(u,y),
\]
where $(f,e)\in F\oplus E$, $g\in F'$, and $u\in E$ and $y\in E'$ have normal degrees $1$ and $-1$, respectively. The pairing $\ell$ between the logarithmic link complexes $B$ and $B'=[E'\xrightarrow{N'}E']$, where $N'=v'c'$, has components $\ell_{-1,0}=-a$ and $\ell_{0,-1}=a$. All other components of $\beta$ and $\ell$ are zero. On the punctured disk we take the pairing induced by $a$, and the minus sign on $\operatorname{res}$ in \eqref{eq:elementary-fiber} gives the attaching homotopy $-b$ (compare \cite[Lemma~3.6]{Saito89}).

By \eqref{eq:elementary-adjoint} and $vc=N$, we have
\[
a(-vf-Ne,y)+b(f+ce,c'y)=a(-vf-Ne+v(f+ce),y)=0.
\]
This gives the chain equation for $\beta$, while that for $\ell$ follows from $a(Nx,y)=-a(x,N'y)$. Compatibility with the attaching maps is precisely \eqref{eq:elementary-adjoint}. By recollement, these data give a morphism from the first realization to the Verdier dual of the second. It is an isomorphism when $a$ and $b$ are perfect, since the pairing is perfect on the punctured disk and the contracted costalk is dual to the closed stalk of the second diagram.

The three types of commuting squares, together with \eqref{eq:elementary-adjoint}, ensure compatibility with the pairing and the attaching homotopy in each remaining direction. Iteration in the fixed order realizes the dual diagram \eqref{eq:diagram-dual} and the isomorphism $q^\flat$. In each circle frame, we transport the pairing, including its mixed terms, by $\mathcal C_a$ in \eqref{eq:cartan-change}.

It remains to check the symmetry of the pairing. Applying the duality in \eqref{eq:diagram-dual} twice changes the signs of both arrows. At the vertex $M_J$, the biduality sign is $(-1)^{r-|J|}$, while the form satisfies $q_J^t=(-1)^{|J|+1}q_J$. After taking the tangential shift into account, the symmetry sign is
\[
(-1)^{r-|J|}(-1)^{|J|+1}(-1)^{p-r}=(-1)^{p+1}=1.
\]
On the cones, the pairing is homotopic to its transpose. Averaging the two gives a symmetric representative of the same equivalence. A permutation of the normal directions introduces the usual exterior signs, which satisfy the braid relations.

By Lemma~\ref{lem:holonomy-gluing}, the restriction of the pairing to $T^\circ$ agrees with the pairing induced by $Q$. Lemma~\ref{lem:paired-transfer}, applied to the pairing constructed above, gives its description in terms of recollement along $C$, including the higher homotopies associated with the attaching maps.

(3) Suppose that all the arrows vanish. The quiver then decomposes as the direct sum of its vertices, and the operations in \eqref{eq:elementary-fiber} preserve this decomposition. On a single disk, the attaching map is $\alpha=(\id,0)$. Cancelling the cone of the identity leaves the smooth complex with coefficient $E$ and the complex supported at the center with coefficient $F$. Repeating this cancellation in all $r$ normal directions gives, for each $J\subseteq[r]$, the summand supported on $T_J$ with coefficient $M_J$ and shift $[p-|J|]$. Reordering the $|J|$ normal trace factors introduces the sign $(-1)^{\binom{|J|}{2}}$, so the pairing on this summand is $(-1)^{\binom{|J|}{2}}q_J$, as claimed.
\end{proof}

\begin{lemma}\label{lem:original-intermediate-extension}
Let $j:T^\circ\hookrightarrow T$ be the open inclusion. For the original residue diagram of Definition~\ref{def:normal-diagram}, there is an isomorphism
\[
\mathcal P[p-r]\simeq j_{!*}(\mathbb V_\R[p])=\IC'_T(\mathbb V_\R)[p]
\]
under which the Verdier pairing of Proposition~\ref{prop:paired-cube} corresponds to the pairing induced by $Q$. Moreover, this isomorphism preserves the stalks, costalks, and attaching maps in every chart obtained by puncturing normal coordinates.
\end{lemma}

\begin{proof}
Since $M_{J\cup\{i\}}=N_iM_J$, each $c_i$ is surjective. Moreover, $h_iv_i$ is injective, as $h_i$ is invertible and $v_i$ is the inclusion. Any subobject supported on the boundary has zero open vertex, and the injectivity of the backward arrows forces all its other vertices to vanish. Similarly, the surjectivity of the forward arrows rules out nonzero quotients supported on the boundary. By the quiver description \cite[\S{IV}.3]{GGM85a}, these properties characterize the intermediate extension. The coefficients at its vertices are precisely the $M_J$, since
\[
\im\prod_{j\in J}(T_j-\id)=\im\left(N_J\prod_{j\in J}h_j\right)=M_J.
\]
The same argument applies over $\R$, since all the arrows are real and the vanishing of a real subobject or quotient can be checked after complexification. Combining the normal shift $[r]$ with the tangential shift $[p-r]$ gives the required shift $[p]$.

By Proposition~\ref{prop:paired-cube}(2), the two pairings agree on $T^\circ$. Since Verdier duality commutes with intermediate extension and $j_{!*}$ is fully faithful, the two pairings also agree on $T$. Restricting to any partially punctured chart and applying the localization triangle gives the compatibility with stalks, costalks, and attaching maps.
\end{proof}

We now compute the natural map $i_C^!\mathcal P\to i_C^*\mathcal P$ and the exceptional restriction of the Verdier pairing. The calculation is relative to the complement of the divisor. In the fiber $Z$ of Definition~\ref{def:normal-attaching}, the summand indexed by $(O,S)$ has coefficient $M_{S\setminus O}$ and lies in normal degree $|O|+|S|-r$. Placing the \v{C}ech degrees before the exterior degrees introduces the sign
\[
\chi(O,S)=(-1)^{\sum_{i\in O}\#\{s\in S:s<i\}+\sum_{i\in O}(i-1)+\sum_{i\in S}(i-1)}.
\]
For $A\subseteq[r]$, denote by $c_A$ the composite of the forward arrows indexed by $A$, which is independent of their order, and set $\Omega_A=\prod_{i\in A}\Omega_i$. For $A=\varnothing$, both products are understood to be the identity. For $J\subseteq[r]$, write $J^c=[r]\setminus J$ and set
\[
\mu_J=(-1)^{\binom r2+\binom{|J^c|}{2}+\sum_{i\in J^c}(i-1)}.
\]


\begin{definition}\label{def:contracted-costalk}
We define the complex $C^!$ by
\[
(C^!)^k=\bigoplus_{O\subseteq[r]}\Omega_C^{k-|O|}(M_{[r]\setminus O}).
\]
Thus the summand indexed by $O$ has coefficient $M_{[r]\setminus O}$ in normal degree $|O|$. On a coefficient $x$ in this summand, the operators $d^!$ and $J_i^!$ are given by
\[
(d^!x)_{O\cup\{i\}}=-\varepsilon(i,O)v_ix\quad(i\notin O),\quad (J_i^!x)_{O\setminus\{i\}}=-\varepsilon(i,O)c_ix\quad(i\in O).
\]
The other components vanish. The differential on $C^!$ is $\nabla+d^!-\sum_i\Omega_iJ_i^!$, with the sign convention of \eqref{eq:cartan}.

We define graded maps $P:Z\to C^!$ and $I:C^!\to Z$ by their components
\begin{align}\label{eq:costalk-P}
P_{O,S}&=(-1)^{\binom r2}\chi(O,S)c_{O\setminus S}\quad \text{if }O\cup S=[r],\\
I_{O,A}&=(-1)^{\binom r2}\chi(O\setminus A,[r]\setminus A)\Omega_A \quad \text{for }A\subseteq O.
\end{align}
Here $P_{O,S}$ maps the $(O,S)$-summand of $Z$ to the $(O\cap S)$-summand of $C^!$, while $I_{O,A}$ maps the $O$-summand of $C^!$ to the $(O\setminus A,[r]\setminus A)$-summand of $Z$ by exterior multiplication with $\Omega_A$ and the indicated sign. All other components are zero.
\end{definition}

\begin{proposition}\label{prop:costalk}
With the notation above, the costalk complex and its pairing with $K_\varnothing$ have the following properties:
\begin{enumerate}
\item The maps $I$ and $P$ are chain maps. And there is a homotopy $h$ such that
\[
PI=1,\quad 1-IP=Dh+hD,
\]
where $D$ denotes the differential on $Z$. 
\item Under this contraction, the natural map from the costalk to the stalk is represented by a map $C^!\to K_\varnothing$ whose component on $M_J$ is
\begin{equation}\label{eq:euler-component}
\rho_J=(-1)^{\binom r2+\sum_{j\in J}(j-1)}\Omega_{[r]\setminus J}\id_{M_J}.
\end{equation}
\item With respect to the chosen order of the normal and tangential orientations, the pairing between $C^!$ and $K_\varnothing$ is diagonal, with component on $M_J$ given by
\begin{equation}\label{eq:costalk-form}
\mu_Jq_J.
\end{equation}
Composing this pairing with $P$ in the first variable gives the exceptional restriction of the Verdier pairing, whose components are given by \eqref{eq:whole-costalk-form}.
\end{enumerate}
The contraction and the pairing are compatible with puncturing normal coordinates and with restriction in the parameters. The comparisons arising from changes in the order of the normal directions are compatible up to higher homotopy.
\end{proposition}

\begin{proof}
We first consider the contraction on a single disk. Write $E=M_\varnothing$, $F=M_{\{1\}}$, $c:E\to F$, $v:F\to E$, and $N=vc$ as in \eqref{eq:one-costalk}. Denote the four components $(O,S)=(0,0),(0,1),(1,0),(1,1)$ by $A,F,U,V$, respectively, with degrees $-1,0,0,1$. Before introducing the connection and curvature terms, the nonzero components of $d$ and $J$ are
\[
dA=(cA,-A),\quad d(F,U)=-vF-NU,\quad J(F)=vF\text{ in }A,\quad J(V)=-V\text{ in }U.
\]
The projection onto $[F\xrightarrow{-v}E]$ and the inclusion are given by
\[
p(F,U)=F+cU,\quad p(V)=V,\quad I(F)=F,\quad I(V)=V+\Omega A.
\]
Define $s$ by $s(F,U)=-U$ in the $A$ component and $s=0$ in the other degrees. On the smaller complex, we have $d^!F=-vF$, $J^!(V)=-cV$, and $D^!=\nabla+d^!-\Omega J^!$. For instance, for $x\in E$ in the $V$ component, the contributions of $d$ and $-\Omega J$ to $DI(x)$ in $F\oplus U$ are
\[
(0,\Omega x)+(\Omega cx,-\Omega x)=(\Omega cx,0),
\]
which agrees with the corresponding contribution to $ID^!(x)$. Using $vc=N$ on the other components, we obtain $pD=D^!p$, $DI=ID^!$, $pI=1$, and
\begin{equation}\label{eq:one-normal-contraction}
1-Ip=Ds+sD.
\end{equation}
Indeed, the right-hand side sends $A$ to $A$, $(F,U)$ to $(-cU,U)$, and $V$ to $-\Omega A$ in the corresponding copy of $E$. Since the arrows are parallel, these identities also hold on forms with the total Koszul signs.

We now apply the contraction in each normal direction. Put $P_i=I_ip_i$, where $I_i$ and $p_i$ are the inclusion and projection for the $i$th disk. By the commuting square relations, $P_iP_j=P_jP_i$ and $P_js_i=s_iP_j$ for $i\ne j$. Thus the homotopy
\[
h=s_r+P_rs_{r-1}+P_rP_{r-1}s_{r-2}+\cdots+P_r\cdots P_2s_1
\]
satisfies $Dh+hD=1-P_r\cdots P_1$ by telescoping. The projection vanishes unless $O\cup S=[r]$, in which case the coefficient map is $c_{O\setminus S}$. In the inclusion, choosing the curvature terms indexed by $A\subseteq O$ gives the factor $\Omega_A$.

It remains to account for the signs arising from the order of the \v{C}ech and normal degrees. Adjoining $i$ to $O$ multiplies $\chi(O,S)$ by $(-1)^{\#\{s\in S:s<i\}-(i-1)}$, whereas adjoining $i$ to $S$ multiplies it by $(-1)^{\#\{o\in O:o>i\}+i-1}$. Since the projection at $(\varnothing,[r])$ is the identity and $\chi(\varnothing,[r])=(-1)^{\binom r2}$, these sign relations give the formulas in \eqref{eq:costalk-P}. The identities for the single-disk contractions therefore give $PI=1$ and $1-IP=Dh+hD$. The natural map $C^!\to K_\varnothing$ is obtained by composing $I$ with the projection onto the closed stalk. This projection selects the term $A=O$ in the formula for $I$ in \eqref{eq:costalk-P}. Taking $O=J^c$, we obtain \eqref{eq:euler-component}. Hence the statements in (1) and (2) are proved. 

Note that under the projection $p$, the disk pairing of Proposition~\ref{prop:paired-cube} pairs $F+cU$ with $F$ and the remaining $E$ with $E$, by \eqref{eq:elementary-adjoint} and \eqref{eq:cube-relations}. Thus the contraction gives the full pairing and its restriction to the punctured disk.

In the case of several normal directions, ordering the trace factors at the top vertex gives $\mu_{[r]}=(-1)^{\binom r2}$. For $i\in J$, the reverse differential has sign $-(-1)^{\#\{o\in J^c:o<i\}}$ and starts in degree $r-|J|$, while the forward differential has sign $(-1)^{\#\{j\in J\setminus\{i\}:j<i\}}$. The chain equation for the pairing therefore gives the recurrence
\[
\mu_{J\setminus\{i\}}=(-1)^{r-|J|+i-1}\mu_J.
\]
The contraction terms give the same relation. Interchanging two deletions changes the exponent by an even integer, so the recurrence together with its initial value gives \eqref{eq:costalk-form}.

To recover the pairing on $Z$, we compose with $P$ in the first variable. If $O\cup S=[r]$, put $J=O\triangle S$, so that $J^c=O\cap S$. In the product of $\mu_J$ and the sign of $P_{O,S}$, the linear terms in the exponent sum modulo two to $\sum_{i=1}^r(i-1)=\binom r2$. Hence the pairing of the $(O,S)$-summand with $M_{O\triangle S}\subseteq K_\varnothing$ is given by
\begin{equation}\label{eq:whole-costalk-form}
(-1)^{\binom r2+\binom{|O\cap S|}{2}+\#\{(s,o)\in S\times O:s<o\}}q_{O\triangle S}(c_{O\setminus S}x,y).
\end{equation}
All other components vanish. The shift $[p-r]$ gives the Verdier pairing over $C$, whose real dimension is $2(p-r)$. So (3) is proved.

Finally, denote by $\partial$ the differential on the complex of homomorphisms. Exchanging two adjacent contractions changes $h$ by $\partial(-s_is_j)$ with the preceding $P$-factors. More generally, the Leibniz rule gives
\[
\partial(s_{i_1}\cdots s_{i_k})=\sum_{\nu=1}^k(-1)^{\nu-1}s_{i_1}\cdots s_{i_{\nu-1}}(1-P_{i_\nu})s_{i_{\nu+1}}\cdots s_{i_k}.
\]
These products give the required higher homotopies. Compatibility with restriction in the normal directions follows from the commuting squares, and compatibility with specialization follows from the fact that the formulas are polynomial in the arrows and curvatures.
\end{proof}


\subsection{Monodromy filtrations and Rees families}

To compare the monodromy filtrations on adjacent vertices, we use the induced polarization on each residue image $M_J=\im N_J$. We first determine the sign of this polarization. The same form will be used in the computation of the bundle class on the stratum.

\begin{lemma}\label{lem:polarized-images}
Let $(V_\R,F_\infty,W(N),S)$ be the polarized limiting mixed Hodge structure of a variation of weight $w$, where $N=\sum_iN_i$ is the sum of the commuting monodromy logarithms $N_1,\ldots,N_r$. For $J\subseteq[r]$, put $a=|J|$, $N_J=\prod_{j\in J}N_j$, and $I_J=\im N_J$. In expressions involving the Hodge filtration, $I_J$ is understood to be complexified. Define
\begin{equation}\label{eq:image-polarization}
F_J^b=I_J\cap F_\infty^{b-a},\quad S_J(N_Jx,N_Jy)=S(x,N_Jy).
\end{equation}
With the induced weight filtration and the target Tate twist $(-a)$, the mixed Hodge structure on $I_J$ is centered at weight $w+a$ and is polarized by $S_J$ with respect to every interior element of the original monodromy cone. Moreover,
\[
N_JF_\infty^b=I_J\cap F_\infty^{b-a}.
\]
The form $S_J$ is nondegenerate and $(-1)^{w+a}$-symmetric. Its construction commutes with restriction to further intersections.
\end{lemma}

\begin{proof}
In the $\R$-split case, each $I_J$ carries a mixed Hodge structure polarized by every interior element of the monodromy cone \cite[Theorem~6.11]{CK89}. For the descent of the polarization to the image of a single operator, see also \cite[Theorem~3.2]{Cat08}. Since the functorial real splitting commutes with each $N_i$, the same assertion holds for the original limiting structure. Before twisting, the image has center $w-a$, which becomes $w+a$ after the target Tate twist $(-a)$. With this twist, $N_J$ is a morphism of mixed Hodge structures, so $N_JF_\infty^b=F_J^b$ by strictness with respect to the Hodge filtration \cite[Theorem~1.2.10(iii)]{Deligne71}.

With the Weil operator on the second argument and $N_J$ in place of $\prod_{j\in J}(-N_j)$, the total sign is $(-1)^w(-1)^a(-1)^{w-a}=1$. Thus the descended form is $S_J$ in the target Tate basis $(2\pi i)^{-a}$. Since $N_J^*=(-1)^aN_J$, we have $(\im N_J)^\perp=\ker N_J$, so $S_J$ is well defined and nondegenerate. Transposition gives the symmetry sign $(-1)^{w+a}$. Both the image and the form in \eqref{eq:image-polarization} are compatible with restriction to further intersections.
\end{proof}

From now on, we write $\mathcal P$ for the perversely normalized intersection complex $\IC'_T(\mathbb V_\R)[p]$ and $q_{\mathcal P}$ for its Verdier pairing. By the full faithfulness of intermediate extension, each $N_i$ extends uniquely to an endomorphism of $\mathcal P$ and hence induces endomorphisms of the diagrams of attaching maps.

\begin{definition}\label{def:vertex-monodromy}
For $I\subseteq[r]$, put $N(I)=\sum_{i\in I}N_i$. Write $W_a(I)=W_a(I)\mathcal P$ for the monodromy filtration of $N(I)$ on $\mathcal P$, centered at zero, and $U_{I,a}^J$ for the corresponding monodromy filtration on $M_J$. For $I\ne\varnothing$, we have
\begin{equation}\label{eq:W-kernel}
W_a(I)=\sum_{b\geq\max(0,-a)}\left(\ker N(I)^{a+b+1}\cap\im N(I)^b\right),
\end{equation}
where the kernels, images, intersections, and sums are taken in the perverse heart. For $I=\varnothing$, we set $W_a(\varnothing)=0$ if $a<0$ and $W_a(\varnothing)=\mathcal P$ otherwise.
A tuple of filtrations on a bundle is called compatible if locally all the filtrations are induced by a single multigrading.
\end{definition}

These inclusions are preserved by isomorphisms of the coefficients. Since the monodromy logarithms are skew-adjoint, we have $W_a(I)^\perp=W_{-a-1}(I)$.

\begin{lemma}\label{lem:monodromy-edge}
Fix a vertex $M_J$ and a chain $I_1\subseteq\cdots\subseteq I_s\subseteq[r]$. The filtrations $U_I^J$, with $I$ ranging over this chain, satisfy the following properties:
\begin{enumerate}
\item They are compatible, and $(U_{I,a}^J)^\perp=U_{I,-a-1}^J$ with respect to $q_J$.
\item For $i\in I\setminus J$, we have $U_{I,a}^{J\cup\{i\}}=N_iU_{I,a+1}^J$. Both edge maps $c_i$ and $v_i$ lower the centered filtration degree by at least one.
\item If $i\notin I$, both edge maps $c_i$ and $v_i$ preserve the filtration $U_I$.
\end{enumerate}
These filtrations coincide with those induced by the perverse subobjects $W_a(I)\mathcal P$. After puncturing the directions indexed by $O$, the assertions about the edge maps remain valid in the remaining normal directions $i\notin O$.
\end{lemma}

\begin{proof}
(1) By Lemma~\ref{lem:polarized-images} and \cite[Propositions~5.2.3--5.2.4]{Kash86}, the filtrations $U_I^J$ associated with the nested chain form a distributive family. Since parallel transport preserves each $N_i$, their successive intersections are parallel subbundles. Choosing local complements gives a common smooth multigrading. The orthogonality relation follows from the Jordan--Lefschetz decomposition for the skew-adjoint operator $N(I)$.

(2) Fixing the heights in the directions outside $I$ sufficiently large gives a nilpotent orbit on $M_J$ in the remaining directions. By \cite[Theorems~2.3 and 6.11]{CK89}, applied with the real splitting as in Lemma~\ref{lem:polarized-images}, the monodromy filtration on the image of $N_i$, for $i\in I\setminus J$, is given in centered indices by $U_{I,a}^{J\cup\{i\}}=N_iU_{I,a+1}^J$. 
Since $c_i=N_i$, it lowers the centered degree by at least one. The constancy of the monodromy filtration in the interior of the $I$-cone also gives $N_iU_{I,a+1}^J\subseteq U_{I,a-1}^J$, which proves the assertion for $v_i$.

(3) If $i\notin I$, both arrows commute with $N(I)$ and hence preserve its monodromy filtration by \eqref{eq:W-kernel}.

Finally, the exactness of the quiver equivalence \cite[Propositions~IV.3.1--IV.3.2]{GGM85a} allows us to compute the kernels, images, and intersections in \eqref{eq:W-kernel} at each vertex. This gives the agreement with the filtrations induced by $W_a(I)\mathcal P$. The same argument applies after puncturing the directions in $O$, using only the remaining normal directions.
\end{proof}

We apply the multivariable Rees construction (see \cite[\S15.2.a]{SSMHM}) to the monodromy filtrations on $\mathcal P$, together with its Verdier pairing. 

\begin{definition}\label{def:multi-rees}
Fix a chain $\mathbf I=(I_1\subset\cdots\subset I_s\subseteq[r])$ and put $A=\R[t_1,\ldots,t_s]$. For $\mathbf a=(a_1,\ldots,a_s)\in\Z^s$, write $\mathbf t^{\mathbf a}=\prod_{\nu=1}^s t_\nu^{a_\nu}$. The associated Rees family is defined by
\[
\mathcal F_{\mathbf a}=\bigcap_{\nu=1}^sW_{a_\nu}(I_\nu)\mathcal P,\quad
\mathscr R_{\mathbf I}(\mathcal P)=\sum_{\mathbf a\in\Z^s}\mathcal F_{\mathbf a}\mathbf t^{\mathbf a}.
\]
The intersections are taken as subobjects of $\mathcal P$, and multiplication by $t_\nu$ is induced by increasing the $\nu$th filtration index by one. The pairing on the Rees family is given by
\[
q_{\mathscr R}(\mathbf t^{\mathbf a}x,\mathbf t^{\mathbf b}y)
=\mathbf t^{\mathbf a+\mathbf b}q_{\mathcal P}(x,y).
\]
By the orthogonality of the filtrations, the right-hand side vanishes whenever $a_\nu+b_\nu<0$ for some $\nu$.
\end{definition}

Indeed, if $a_\nu+b_\nu<0$, then $W_{b_\nu}(I_\nu)\subseteq W_{-a_\nu-1}(I_\nu)=W_{a_\nu}(I_\nu)^\perp$. Hence the formula defines a pairing over $A$. To describe the dual Rees family at a vertex $M_J$, choose a common local grading $M_J=\bigoplus_{\mathbf a}V_{J,\mathbf a}$ as in Lemma~\ref{lem:monodromy-edge}. Since $U_{I_\nu,b}^J$ is the sum of the terms with $a_\nu\leq b$, we have
\[
\mathscr R_{\mathbf I}(M_J)=\bigoplus_{\mathbf a}\mathbf t^{\mathbf a}V_{J,\mathbf a}\,A.
\]
This is a finite direct sum, and each basis vector $v$ of $V_{J,\mathbf a}$ gives a free generator $\mathbf t^{\mathbf a}v$, even when some $a_\nu$ are negative.

The dual grading places $V_{J,\mathbf a}^\vee$ in degree $-\mathbf a$. By evaluation on the free generators, we have an isomorphism
\[
\mathscr R_{\mathbf I}(M_J^\vee)\simeq\operatorname{Hom}_A(\mathscr R_{\mathbf I}(M_J),A).
\]
By orthogonality, the map $q_J:M_J\to M_J^\vee$ is an isomorphism of filtered bundles. It therefore induces an isomorphism of the corresponding Rees families over $A$, so the vertex pairing remains perfect at $\mathbf t=0$. The same argument applies to any compatible filtrations satisfying this orthogonality relation and will be used in the following lemma.

\begin{lemma}\label{lem:paired-multigrading}
Let $E$ be a smooth real vector bundle equipped with a nondegenerate symmetric or alternating form $q$. Suppose that $U^{(1)},\ldots,U^{(s)}$ are compatible filtrations of $E$ satisfying $(U_a^{(\nu)})^\perp=U_{-a-1}^{(\nu)}$ for every $a$ and $\nu$. Then there exists a common smooth splitting $E=\bigoplus_{\mathbf a}E_{\mathbf a}$ such that
\[
q(E_{\mathbf a},E_{\mathbf b})=0\quad\text{unless}\quad\mathbf a+\mathbf b=0.
\]
For a family over a compact parameter space, the splitting may be chosen to depend continuously on the parameters. Moreover, it may be prescribed on parameter collars, provided that the splittings induce the same identification with the joint associated graded.
\end{lemma}

\begin{proof}
Choose a common splitting and define $q_0$ by keeping only the components of $q$ between opposite multidegrees. By the preceding Rees duality calculation at $\mathbf t=0$, the form $q_0$ is nondegenerate. Define $Z$ by $q(x,y)=q_0(Zx,y)$. By orthogonality, one has $Z=1+T$, where $T$ lowers at least one filtration degree and increases none. In particular, $T$ is nilpotent. Since $Z$ is self-adjoint with respect to $q_0$, the finite polynomial $Z^{-1/2}$ satisfies
\[
q(Z^{-1/2}x,Z^{-1/2}y)=q_0(x,y).
\]
Then the desired splitting is given by the images of the original summands under $Z^{-1/2}$, which induces the identity on the joint associated graded.

With the graded identification fixed, we may glue local splittings by a partition of unity, since the resulting map still induces the identity on the associated graded and hence is an isomorphism. The polynomial correction above then gives a smooth orthogonal splitting, depending continuously on the parameters.

Two orthogonal splittings inducing the same graded identification differ by a unipotent isometry whose logarithm is skew-adjoint and strictly lowers the filtration in the above sense. Such logarithms form a vector bundle. Extending a prescribed section from a collar by a partition of unity and exponentiating gives the prescribed splitting on a smaller collar. For finitely many compatible faces, we proceed from their intersections in increasing order of dimension.
\end{proof}


Recall that an exact diagram of bundles with compatible induced filtrations whose joint intersections have constant rank is called \emph{strict} if it remains exact on every joint intersection (see \cite[Definition~1.1.15]{Saito88}). Throughout, any nondegenerate direct-sum decomposition used in such a diagram is assumed to respect the filtrations.

For example, suppose that $f:A\to B$ preserves compatible filtrations, and write $\Gamma_f=\{(a,f(a)):a\in A\}$ for its graph. The sequence
\[
0\to\Gamma_f\to A\oplus B\xrightarrow{\ (a,b)\mapsto b-f(a)\ }B\to0
\]
is strict, since $b\mapsto(0,b)$ splits the quotient map on every joint intersection.

In what follows, $A$ again denotes the ring $\R[t_1,\ldots,t_s]$. On a partially punctured chart, we call the remaining normal directions \emph{active}.

\begin{proposition}\label{prop:multi-rees}
The Rees family $\mathscr R_{\mathbf I}(\mathcal P)$ of Definition~\ref{def:multi-rees} has the following properties.
\begin{enumerate}
\item The vertex modules are finite locally free over $A$, and the arrows and connections are defined over $A$. The complexes computing the stalks, costalks, and restrictions to partially punctured neighborhoods remain perfect after any specialization of the parameters.
\item The pairing $q_{\mathscr R}$ on the full complex is perfect and symmetric.
\item Specialization at $\mathbf t=\mathbf 1$ recovers $(\mathcal P,q_{\mathcal P})$. Specialization at $t_\nu=0$ gives the associated graded of the entire diagram with respect to $W(I_\nu)$, including the vertices, attaching maps, and mixed Euler terms. Specialization at $t_\nu=1$ corresponds canonically to omitting the filtration $W(I_\nu)$. These identifications agree on intersections of faces.
\item On an original edge with $i\in I_\nu$, the matrices of $c_i$ and $v_i$ with respect to graded bases are divisible by $t_\nu$, and that of $N_i$ is divisible by $t_\nu^2$. After puncturing, the assertion about the edge maps applies to the active directions. If $I_1$ contains every active label, then on each face $t_\nu=0$ the complex splits as a direct sum of its vertex complexes on their respective supports, with shifts $[p-|J|]$, forms $(-1)^{\binom{|J|}{2}}q_J$, and specialized flat connections on the partially punctured supports.
\item The construction commutes with taking orthogonal complements and isotropic quotients of filtration steps, as well as with strict exact diagrams, including the graph sequences and their filtered splittings described above.
\end{enumerate}
\end{proposition}

\begin{proof}
(1) The local description in terms of a common grading shows that the Rees modules at each vertex are finite locally free over $A$. In a common grading, a filtration-preserving map has blocks $\mathbf t^{\mathbf a-\mathbf b}f_{\mathbf b\mathbf a}$ with nonnegative exponents. Thus the arrows, connections, and differential \eqref{eq:cartan} are defined over $A$. The square, curvature, and adjunction relations hold over the Laurent extension and hence over $A$ by local freeness. The finite sums and cones computing stalks, links, and costalks remain perfect under derived specialization.

(2) By the Rees duality calculation above and Proposition~\ref{prop:paired-cube}(2), the perfect vertex pairings induce a perfect symmetric pairing on the complex. Since $\operatorname{Hom}(A',B'[-k])=0$ for objects $A',B'$ of the perverse heart and $k>0$, the restrictions of the original pairing to the filtration subobjects and their Verdier duals lift coherently, including the zero maps required by orthogonality. Recollement uses precisely these maps, so the resulting pairing represents $q_{\mathscr R}$, including the off-diagonal terms in the attaching homotopies.

(3) The specialization assertions at $t_\nu=0$ and $t_\nu=1$ and their compatibility on intersections of faces follow from the standard properties of the Rees construction \cite[\S15.2.a]{SSMHM}. The attaching maps and the mixed Euler terms specialize by the polynomial formulas of Proposition~\ref{prop:costalk}.

(4) The divisibility of $c_i$, $v_i$, and $N_i$ follows from Lemma~\ref{lem:monodromy-edge}(2). If $I_1$ contains every active label, then both arrows in every active direction vanish on each face $t_\nu=0$. By Proposition~\ref{prop:paired-cube}(3), we obtain the required decomposition, shifts, and forms, with $q_J$ understood as the specialized vertex pairing. If $O$ is the set of punctured directions, the curvature is
\[
\left(\nabla_{\mathbf t}-\sum_{i\in O}\eta_iN_{i,\mathbf t}\right)^2=\sum_{i\notin O}\Omega_iN_{i,\mathbf t}=0
\]
on the zero face. The holonomy in each punctured direction $i$ is $e^{N_{i,\mathbf t}}$.

(5) The Rees construction is exact on strict diagrams \cite[\S15.3]{SSMHM}, and local splittings follow from local freeness. In the splitting of Lemma~\ref{lem:paired-multigrading}, intersections, sums, and orthogonal complements of filtration steps are homogeneous, so the corresponding sequences, including those defining isotropic quotients, are strict. Finite recollement and derived extension of scalars preserve these diagrams, including the split graph sequences and their pairings, on every parameter face.
\end{proof}

When the chain consists only of $I_1=[r]$, write $W_a^J=U_{[r],a}^J$ and $W_a=U_{[r],a}^\varnothing$. By induction on $|J|$ using Lemma~\ref{lem:monodromy-edge}(2), we obtain $W_a^J=N_JW_{a+|J|}$. Thus a single Rees parameter suffices on a normal neighborhood, including for the specialization of the Euler maps in Proposition~\ref{prop:multi-rees}(3)--(4). On overlaps, however, we will use chains of filtrations.


\subsection{Monodromy filtrations on transverse manifolds}

Let $D=\sum_{i=1}^mD_i$ be a reduced divisor with simple normal crossings on a smooth complex variety $Z$. Suppose that $f:P\to Z$ is a smooth map from a closed oriented manifold $P$ of real dimension $2p$, transverse to every intersection of components of $D$. Write $C_i=f^{-1}(D_i)$, $C_I=\bigcap_{i\in I}C_i$ and $C_\varnothing=P$. The complex normal line bundles of $C_I$ are ordered by their labels. Denote by $j:U_P=P\setminus\bigcup_i C_i\hookrightarrow P$ the open inclusion and put $\mathcal L=f^*\mathbb V_\R|_{U_P}$. We equip $\mathcal P=j_{!*}(\mathcal L[p])=\IC'_P(f^*\mathbb V_\R)[p]$ with the pairing induced by $Q$. We use the self-dual perversity for which a local system on a stratum of real dimension $2d$ is shifted by $[d]$.

To compare the local Rees constructions, we shall take intersections of filtration steps in $\mathcal P$ itself. To this end, we first choose meridians on neighborhoods of the $C_i$ and then a cover on which the filtrations are indexed by nested subsets of $[m]$.

\begin{lemma}\label{lem:meridian-neighborhoods}
There are neighborhoods $T_i$ of $C_i$ such that the logarithm $N_i$ of the monodromy along a positive meridian defines a parallel nilpotent endomorphism of $\mathcal L|_{T_i\cap U_P}$. It extends to an endomorphism of $\mathcal P|_{T_i}$ and is skew-adjoint with respect to both pairings. For each $I\subseteq[m]$, the endomorphisms $N_i$ with $i\in I$ commute on $\bigcap_{i\in I}T_i$. Moreover, this intersection is empty whenever $C_I=\varnothing$.
\end{lemma}

\begin{proof}
In a product of punctured normal disks, the positive meridian about $C_i$ is central in the fundamental group, so its monodromy logarithm is parallel. In a smaller chart contained in two such product charts and meeting $C_i$, both choices of meridian have linking number one with $C_i$ and zero with every other divisor. They therefore agree after transport to a common basepoint, and centrality makes this agreement independent of the transport. We thus obtain a germ of $N_i$ along $C_i$.

Choose finitely many representatives of this germ on neighborhoods whose smaller closures still cover $C_i$. Since the representatives agree near $C_i$ on each overlap, we may shrink the neighborhoods to remove the closed sets of disagreement. The representatives then glue to an endomorphism on a neighborhood $T_i$ of $C_i$. Near $C_I$, the $N_i$ are logarithms of coordinate monodromies in a common chart and hence commute. By compactness, we may shrink the $T_i$ simultaneously so that the endomorphisms commute on every intersection and $\bigcap_{i\in I}T_i=\varnothing$ whenever $C_I=\varnothing$. Since the local monodromies are unipotent and preserve the pairing, their logarithms are nilpotent and skew-adjoint. By the full faithfulness of intermediate extension, the endomorphisms and their adjoints extend to $\mathcal P$, with all these relations preserved.
\end{proof}

\begin{lemma}\label{lem:chain-cover}
There is a finite open cover $(U_I)_{I\subseteq[m]}$ of $P$ with the following properties:
\begin{enumerate}
\item For every nonempty intersection $O_{\boldsymbol I}=U_{I_1}\cap\cdots\cap U_{I_s}$ of distinct members of the cover, the indices can be ordered so that $I_1\subsetneq\cdots\subsetneq I_s$.
\item Only divisors with labels in $I_1$ can meet $O_{\boldsymbol I}$. For each $\nu$, the intersection is contained in a tube about $C_{I_\nu}$, and the radial segments from $O_{\boldsymbol I}$ to $C_{I_\nu}$ avoid all divisors with labels outside $I_\nu$. In particular, the tube about $C_{I_s}$ provides normal coordinates on the common domain, while contraction to $C_{I_1}$ avoids all divisors with labels outside $I_1$.
\item The logarithms and the inclusions of filtration steps on $O_{\boldsymbol I}$ are obtained by restricting endomorphisms and subobjects of $\mathcal P$.
\end{enumerate}
\end{lemma}

\begin{proof}
For $I=\varnothing$, we use the identity contraction of $P$. This also gives the desired cover when $m=0$. Suppose now that $m>0$. Choose a Hermitian metric on each $\mathcal O_Z(D_i)$, denote its defining section by $s_i$, and put $d_i=\|f^*s_i\|$. For $C_I\ne\varnothing$, choose a tubular projection onto $C_I$ and transport the defining sections along the radial segments to the normal line bundles on $C_I$. By transversality, their joint derivative in the normal directions is invertible. Using the inverse function theorem and compactness of $C_I$, we obtain a tube in which the sections serve as disk coordinates in the direct sum of the labelled normal line bundles. We shrink these tubes so that they lie in the corresponding neighborhoods of Lemma~\ref{lem:meridian-neighborhoods}.

Along any radial segment in the tube about $C_I$, each $d_j$ varies by at most $K\max_{i\in I}d_i$ for some common constant $K>0$. Indeed, in a finite collection of relatively compact charts, the first derivatives of the sections in unitary frames are bounded, and the radial length is bounded by a constant times $\max_{i\in I}d_i$. By compactness, we may choose $\delta>0$ such that $\{\max_{i\in I}d_i<\delta\}$ is contained in the chosen tube for every nonempty $I$ with $C_I\ne\varnothing$, and is empty if $C_I=\varnothing$. Choose
\[
0<b_0<a_1<b_1<\cdots<a_m<b_m,\quad a_m<\delta,\quad b_\ell>2Ka_\ell,
\]
and define
\[
U_\varnothing=\left\{\min_i d_i>b_0\right\},\quad U_I=\left\{\max_{i\in I}d_i<a_{|I|},\ \min_{j\notin I}d_j>b_{|I|}\right\},
\]
where a minimum over the empty set imposes no condition. To see that these sets cover $P$, order the $d_i$ at a given point by increasing size. If the smallest exceeds $b_0$, the point lies in $U_\varnothing$. Otherwise, start with its label and successively include the next label as long as its value is at most $b_{|I|}$. The $k$th value included is at most $b_{k-1}<a_k$. When the process stops, the resulting set $I$ satisfies both inequalities defining $U_I$, including the case in which all labels have been chosen.

Suppose that $U_I\cap U_J\ne\varnothing$ and $|I|\leq|J|$. If there were a label $i\in I\setminus J$, we would have
\[
d_i<a_{|I|}\leq a_{|J|}<b_{|J|}<d_i,
\]
a contradiction. Hence $I\subseteq J$. It follows that the indices of every nonempty intersection form a chain, and only divisors with labels in the smallest set $I_1$ can meet the intersection. For $j\notin I_\nu$ with $I_\nu\ne\varnothing$, we have $d_j>b_{|I_\nu|}>2Ka_{|I_\nu|}$. The radial estimate therefore ensures that $d_j$ remains positive throughout the contraction. When $I_\nu=\varnothing$, the contraction is the identity. Finally, the endomorphisms $N_i$ are obtained by restriction from $T_i$, and the inclusions of filtration steps are defined on the same domain by \eqref{eq:W-kernel}.
\end{proof}

\begin{remark}
For related constructions of adapted coverings and global Rees bundles in the setting of flat bundles, see \cite[Proposition~3.2 and Theorem~7.5]{IS26}. Here we work instead with self-dual intersection complexes and their Verdier pairings.
\end{remark}

On $O_{\boldsymbol I}$, we take the intersection in Definition~\ref{def:multi-rees} in the perverse heart:
\[
\mathcal F_{\boldsymbol a}\mathcal P=\bigcap_{\nu=1}^sW_{a_\nu}(I_\nu)\mathcal P\subseteq\mathcal P|_{O_{\boldsymbol I}}.
\]
We form $\mathscr R_{\boldsymbol I}(\mathcal P)=\bigoplus_{\boldsymbol a}\mathcal F_{\boldsymbol a}\mathcal P\,\boldsymbol t^{\boldsymbol a}$ in the cocomplete derived category, with multiplication by $t_\nu$ induced by the inclusions of the corresponding filtration steps.

\begin{lemma}\label{lem:intrinsic-source}
On $O_{\boldsymbol I}$, the filtrations of $\mathcal P$ are compatible in the perverse heart, and the Rees object admits a perfect symmetric pairing over $\R[t_1,\ldots,t_s]$. In each normal chart, the Rees object with its pairing is canonically equivalent to the finite complex with pairing constructed in Proposition~\ref{prop:multi-rees}. These equivalences are homotopy coherent under changes of charts, puncturing of normal directions, and restriction to intersections of members of the cover.
\end{lemma}

\begin{proof}
Locally, the tangential ball is homeomorphic to a complex ball, with the shift fixed above. By the exactness of the quiver equivalence \cite[Propositions~IV.3.1--IV.3.2]{GGM85a}, the filtration defined by \eqref{eq:W-kernel} has $U_{I,a}^J$ at vertex $J$. The calculation applies over $\R$ by faithful complexification. Since these vertex filtrations admit a common grading by Lemma~\ref{lem:monodromy-edge}, exactness and conservativity of the quiver functor imply the corresponding distributive identities in the perverse heart.

The orthogonality relation $W_a(I)^\perp=W_{-a-1}(I)$ ensures that the pairing of Definition~\ref{def:multi-rees} is defined over $\R[t_1,\ldots,t_s]$. To check coherence, regard the restricted pairings as maps from filtration steps to the Verdier duals of the opposite steps. For objects $A,B$ of the perverse heart, we have $\pi_k\operatorname{Map}(A,B)=\operatorname{Hom}(A,B[-k])=0$ for $k>0$. The restricted maps, including those that vanish by orthogonality, are compatible with the filtration inclusions and thus define a coherent pairing on the graded diagram. We then symmetrize the pairing by averaging it with its transpose.

In each normal chart, we apply the construction of Proposition~\ref{prop:paired-cube} to the diagram of filtration inclusions and restricted pairings. The sums, cones, and restrictions used in this construction commute with the graded sum. Since a common grading gives finitely many polynomial generators at each vertex, we obtain the finite models of Proposition~\ref{prop:multi-rees}, with their perfect pairings. Continuous changes of parameters are given by derived extension of scalars on these models.

Denote by $\varepsilon_\alpha$ the equivalence from the model in chart $\alpha$ to the intrinsic Rees object. The comparison $\varepsilon_\beta^{-1}\varepsilon_\alpha$ is induced by the identity on each $\mathcal F_{\boldsymbol a}\mathcal P$. On triple overlaps, the unit and counit of the intervening equivalence compare the composite with $\varepsilon_\gamma^{-1}\varepsilon_\alpha$, with the corresponding higher coherences on multiple overlaps. These comparisons are compatible with stalks, costalks, links, and puncturing of normal directions. Since specialization at $t_\nu=0$ and deletion at $t_\nu=1$ are defined on the graded module itself, they also commute with the comparisons.
\end{proof}


\subsection{Real structures at finite logarithmic height}

We now express the signed class at each vertex in terms of the Hodge filtration. Denote by $(\mathcal E,\nabla,F)$ the pullback to $P$ of the Deligne extension with nilpotent residues, together with its extended Hodge filtration. In a complex logarithmic frame along $C_J$, the image $I_J$ of the product of residues in Definition~\ref{def:root-residue-classes} is $\im N_J$. Our aim in this subsection is to construct smooth real forms of these images on which the given filtrations are polarized.

On the complement of $C_i$, write $y_i=-(2\pi)^{-1}\log\|f^*s_i\|$. We shall truncate the heights $y_i$ independently. Since some of them may already be below the truncation threshold, we need an estimate for the period map that allows the heights to vary independently.

Choose holomorphic coordinates $(q,v)$ on $Z$, where $q$ and $v$ are the normal and tangential coordinates, respectively. In the distinguished frame for the nilpotent orbit, write $F(q,v)=e^{\Gamma(q,v)}F_\infty$, where $\Gamma(0,0)=0$. Put $A_i=-N_i$. Define the coordinate height $y_i(q)$ by $y_i(q)=-(2\pi)^{-1}\log|q_i|$ if $q_i\ne0$ and $y_i(q)=+\infty$ if $q_i=0$. Denote by $D_{\mathrm{per}}$ the period domain of the given polarization.

\begin{lemma}\label{lem:independent-heights}
Given $B\geq0$, we may shrink the chart and choose $L>0$ such that, for all finite $t_i$,
\begin{equation}\label{eq:independent-height-domain}
e^{i\sum_i t_iA_i}e^{\Gamma(q,v)}F_\infty\in D_{\mathrm{per}}
\quad\text{whenever}\quad L\leq t_i\leq y_i(q)+B.
\end{equation}
On each prescribed coordinate face, the same $L$ works both for the original orbit and for the orbit of each nonzero product image in its corresponding period domain.
\end{lemma}

\begin{proof}
We adapt the argument in the proof of \cite[Theorem~2.8]{CK89} to allow the heights to vary independently. Order the labels so that $t_1\geq\cdots\geq t_r$. By the several-variable $SL_2$-orbit theorem \cite[Theorem~4.2]{CK89}, the monodromy filtrations of the sums $A_1+\cdots+A_j$ admit commuting gradings $Y_j$. Put $t_{r+1}=1$, $u_j=t_j/t_{j+1}$ and $e(t)=\prod_{j=1}^ru_j^{Y_j/2}$. Decompose $\Gamma=\Gamma_0+\sum_j\Gamma_j$, where $\Gamma_0(v)=\Gamma(0,v)$ and
\[
\Gamma_j(q,v)=\Gamma(0,\ldots,0,q_j,\ldots,q_r,v)-\Gamma(0,\ldots,0,q_{j+1},\ldots,q_r,v).
\]
Since $[N_i,\Gamma]|_{q_i=0}=0$ by \cite[(2.5) and Proposition~2.6]{CK89}, we have $[A_i,\Gamma_j]=0$ for $i<j$. In particular, $\Gamma_j$ preserves the monodromy filtration of $A_1+\cdots+A_i$ and has only nonpositive degrees for $\operatorname{ad}Y_i$ when $i<j$. For $\Gamma_0$, this holds for every $i$.

On a smaller closed polydisk, we have $\|\Gamma_0(v)\|\leq C|v|$ and $\|\Gamma_j(q,v)\|\leq C|q_j|$. Choose $M$ larger than every positive half-degree occurring in the joint gradings for all orders of the labels. In $\operatorname{Ad}(e(t))\Gamma_j$, the factors with $i<j$ act on each homogeneous component with norm at most one, while those with $i\geq j$ contribute at most $(\prod_{i\geq j}u_i)^M=t_j^M$. Hence
\begin{equation}\label{eq:height-error}
\|\operatorname{Ad}(e(t))\Gamma(q,v)\|\leq C\left(|v|+\sum_{j=1}^rt_j^M|q_j|\right)
\leq C\left(|v|+\sum_{j=1}^r(1+y_j+B)^Me^{-2\pi y_j}\right).
\end{equation}
When $q_j=0$, we have $\Gamma_j=0$, and the corresponding term on the right is understood to be zero.

Recall from \cite[Lemma~4.5(i) and Theorem~4.7]{CK89} that, for $t_r$ sufficiently large, the flags $e(t)e^{i\sum_i t_iA_i}F_\infty$ lie in a relatively compact subset of $D_{\mathrm{per}}$ and $B(t)=\operatorname{Ad}(e(t))\sum_i t_iA_i$ is uniformly bounded. The normalized perturbed flag is obtained from the normalized orbit by applying
\[
e^{iB(t)}\exp(\operatorname{Ad}(e(t))\Gamma)e^{-iB(t)}.
\]
By \eqref{eq:height-error}, this operator is uniformly close to the identity after shrinking the chart. The perturbed flags therefore remain in $D_{\mathrm{per}}$. Since $e(t)$ is a real isometry, we obtain \eqref{eq:independent-height-domain}. We take the largest threshold over all orders of the labels.

On a coordinate face defined by $q_j=0$ for $j\in J$, the commutation identities imply that $\Gamma$ preserves $I_J$ and $e^\Gamma$ preserves the descended form $S_J$. Writing $a=|J|$, we have
\[
I_J\cap e^\Gamma F_\infty^{b-a}=e^{\Gamma|_{I_J}}\bigl(I_J\cap F_\infty^{b-a}\bigr).
\]
In particular, these intersections have constant rank. By Lemma~\ref{lem:polarized-images}, the image orbit is polarized with respect to the full cone. Extend $\Gamma|_{I_J}$ constantly in the variables $q_j$ for $j\in J$. It commutes with the corresponding $A_j$ and satisfies the same boundary commutation identities for the remaining variables. We may therefore apply the estimate \eqref{eq:height-error} to the image orbit, keeping all $A_i|_{I_J}$ in the exponential and noting that the error terms with $j\in J$ vanish. Then the assertion follows by taking the largest threshold over all nonzero product images and coordinate faces. 
\end{proof}

\begin{definition}\label{def:height-forms}
Denote by $\sigma$ the conjugation on $\mathcal E|_{U_P}$ defined by the real local system $\mathcal L$. For finite-valued smooth functions $h_i$ such that $h_i-y_i$ vanishes outside a closed subset of $T_i$, set
\begin{equation}\label{eq:cap-gauge}
G_h=\exp\left(i\sum_i(h_i-y_i)N_i\right),\quad\sigma_h=G_h\sigma G_h^{-1}
\end{equation}
on $U_P$. If $\sigma_h$ extends smoothly across the divisor, we put $E_h=\operatorname{Fix}(\sigma_h)$ and $E_{h,J}=E_h|_{C_J}\cap I_J$. For $a=|J|$, define
\[
F_J^b I_J=I_J\cap F^{b-a}\mathcal E|_{C_J},\quad
b_J(N_Jx,N_Jy)=(-1)^aQ(x,N_Jy),\quad s_J=(-1)^{\binom a2}b_J.
\]
Here $b_J$ is given by the same formula as $q_J$ in \eqref{eq:normal-images}. Put 
\[
J_J=\sum_b(-1)^b[\Gr_{F_J}^b I_J]\in\KU^0(C_J). 
\]
\end{definition}

Recall our convention for the class $\beta(E,b)$. If $b$ is a nondegenerate symmetric form on a real bundle $E$, then $\beta(E,b)$ is the difference of the complexifications of its positive and negative subbundles. If $b$ is nondegenerate and alternating, choose a compatible metric $g$ and a complex structure $J$ such that $b(x,y)=g(x,Jy)$, and set $\beta(E,b)=[E_\C^{J=-i}]-[E_\C^{J=+i}]$.

\begin{proposition}\label{prop:hodge-cap}
There exist smooth finite-valued heights $h_i$, equal to $y_i$ below a common sufficiently large threshold and constant near $C_i$, for which $\sigma_h$ extends smoothly across the divisor and the following properties hold:
\begin{enumerate}
\item The real forms $(E_h,F)$ and $(E_{h,J},F_J)$ carry polarized pure Hodge structures of weights $w$ and $w+|J|$, respectively, with the prescribed basis for the target Tate twist in the latter case.
\item There are smooth isometries from the normal coefficients to $E_{h,J}$, which intertwine the logarithms and arrows, preserve orthogonal complements, quotients, filtrations, and Rees diagrams, and conjugate the connections as differential operators. A change of heights is given by $a_{h',h}=\exp(i\sum_i(h_i'-h_i)N_i)$, and these maps satisfy $a_{h'',h'}a_{h',h}=a_{h'',h}$.
\item The forms $b_J$ and $s_J$ are smooth and nondegenerate on $E_{h,J}$, and
\begin{equation}\label{eq:beta-J}
\beta(E_{h,J},s_J)=(-1)^{|J|}J_J\quad\text{in }\KU^0(C_J).
\end{equation}
\end{enumerate}
For a family over a finite compact parameter polyhedron, the heights may be chosen to extend compatible admissible heights prescribed on collars of finitely many faces, with the corrected transports agreeing with those prescribed on the collars. If a finite group preserves the original and prescribed data, the choices may be made equivariantly.
\end{proposition}

\begin{proof}
In unitary frames for the normal line bundles on a transverse chart of $P$, the map to the target chart is written as $q_i=w_i u_i$, $v=g(b,w)$, where $u_i$ is smooth and nonvanishing and $b$ is the real tangential coordinates. We apply Lemma~\ref{lem:independent-heights} on the holomorphic target and pull back the estimate to $P$. Shrink the normal coordinates on each chart so that the coordinate heights of the labels present exceed the local threshold. These heights have the form $y_i^\alpha=y_i+c_i^\alpha$, with $|c_i^\alpha|\leq B$ for a common $B$ on the finitely many compact charts. Choose $L$ such that $L-B$ exceeds all the local thresholds, $L$ exceeds the heights of absent labels and those outside the charts, and the closure of $\{y_i>L\}$ is contained in $T_i$. Choose a smooth nondecreasing function $H_L$ satisfying
\[
H_L(y)=y\quad(y\leq L),\quad L\leq H_L(y)\leq y\quad(y\geq L),\quad H_L(y)=L+1\quad(y\geq L+2),
\]
and put $h_i=H_L(y_i)$. Then $h_i$ is constant near $C_i$, and $h_i-y_i$ is supported in $T_i$. If $h_i=y_i$, the coordinate height $t_i=y_i^\alpha$ already exceeds the local threshold; otherwise, $t_i=h_i+c_i^\alpha\geq L-B$. In either case, $t_i\leq y_i^\alpha$, so \eqref{eq:independent-height-domain} applies to the variation and to every product image.

Denote by $\sigma_\alpha$ the conjugation in a real logarithmic frame and by $R$ the set of labels present in the chart. With $c_i=-(2\pi)^{-1}\log|u_i|$ for $i\in R$, we can write \eqref{eq:cap-gauge} as
\begin{equation}\label{eq:real-involution}
\sigma_h=\exp\left(2i\sum_{i\in R}(h_i+c_i)N_i+2i\sum_{j\notin R}(h_j-y_j)N_j\right)\sigma_\alpha.
\end{equation}
Since the coefficients are smooth and the logarithms are real and commute, $\sigma_h$ extends smoothly as an involution. The local expressions agree on the dense punctured overlaps and hence everywhere. Moreover, $\sigma_h$ preserves $\im N_J$, so $E_{h,J}$ is a smooth real form of $I_J$. In the logarithmic frame, the polarization condition with respect to $\sigma_h$ is precisely \eqref{eq:independent-height-domain} at the heights $t_i$. Thus, writing $a=|J|$, we have
\[
\mathcal E=F^b\mathcal E\oplus\sigma_h(F^{w-b+1}\mathcal E),\quad I_J=F_J^bI_J\oplus\sigma_h(F_J^{w+a-b+1}I_J).
\]
The polarization on the product image and the choice of target Tate basis are as in Lemma~\ref{lem:polarized-images}. This proves (1). 

For (2), use angles $\theta_i$ of period one and correct the original transport around the normal torus by multiplication with $\exp(-\sum_i\theta_iN_i)$. Continue radially from the chosen reference radii and denote the resulting isometry by $R_x$. Define
\begin{equation}\label{eq:real-marking}
\Psi_h(x)=\exp\left(i\sum_i(h_i-y_i)N_i\right)R_x.
\end{equation}
On a sector, put $\chi_i=(2\pi)^{-1}\arg u_i$ and denote the reference radius by $w^o$. In the corresponding coefficient frames, the logarithmic terms cancel, and we obtain
\begin{equation}\label{eq:marking-smooth}
\Psi_h=\exp\left(\sum_i\left[\chi_i(b,w)-\chi_i(b,w^o)+i(c_i(b,w)+h_i(b,w))\right]N_i\right).
\end{equation}
Hence both $\Psi_h$ and its inverse extend smoothly. Under a change of normal frame, the changes in $\chi_i$ and $c_i$ agree with the transition of the corrected transport, so the local isometries agree on overlaps. Since each factor is an isometry commuting with the logarithms, $\Psi_h$ is compatible with the product images, arrows, kernels, orthogonal complements, quotients, monodromy filtrations, and their Rees diagrams. By \eqref{eq:real-marking}, we have $\Psi_{h'}\Psi_h^{-1}=a_{h',h}$, from which the composition law follows.

For the base connection $d_C+A_C$, put $\psi_h=\Psi_h|_C$. The transported connection is
\[
d_C+\psi_hA_C\psi_h^{-1}-(d_C\psi_h)\psi_h^{-1}.
\]
Using $\Psi_h$ and the full spatial derivative, we obtain the analogous formula on the punctured tube wherever the original connection is defined. Thus (2) follows. 

For (3), under $\Psi_h$, the form $q_J$ corresponds to $b_J$, so both $b_J$ and $s_J$ are smooth and nondegenerate. Recall the standard formula for the signed class of a polarized Hodge bundle of weight $d$ (cf.~\cite[\S4.3]{AMS25}):
\[
\beta(E,\epsilon_dS)=\sum_b(-1)^b[\Gr_F^b].
\]
With the Weil operator acting on the second argument, the relevant involution acts on $H^{b,d-b}$ by $(-1)^b$ for even $d$, and the compatible complex structure by $(-1)^{b+1}i$ for odd $d$. The Hodge metric identifies the graded quotients with smooth subbundles. In our case, \eqref{eq:image-polarization} yields
\[
\epsilon_{w+a}S_J=(-1)^{aw+\binom a2}b_J=(-1)^a s_J,
\]
where the last equality uses the fact that $w$ is odd. We therefore obtain \eqref{eq:beta-J}. Since the space of positive metrics is convex, spectral or polar decomposition along a path of metrics induces a homotopy of the signed bundles. Hence the assertion in (3) holds.

For the relative assertion over a compact parameter space, choose common thresholds and compatible collars. Denote the prescribed admissible heights by $h_i^{\mathrm{out}}$ and a fixed admissible choice by $h_i^*$. Choose a function $0\leq\rho\leq1$ supported in the prescribed collar and equal to one on a smaller collar. Then $h_i=\rho h_i^{\mathrm{out}}+(1-\rho)h_i^*$ agree with the prescribed ones on the smaller collar, satisfy $L\leq h_i\leq y_i$ wherever modified, and equal $y_i$ elsewhere. The interpolation and the maps $a_{h',h}$ are compatible with restriction to faces. Since the positive radii range over a product of intervals, rectangular homotopies compare the original flat transports along radial paths. The isometries in \eqref{eq:marking-smooth} thus extend those prescribed on the collars. If a finite group preserves the data, we choose invariant metrics and average the admissible heights. The transports and the isometries $\Psi_h$ are then equivariant. This completes the proof. 
\end{proof}

\begin{remark}
For a smooth polarized variation, the alternating class of the Hodge bundles is Meyer's signed class \cite[\S4.3]{AMS25}. On a compact smooth complex algebraic variety this gives the equality of Hirzebruch and $L$-classes \cite[Theorem~4.20]{AMS25}. Formula \eqref{eq:beta-J} applies instead to the images of products of residues, equipped with the real forms and isometries described above.
\end{remark}


\subsection{Comparison and gluing of the Rees families}

On each support $C_J$, the class of $E_{h,J}$ with respect to $s_J$ is given by \eqref{eq:beta-J}. To use this formula in the Rees family, we need to compare the original normal coefficient $M_J$ with $E_{h,J}$ in two different charts. We first extend the isometry on $U_P$ to the intermediate extensions and then compute the transition on $M_J$ and its action on the attaching morphisms.

Fix a choice of heights as in Proposition~\ref{prop:hodge-cap}. As before, write $j:U_P\hookrightarrow P$ for the open inclusion and $\mathcal P=j_{!*}(\mathcal L[p])$.

\begin{definition}\label{def:transported-extension}
Equip $E_h|_{U_P}$ with the connection $\nabla_h=G_h\nabla G_h^{-1}$ and denote its local system of horizontal sections by $\mathcal L_h=\ker\nabla_h$. We define $\mathcal P_h=j_{!*}(\mathcal L_h[p])$ and equip it with the pairing induced by the transported form.
\end{definition}

By construction, $h_i-y_i$ vanishes outside a closed subset of the meridian neighborhood $T_i$ of Lemma~\ref{lem:meridian-neighborhoods}. Hence $(h_i-y_i)N_i$ extends by zero to all of $U_P$, and the resulting smooth endomorphisms commute. The factors in $G_h$ preserve the complexification of $Q$, and $G_h$ carries the original real form onto $\operatorname{Fix}(G_h\sigma G_h^{-1})$. Thus $G_h$ is an isometry on $U_P$. Writing $\nabla=d+A$, we have
\begin{equation}\label{eq:cap-flat-connection}
\nabla_h=d+G_hAG_h^{-1}-(dG_h)G_h^{-1},\quad \nabla_h^2=G_h\nabla^2G_h^{-1}=0.
\end{equation}
The parallel transport for $\nabla_h$ along a path $\gamma$ in $U_P$ is therefore given by
\[
T_h(\gamma)=G_h(\gamma(1))T(\gamma)G_h(\gamma(0))^{-1}.
\]
It follows that $G_h:\mathcal L\to\mathcal L_h$ is a flat isometry. Note that it is the real structure $\sigma_h$ and the isometries $\Psi_h$ of \eqref{eq:real-marking} that extend smoothly across the divisor.

Using the description of $j_{!*}$ as the image of $\,{}^pH^0j_!\to{}^pH^0Rj_*$ \cite[Definition~1.4.22 and Corollaries~1.4.24--1.4.25]{BBD82}, $G_h$ can be extended to an isomorphism $\Phi_h:\mathcal P\to\mathcal P_h$. This extension is unique, since the image of the difference of two extensions would be a subobject of $\mathcal P_h$ supported on the boundary, and no such nonzero subobject exists. Since Verdier duality preserves intermediate extensions and $G_h$ is an isometry on $U_P$, the same uniqueness argument shows that the pairings $\varphi:\mathcal P\to\mathbb D_P\mathcal P$ and $\varphi_h:\mathcal P_h\to\mathbb D_P\mathcal P_h$ satisfy
\begin{equation}\label{eq:cap-paired-extension}
\mathbb D_P(\Phi_h)\varphi_h\Phi_h=\varphi.
\end{equation}
By the same argument, $\Phi_h$ intertwines each $N_i$ on its meridian neighborhood. Applying restriction and exceptional restriction to $\Phi_h$, we obtain isomorphisms on stalks and costalks, compatible with the attaching morphisms by naturality of the localization triangle.

We now describe $\Phi_h$ in a normal chart $\alpha$ with tubular projection $\pi:T\to C$. On the base $C$, the map on the finite diagram is $\psi_\alpha=\Psi_\alpha|_C$, while on the tube we use the prescribed isometry $\Psi_\alpha=G_hR_\alpha$ as in \eqref{eq:real-marking}, where $R_\alpha$ denotes the original corrected transport on the punctured tube. We first compare these two maps within the chart and then consider their behavior on overlaps.

Write $(E,\nabla_E)$ for the bundle with connection on $C$ obtained by correcting the torus transport. In the resulting frame, the original flat connection on the punctured tube is expressed as
\begin{equation}\label{eq:full-normal-connection}
\widetilde\nabla_\alpha=\pi^*\nabla_E-\sum_i\eta_iN_i,\quad \nabla_E^2=\sum_i\Omega_iN_i,\quad \nabla R_\alpha=R_\alpha\widetilde\nabla_\alpha.
\end{equation}
Since the frame is parallel along the radial segments, the connection has no radial component. It follows from the curvature identity in \eqref{eq:full-normal-connection} that $\widetilde\nabla_\alpha^2=0$. Along a positive normal circle, a horizontal section satisfies $ds=N_i\,d\theta_i\,s$, so the holonomy is $e^{N_i}$ with our original choice of meridian.

The isometry $\psi_\alpha:E\to E_h|_C$ restricts to each $M_J$. Write $\widehat\psi_\alpha$ for the induced map on differential forms and $D_\alpha$ for the differential of \eqref{eq:cartan} in this chart. We transport the differential on $C$ by $\widehat\psi_\alpha$ and the connection on the punctured tube by $\pi^*\psi_\alpha$:
\begin{equation}\label{eq:cap-base-connection}
D_\alpha^\psi=\widehat\psi_\alpha D_\alpha\widehat\psi_\alpha^{-1},\quad
\widetilde\nabla_\alpha^\psi=(\pi^*\psi_\alpha)\widetilde\nabla_\alpha(\pi^*\psi_\alpha)^{-1}.
\end{equation}
In the first expression, $\psi_\alpha$ is differentiated only along $C$. To compare $\widetilde\nabla_\alpha^\psi$ with $\nabla_h$, put
\begin{equation}\label{eq:normal-frame-map}
S_\alpha=\Psi_\alpha(\pi^*\psi_\alpha)^{-1}:\pi^*(E_h|_C)\to E_h|_T.
\end{equation}
Both $S_\alpha$ and its inverse are smooth, and $S_\alpha|_C=\id$. On the punctured tube we have
\begin{equation}\label{eq:two-stage-cap-connection}
S_\alpha\widetilde\nabla_\alpha^\psi S_\alpha^{-1}
=\Psi_\alpha\widetilde\nabla_\alpha\Psi_\alpha^{-1}=G_hR_\alpha\widetilde\nabla_\alpha R_\alpha^{-1}G_h^{-1}
=G_h\nabla G_h^{-1}=\nabla_h.
\end{equation}
These identities are understood as identities of differential operators; in particular, the first equality takes into account the derivative of $S_\alpha$. On $T_J$, we have $S_\alpha\pi^*(\psi_\alpha|_{M_J})=\Psi_\alpha|_{\pi^*M_J}$, which is an isometry from the image bundle to $E_{h,J}$. By \eqref{eq:normal-images}, this isometry intertwines the logarithms, the two arrows, and the forms, and hence preserves the curvature and adjunction identities.

At $\boldsymbol t=\mathbf1$, we recover the diagram of Lemma~\ref{lem:original-intermediate-extension} after transport. By \eqref{eq:full-normal-connection}--\eqref{eq:two-stage-cap-connection}, the corresponding local system on the open part is $\mathcal L_h$. Thus the complex associated with this diagram is $\mathcal P_h$, with the pairing in \eqref{eq:cap-paired-extension}.

\begin{lemma}\label{lem:geometric-transitions}
\begin{enumerate}
    \item On overlaps, the equivalences with $\mathcal P$ and $\mathcal P_h$ intertwine the localization diagrams and their pairings. The coefficient transitions $\Psi_\beta^{-1}\Psi_\alpha=R_\beta^{-1}R_\alpha$ extend smoothly, even under changes of chart mixing tangential and normal coordinates.

    \item On each chain intersection, $\Phi_h$ induces an isomorphism of Rees diagrams preserving their pairings and compatible with the transitions, derived specialization, puncturing and permutation of normal directions, restriction to open sets, and the strict diagrams of Proposition~\ref{prop:multi-rees}(5). The comparisons and their higher compositions vary continuously over finite compact parameter polyhedra, extend relative to compatible collar data from the same finite diagrams, and are equivariant under finite groups preserving the data.
\end{enumerate}
\end{lemma}

\begin{proof}
(1) On an overlap of charts $\alpha$ and $\beta$, write $\mathcal K_\alpha,\mathcal K_{h,\alpha}$ for the local models and $\varepsilon_\alpha:\mathcal K_\alpha\simeq\mathcal P$, $\varepsilon_{h,\alpha}:\mathcal K_{h,\alpha}\simeq\mathcal P_h$ for the corresponding equivalences. Put
\begin{equation}\label{eq:geometric-full-map}
\gamma_{\beta\alpha}=\varepsilon_\beta^{-1}\varepsilon_\alpha,\quad
\gamma^h_{\beta\alpha}=\varepsilon_{h,\beta}^{-1}\varepsilon_{h,\alpha},\quad
\Phi_{h,\alpha}=\varepsilon_{h,\alpha}^{-1}\Phi_h\varepsilon_\alpha.
\end{equation}
Using the units and counits of these equivalences, we obtain
\[
\Phi_{h,\beta}\gamma_{\beta\alpha}\simeq\gamma^h_{\beta\alpha}\Phi_{h,\alpha}
\]
on the localization diagrams with their pairings. On the common punctured chart, the height corrections cancel:
\[
\Psi_\beta^{-1}\Psi_\alpha=R_\beta^{-1}G_h^{-1}G_hR_\alpha=R_\beta^{-1}R_\alpha.
\]

At a given point, puncture the coordinates whose divisors are absent and choose a simply connected angular sector common to both charts. Writing $\eta_i=d\theta_i+a_i$, we choose on each base a flat frame for $\nabla_E-\sum_i a_iN_i$. In view of \eqref{eq:full-normal-connection}, the frame $H_\alpha=R_\alpha\exp(\sum_i\theta_{\alpha i}N_{i,\alpha})$ is horizontal on the sector. Thus $T_{\beta\alpha}=H_\beta^{-1}H_\alpha$ is constant and intertwines the labelled logarithms. Returning to the corrected frames, we have
\[
R_\beta^{-1}R_\alpha=\exp\left(\sum_i(\theta_{\beta i}-\theta_{\alpha i})N_{i,\beta}\right)T_{\beta\alpha}.
\]
The difference $\theta_{\beta i}-\theta_{\alpha i}$ is a local branch of the argument of the transition function for the same divisor section, divided by $2\pi$, and is smooth up to the face. A change of branch contributes the corresponding meridian in the horizontal frame.

Since $T_{\beta\alpha}$ intertwines the logarithms, it restricts to the image vertex $\im\prod_{j\in J}(e^{N_j}-1)=\im N_J$. The transition $\gamma_{\beta\alpha}^J$ between the corresponding image bundles is therefore obtained by restricting the matrix above to the image vertex and taking its boundary value. This description remains valid when the two tubular projections have different tangential components. In particular,
\[
\gamma_{\beta\alpha}^{J\cup\{i\}}c_{i,\alpha}=c_{i,\beta}\gamma_{\beta\alpha}^J,\quad
\gamma_{\beta\alpha}^Jv_{i,\alpha}=v_{i,\beta}\gamma_{\beta\alpha}^{J\cup\{i\}},\quad
q_{J,\beta}(\gamma_{\beta\alpha}^Jx,\gamma_{\beta\alpha}^Jy)=q_{J,\alpha}(x,y).
\]
After conjugating the flat differentials by the operators $\mathcal C_a$ in \eqref{eq:cartan-change}, we apply Lemma~\ref{lem:paired-transfer} to transfer the comparison in \eqref{eq:geometric-full-map}, including the pairings and their attaching homotopies.

(2) On $O_{\boldsymbol I}$, use a superscript $h$ for the filtration diagram in $\mathcal P_h$. Since $\Phi_h$ intertwines the monodromy logarithms, it preserves the filtration steps and their joint intersections by \eqref{eq:W-kernel}. Denote by $i_{\boldsymbol a}$ the inclusion into $\mathcal P$, by $i_{\boldsymbol a,\boldsymbol b}$ the inclusion of steps for $\boldsymbol a\leq\boldsymbol b$, and by $\Phi_{h,\boldsymbol a}$ the restriction of $\Phi_h$. Then
\begin{equation}\label{eq:cap-filtration-diagram}
\Phi_hi_{\boldsymbol a}=i_{\boldsymbol a}^h\Phi_{h,\boldsymbol a},\quad
\Phi_{h,\boldsymbol b}i_{\boldsymbol a,\boldsymbol b}=i_{\boldsymbol a,\boldsymbol b}^h\Phi_{h,\boldsymbol a},\quad
\Phi_hN_i=N_i^h\Phi_h.
\end{equation}
By \eqref{eq:cap-paired-extension}, the restricted maps preserve the pairings, including those that vanish by orthogonality. Taking the graded sum, we obtain an isomorphism
\[
\mathscr R_{\boldsymbol I}(\Phi_h):\mathscr R_{\boldsymbol I}(\mathcal P)\to\mathscr R_{\boldsymbol I}(\mathcal P_h)
\]
preserving the pairings and compatible with the orthogonal quotients and strict diagrams of Proposition~\ref{prop:multi-rees}(5), including the split graph sequences.

Choose multigradings compatible with the forms as in Lemma~\ref{lem:paired-multigrading}, and write $f:E\to E'$ for an induced horizontal isometry of coefficient diagrams. Denote by $g_{\boldsymbol t},g'_{\boldsymbol t}$ multiplication by $\boldsymbol t^{-\boldsymbol a}$ in multidegree $\boldsymbol a$. We claim that 
\begin{equation}\label{eq:cap-rees-horizontal}
f_{\boldsymbol t}=g'_{\boldsymbol t}fg_{\boldsymbol t}^{-1},\quad
\nabla'_{\boldsymbol t}f_{\boldsymbol t}=f_{\boldsymbol t}\nabla_{\boldsymbol t}.
\end{equation}
Applying the block calculation in the proof of Proposition~\ref{prop:multi-rees} to $f$ and $f^{-1}$, we see that both $f_{\boldsymbol t}$ and its inverse have polynomial entries. The connection identity in \eqref{eq:cap-rees-horizontal} holds by conjugation for nonzero parameters and hence, by polynomiality, on every face, including the spatial derivative $d_xf_{\boldsymbol t}$. The same argument applies to the arrows.

Finite recollement and derived extension of scalars preserve the fibers, cofibers, duals, and attaching homotopies of these finite models. For a continuous map from a finite compact polyhedron $B$ to the parameter space, we take the derived tensor product with $C(B,\R)$. The connections differentiate in the spatial variables and depend continuously on the parameters. Since every active label belongs to $I_1$ by Lemma~\ref{lem:chain-cover}, it follows from Proposition~\ref{prop:multi-rees}(4) that on every face with a zero parameter, the supported coefficients carry their specialized flat connections, with holonomy $\exp(N_{i,\boldsymbol t})$ along a punctured normal circle. Here we specialize the entire Rees diagram rather than take a new intermediate extension.

As in Lemma~\ref{lem:intrinsic-source}, the vanishing of negative Hom groups in the perverse heart allows us to lift \eqref{eq:cap-filtration-diagram} coherently. Taking graded sums, finite cones, and duals, we obtain the corresponding relations on the Rees models, with higher comparisons on the cones given by the maps $F_k$ of Lemma~\ref{lem:paired-transfer}. At $t_\nu=1$, we omit the corresponding filtration, whereas at $t_\nu=0$, we take the derived restriction of the same diagram. These operations commute with restriction to common open sets. When permuting the normal directions, we use the exterior Koszul signs and obtain the higher comparisons by the same transfer.

For the relative assertion, we extend the admissible heights and the splittings from compatible collars using Proposition~\ref{prop:hodge-cap} and Lemma~\ref{lem:paired-multigrading}, respectively. We then use the preceding formulas to extend the comparisons and their higher compositions continuously. For a finite group preserving the data, we use invariant metrics and heights and the equivariant orthogonal splitting obtained by averaging and polynomial correction. In every case, we have
\begin{equation}\label{eq:cap-marking-preserved}
S_\alpha(\pi^*\psi_\alpha)=\Psi_\alpha=G_hR_\alpha.
\end{equation}
Thus the map on the open local system is precisely the original transport with its height correction. 
\end{proof}

To glue the local deformations, we choose a path of Rees parameters for each intersection of the cover. On a face of the simplex, this path must agree with that for the chain obtained by omitting the corresponding member of the cover.

\begin{definition}\label{def:rees-path}
For a chain $\boldsymbol I=(I_1,\ldots,I_s)$, denote by $\boldsymbol\lambda=(\lambda_1,\ldots,\lambda_s)$ the barycentric coordinates on $\Delta^{s-1}$. We define the path of Rees parameters by
\begin{equation}\label{eq:simplex-path}
t_\nu(z,\boldsymbol\lambda)=1-z\lambda_\nu/\max_\mu\lambda_\mu,\quad 0\leq z\leq1.
\end{equation}
Over $O_{\boldsymbol I}$, we take the derived pullback of $\mathscr R_{\boldsymbol I}(\mathcal P)$ together with its pairing along this path.
\end{definition}

At $z=0$, all the parameters $t_\nu$ equal one, whereas at $z=1$, we have $t_\nu=0$ whenever $\lambda_\nu=\max_\mu\lambda_\mu$. On the face $\lambda_\nu=0$, we have $t_\nu=1$.

We distinguish two kinds of repetition. If a refinement repeats a cover label, we add the barycentric coordinates of its occurrences before applying \eqref{eq:simplex-path} to the distinct labels. This procedure is compatible with deletions and further repetitions. If two filtrations coincide, choose a common grading and note that on a generator of degree $a$ we have $t_1^at_2^a=(t_1t_2)^a$. We therefore multiply the Rees parameters corresponding to repeated filtrations, both for the modules and for their arrows and pairings. Both procedures are compatible with restriction to open sets and to the other parameter faces.

The following is the main result of this section. 

\begin{theorem}\label{thm:global-paired-family}
On the chain intersections, the Rees objects form a homotopy-coherent family of self-dual constructible complexes with perfect stalks and costalks. Along the paths of Definition~\ref{def:rees-path}, we obtain a homotopy-coherent \v{C}ech diagram with the following properties. 
\begin{enumerate}
\item At $\boldsymbol t=\mathbf1$, we recover $\mathcal P$ with its original transport and pairing. On every face with a zero parameter, the family splits as a direct sum over the active supports, including $C_\varnothing$, with the shifts, specialized flat connections, and forms as in Proposition~\ref{prop:multi-rees}(4). The transitions preserve these summands. The summand indexed by $J$ has signed bundle class $(-1)^{|J|}J_J$ on its domain.
\item In each normal chart, the equivalence with the Rees family is compatible with stalks, costalks, links, and attaching morphisms. The isometries $\Psi_\alpha$ carry the coefficient diagram to that of the smooth bundles $E_{h,J}$ and intertwine the transitions induced by the original geometry.
\item These comparisons are compatible with puncturing normal coordinates, restriction to parameter faces and open sets, the strict exact and isotropic diagrams of Proposition~\ref{prop:multi-rees}(5), and composition on the finite cover. The same assertions hold over finite compact parameter polyhedra, relative to compatible collar data from these diagrams. If a finite group preserves the original data, the comparisons are equivariant for invariant geometric choices.
\end{enumerate}
\end{theorem}

\begin{proof}
By Lemma~\ref{lem:intrinsic-source}, each local diagram is equivalent to the intrinsic Rees object with its pairing. On the \v{C}ech face $\lambda_\nu=0$, we restrict the family for the shorter chain to $O_{\boldsymbol I}$. On each finite model, this restriction commutes with derived extension of scalars. Since $t_\nu=1$ on this face by \eqref{eq:simplex-path}, omitting the corresponding filtration recovers precisely the restricted family. For the degeneracies, we use the two rules for repeated indices described above.

(1) At $z=0$, we recover the intermediate extension with its pairing by Proposition~\ref{prop:multi-rees}(3) and Lemma~\ref{lem:original-intermediate-extension}. At $z=1$, at least one parameter is zero. Since all active labels belong to $I_1$ and hence to every member of the chain, we may apply Proposition~\ref{prop:multi-rees}(4) on every face with a zero parameter to obtain the asserted summands, shifts, and specialized flat connections.

It remains to check that the transitions preserve these summands and to compute their signed classes. Consider two flat coefficients $V_J,V_K$ on a common zero face, with locally projective fibers over the coefficient ring of that face. Write $i_J:C_J\to P$ for the inclusion, $d_J=p-|J|$ and $W=C_{J\cup K}$. By adjunction and the complex orientation of the normal disk of $W$ in $C_K$, we have locally
\[
R\Hom_P(i_{J*}V_J[d_J],i_{K*}V_K[d_K])
\simeq R\Gamma(W,\mathcal Hom(V_J|_W,V_K|_W))[-|J\mathbin{\triangle}K|].
\]
Indeed, the normal disk has real dimension $2|J\setminus K|$ and trivial orientation line, so the total shift is $d_K-d_J-2|J\setminus K|=-|J\mathbin{\triangle}K|$. For $J\ne K$, the complex on the right has no cohomology in degrees at most zero, whereas for $J=K$, its degree-zero cohomology consists of parallel maps of the coefficients. Thus the transitions cannot mix different summands. On each summand, the transition is the coefficient map computed in Lemma~\ref{lem:geometric-transitions} and specialized in \eqref{eq:cap-rees-horizontal}.

Choose a multigrading compatible with the pairing as in Lemma~\ref{lem:paired-multigrading}. We associate to a vector $v$ of degree $\boldsymbol a$ the free Rees generator $\boldsymbol t^{\boldsymbol a}v$, whose class remains a generator after specialization. Since vectors of opposite multidegrees pair with exponent zero, we obtain a smooth isometry with $E_{h,J}$ equipped with $s_J$. By \eqref{eq:beta-J}, its signed class is $(-1)^{|J|}J_J$.

(2) The comparison on coefficients is $S_\alpha\pi^*\psi_\alpha=\Psi_\alpha$ by \eqref{eq:cap-marking-preserved}. The assertions about the localization diagrams and the compatibility of the coefficient maps with the transitions follow from Lemma~\ref{lem:geometric-transitions}(1).

(3) The remaining assertions for compatibility, relative extension, and equivariance follow from Lemma~\ref{lem:geometric-transitions}(2).
\end{proof}

In the next section, we use the homotopy-coherent diagram of Theorem~\ref{thm:global-paired-family} to relate the signature of the original intersection complex to the signed bundle classes on the supports $C_J$.

%
%


\section{Equivariant \texorpdfstring{$K$}{K}-homology and the signature formula}\label{sec:equiv}

In this section, we compute the equivariant signature of the middle cohomology of a transverse slice. Each intersection of divisors on the cover contributes an index. To compute these indices, we apply equivariant $K$-homology to the self-dual complexes constructed in last section and compare the two orientations on the fixed sets. We take invariants only after summing the equivariant indices.

Let $Z$ be a smooth projective complex variety of dimension $n$, and let $B=\sum_{i=1}^mB_i$ be a divisor with simple normal crossings. Let $[Y/H]$ be the root stack of Lemma~\ref{lem:finite-root-cover} and $F_Y:Y\to Z$ the finite map, where $H$ is a product of finite cyclic groups. In this section, we take all root orders to be at least two, doubling them if necessary. The monodromy on the cover remains unipotent, and the inertia group along each divisor is nontrivial.

On the complement of the original components of $B$, fix an admissible polarized rational variation $\mathbb V$ of \emph{odd} weight $w$ which extends across the auxiliary components. We assume that its pullback to $Y$ has unipotent monodromy and that the inertia groups along the auxiliary components act trivially on the coefficients. Writing $S_{\mathbb V}$ for the polarization, we use the real bilinear form $Q=\epsilon_w S_{\mathbb V}$, where $\epsilon_w=(-1)^{w(w+1)/2}$. As before, $\mathbb D$ denotes Verdier duality.

Let $P$ be a closed oriented smooth manifold of real dimension $2p$, with $p\geq3$ odd. Fix a smooth embedding $e=(f,g):P\to Z^{\mathrm{an}}\times S^{2b}$ transverse to every labelled stratum, together with a complex framing of its normal bundle of complex rank $c=n+b-p\geq0$. We equip the sphere with its bounding stable complex structure. Put $E_i^Y=(F_Y^{-1}B_i)_{\mathrm{red}}$ and, for $J\subseteq[m]$, write $E_J^Y=\bigcap_{j\in J}E_j^Y$, with $E_\varnothing^Y=Y$. On the slice, set
\[
M=P\times_ZY,\quad C_i=M\times_YE_i^Y,\quad C_J=\bigcap_{j\in J}C_j,\quad U_M=M\setminus\bigcup_iC_i,
\]
with $C_\varnothing=M$. We equip $M$ and its submanifolds $C_J$ with the induced $H$-equivariant stable complex structures and order the complex normal line bundles by their labels. For the projection $f_J:C_J\to E_J^Y$, we have the stable tangent bundle identity
\begin{equation}\label{eq:stable-tangents}
TC_J\oplus\underline{\C}^{c}\simeq f_J^*TE_J^Y\oplus\underline{\C}^{b}.
\end{equation}

The action of $H$ on $U_M$ is free, with quotient $P\setminus f^{-1}(B)$. Write $\widetilde{\mathbb V}$ for the pullback of $\mathbb V$ to $U_M$, with its full $H$-action, and $\IC'_M(\widetilde{\mathbb V}_\R)$ for the unshifted intersection complex. The form induced by $Q$ on the middle cohomology $V_{\mathrm{mid}}=H^p(M;\IC'_M(\widetilde{\mathbb V}_\R))$ is symmetric. 

\begin{definition}
Choose an $H$-invariant orthogonal decomposition $V_{\mathrm{mid}}=V_{\mathrm{mid}}^+\oplus V_{\mathrm{mid}}^-$ into positive and negative subspaces. The equivariant signature is defined by
\begin{equation}\label{def:middle-signature}
\operatorname{Sig}_H(M,\widetilde{\mathbb V},Q)=[(V_{\mathrm{mid}}^+)_\C]-[(V_{\mathrm{mid}}^-)_\C]\in R_\C(H),
\end{equation}
where $R_\C(H)$ denotes the complex representation ring of $H$.
\end{definition}


\subsection{From equivariant Verdier duality to \texorpdfstring{$K$}{K}-homology}

In constructing the realization, we allow $H$ to be any finite group. Write $\KU_H^{\mathrm{BM}}$ for genuine equivariant complex Borel--Moore $K$-homology. On a finite $H$-CW pair, we use the representation spectrum at each orbit, without completion. Throughout, the forms are real. We work over $\Lambda=\Z[1/2]$ when computing the map on coefficients and the contribution of a normal line bundle, and pass to rational coefficients for the homotopies comparing characteristic classes. In both cases, localization is understood on homotopy groups.

\begin{definition}\label{def:group-ring-pairing}
Let $L\subseteq H$ be the stabilizer of a cell. We regard a perfect real complex with $L$-action on this cell as a perfect complex over $\R[L]$. For an $L$-invariant pairing $q$, define the $\R[L]$-valued pairing
\begin{equation}\label{eq:group-ring-form}
q_L(x,y)=\sum_{\ell\in L}q(x,\ell y)\ell\in\R[L],
\end{equation}
where the involution on $\R[L]$ is determined by $\ell^*=\ell^{-1}$.
\end{definition}

Taking the coefficient of the identity in $q_L(x,y)$ recovers $q(x,y)$ and hence ordinary real duality. To verify projectivity over $\R[L]$, choose an equivariant surjection from a free $\R[L]$-module onto a module that is projective over $\R$. We may choose an $\R$-linear splitting and average it over $L$ to obtain an $\R[L]$-linear splitting. The same argument applies with $\R$ replaced by $C(Q,\R)$ for a compact polyhedron $Q$.

Suppose that a face has stabilizer $L$ and one of its coface has stabilizer $J\subseteq L$. Denote by $u$ the generization map to this coface. The incidence map is given by
\begin{equation}\label{eq:coset-incidence}
v\longmapsto\operatorname{sgn}(\text{incidence})\sum_{a\in L/J}a\otimes u(a^{-1}v).
\end{equation}
We obtain the adjoint incidence map with respect to the trace pairing. Under conjugation of the stabilizers, the lifts in \eqref{eq:group-ring-form} and \eqref{eq:coset-incidence} are merely reindexed. For a tower of subgroups, summing successively over the two sets of cosets is equivalent to summing over the cosets for the composite inclusion.

We work with projective symmetric $L$-theory. Over a compact parameter polyhedron $T$, on which $L$ acts trivially, the coefficient algebra is the real $C^*$-algebra $C(T,\R[L])$ with involution induced by $\ell^*=\ell^{-1}$. We represent perfect complexes by bounded complexes of finitely generated projective modules. Derived extension of scalars to a face of $T$ commutes with duality and finite cones.

Write $\beta\in\KU_2(\mathrm{pt})$ for the complex Bott generator and $b_\R\in L_4(\R)$ for the positive real periodicity class. For the trivial group, the comparison at a point satisfies
\[
\Phi_1(b_\R)=\frac{\beta^2}{4},
\]
where $\Phi_1$ is obtained by inverting the periodic comparison and then applying complexification (see Lemma~\ref{lem:periodic-comparison}). For each even integer $d\geq0$, put $\mu_d=\beta^d/2^d$, so that $\mu_0=1$.

For $J\subseteq L\subseteq H$, denote by $t_J^L:\R[L]\to\R[J]$ the trace map sending $\sum_\ell a_\ell\ell$ to $\sum_{\ell\in J}a_\ell\ell$. We restrict an $\R[L]$-valued form to $J$ by composing it with $t_J^L$.

\begin{lemma}\label{lem:trace-duality}
For each perfect $\R[L]$-complex $V$, we have a natural equivalence
\begin{equation}\label{eq:trace-dual}
\Hom_{\R[L]}(V,\R[L])\xrightarrow{\sim}\Hom_{\R[J]}(V,\R[J]),\quad\varphi\longmapsto t_J^L\circ\varphi.
\end{equation}
Both restriction by trace and orthogonal induction commute with shifted duality. They preserve positive forms, hyperbolic forms, and specified isotropic submodules, and are compatible with conjugation, composition along towers of subgroups, and continuous variation over compact polyhedra. For perfect complexes $V$ over $\R[J]$ and $W$ over $\R[L]$, both equipped with forms, the projection formula is expressed by the isometry
\begin{equation}\label{eq:trace-projection}
\operatorname{Ind}_J^L(V\otimes\operatorname{Res}_J^LW)\xrightarrow{\sim}\operatorname{Ind}_J^LV\otimes W,\quad a\otimes(v\otimes w)\longmapsto(a\otimes v)\otimes aw.
\end{equation}
\end{lemma}

\begin{proof}
The inverse of the map in \eqref{eq:trace-dual} is
\[
\psi\longmapsto\left(v\longmapsto\sum_{a\in L/J}a\,\psi(a^{-1}v)\right).
\]
By $\R[J]$-linearity of $\psi$, the summand indexed by $aJ$ is independent of the choice of representative $a$. Since left translation permutes the cosets, the resulting map is $\R[L]$-linear. Only the identity coset survives under $t_J^L$. In the other composite, the summand indexed by $aJ$ recovers the $aJ$-component of $\varphi(v)$. Both maps commute with the differentials and bidual evaluation, and hence with shifted duality.

For the group-ring form, we have $t_1^Lq_L=q$. If $a=\sum_\ell a_\ell\ell$, then $t_1^L(a^*a)=\sum_\ell a_\ell^2$, so positivity is preserved under the coefficient trace. Under orthogonal induction, the summands indexed by $L/J$ carry the translates of the original form and isotropic submodule. In particular, induction preserves positive and hyperbolic forms. For $K\subseteq J\subseteq L$, the compatibility with successive restriction and induction is expressed by
\[
t_K^J\circ t_J^L=t_K^L,\quad a\otimes(b\otimes v)\longmapsto ab\otimes v,
\]
respectively. The latter map is an isometry, since it identifies the orthogonal summands indexed successively by $L/J$ and $J/K$ with those indexed by $L/K$. Compatibility with conjugation follows by reindexing the summands.

Since $q_W(aw,aw')=q_W(w,w')$, the map in \eqref{eq:trace-projection} preserves the form on each coset, and distinct cosets are orthogonal. To form the tensor product with diagonal action, we take the exterior product and then restrict along the diagonal by trace. All these maps are defined by finite sums, commute with cones and shifted forms, and depend continuously on their coefficients. The same arguments therefore apply to perfect complexes over compact parameter polyhedra and to restrictions to their faces.
\end{proof}

Let $L$ be a finite group and $T$ a compact parameter polyhedron. Consider the map of spectra
\begin{equation}\label{eq:periodic-L-K}
L\bigl(C(T,\R[L])\bigr)[1/2]\to K\bigl(C(T,\C[L])\bigr)[1/2]
\end{equation}
obtained by inverting the periodic comparison of Land--Nikolaus--Schlichting \cite{LNS23} over $\Lambda=\Z[1/2]$ and then applying complexification.

\begin{lemma}\label{lem:periodic-comparison}
The map \eqref{eq:periodic-L-K} is compatible with the functors with duality in Lemma~\ref{lem:trace-duality}, exterior and diagonal tensor products, and maps of finite diagrams of perfect complexes with forms. In degree zero, the image of $(V,q)$ with $q$ symmetric is $[V^+_\C]-[V^-_\C]$, where $V^+$ and $V^-$ are the positive and negative bundles. Under this map, the action of $b_\R$ corresponds to multiplication by $\beta^2/4$.
\end{lemma}

\begin{proof}
Put $A=C(T,\R[L])$ and write $k(A)$ for connective topological $K$-theory, with $\mathrm{ko}=k(\R)$. By \cite[Theorem~4.1]{LNS23}, there is a natural equivalence
\[
L(A)\simeq k(A)\otimes_{\mathrm{ko}}L(\R).
\]
Under the comparison, the degree-eight real Bott class $\beta_\R$ is mapped to $16b_\R^2$ \cite[Example~9.2]{LNS23}. Thus the periodic comparison is invertible over $\Lambda$, and \eqref{eq:periodic-L-K} is defined over this ring.

Recall the natural cofiber sequence
\[
k(A)_{hC_2}\xrightarrow{\mathrm{hyp}}\mathrm{GW}^{\mathrm{top}}(A)\to L(A)
\]
of \cite[Proposition~3.2 and Corollary~3.3]{LNS23}. On connective covers, the comparison is induced by the diagonal and difference maps with respect to the positive and negative parts of $\mathrm{GW}^{\mathrm{top}}(A)$ \cite[Corollary~3.6 and Remark~4.2, (4.2)]{LNS23}. By Lemma~\ref{lem:trace-duality}, restriction by trace, orthogonal induction and conjugation preserve positive forms, hyperbolic forms and the specified Lagrangians. They therefore act on the cofiber diagram, and the inverse periodic comparison is natural with respect to these functors. For exterior products, we use the lax symmetric monoidal structure of the comparison, and for diagonal tensor products, we further restrict along the diagonal by trace.



The same construction applies to finite diagrams with their specified nullhomotopies and is compatible with restriction to parameter faces. More precisely, denoting by $\varphi_{L,Q}$ the map in \eqref{eq:periodic-L-K} over $Q$, for a face inclusion $\rho:Q'\hookrightarrow Q$ we have
\[
K(\rho^*)\circ\varphi_{L,Q}\simeq\varphi_{L,Q'}\circ L(\rho^*).
\]

In degree zero, the difference map followed by complexification sends $(V,q)$ to $[V^+_\C]-[V^-_\C]$. In particular, a real irreducible representation of quaternionic type occurs with multiplicity two after complexification, with the sign prescribed by the form.

For the complex comparison $\tau_\C$, we have $\tau_\C(\beta)=2b_\C$, where $b_\C\in L_2(\C)$, and $b_\R$ complexifies to $b_\C^2$ \cite[Lemma~9.1 and Example~9.2]{LNS23}. Hence, for even $d\geq0$,
\[
\Phi_1(b_\R^{d/2})=(\beta/2)^d=\mu_d.  \qedhere
\] 
\end{proof}

We next construct the spatial realization of the comparison map in \eqref{eq:periodic-L-K}. We begin with finite cellular complexes computing derived sections and their duals.

\begin{lemma}\label{lem:cellular-resolution}
Let $T$ be a finite $H$-simplicial complex without inversions, and let $\mathcal F$ be an $H$-equivariant complex constructible with respect to its simplex stratification. Suppose that $\mathcal F$ has perfect stalks and costalks and a perfect Verdier pairing. Then the following assertions hold.
\begin{enumerate}
\item Derived sections, with or without compact supports, can be computed by finite cellular resolutions whose terms at cells with stabilizer $L$ are perfect over $\R[L]$.
\item The given Verdier pairing is represented in these resolutions using the incidence and duality maps in \eqref{eq:coset-incidence} and \eqref{eq:trace-dual}.
\item These resolutions commute with restriction to subcomplexes and with localization on their open complements.
\item The preceding assertions remain valid for polynomial Rees families after derived extension of scalars to the ring of continuous functions on a compact parameter polyhedron.
\end{enumerate}
\end{lemma}

\begin{proof}
(1) We use cochains on strict chains of faces $\sigma_0<\cdots<\sigma_q$ with values in the coefficient at $\sigma_q$. Denote by $u_{\sigma\tau}$ the generization map from $\sigma$ to $\tau$. On a chain $\gamma=(\sigma_0<\cdots<\sigma_{q+1})$, the cellular part of the differential is
\[
(\delta x)_\gamma=\sum_{j=0}^{q}(-1)^j x_{\gamma\setminus\sigma_j}+(-1)^{q+1}u_{\sigma_q\sigma_{q+1}}(x_{\gamma\setminus\sigma_{q+1}}).
\]
On the open star of $\sigma$, the augmented cochain complex is contracted by inserting $\sigma$ as the initial face, with repeated faces vanishing after normalization. Hence the augmentation from the coefficient at $\sigma$ is a quasi-isomorphism. Restriction to a smaller star is represented by projection onto its face chains and corresponds under the augmentations to the original generization map. For compactly supported sections, an oriented open $d$-cell with coefficient $V$ contributes $V[-d]$. Projectivity over the stabilizer group rings follows from the averaging argument above.

(2) The exceptional restriction is computed as the fiber of restriction to the link. A cell and its dual cell in the link are paired by evaluation with the oriented incidence sign. At each stabilizer we use the group-ring pairing \eqref{eq:group-ring-form}. By \eqref{eq:coset-incidence} and \eqref{eq:trace-dual}, the incidence maps between different stabilizers are adjoint to the corresponding dual incidence maps. Thus the cellular resolutions represent the original Verdier pairing, including the homotopies in its off-diagonal entries.

(3) For a closed subcomplex $S\subset T$, restriction is represented by projection onto the chains in $S$. Denote by $j$ the inclusion of its complement. By the localization triangle, the fiber of this projection is $R\Gamma(T,j_!j^*\mathcal F)$. Since $T$ is compact, this computes the compactly supported sections of the complement. Applying Verdier duality, we obtain the corresponding triangle with $Rj_*$ for ordinary sections.

(4) The finite Rees models of Lemma~\ref{lem:intrinsic-source} and Proposition~\ref{prop:multi-rees} have projective terms, with specified maps and homotopies under restriction. We apply the cellular resolution to each entry and then take the derived tensor product with $C(B,\R)$ for a compact parameter polyhedron $B$. The finite cones and the identities between their maps are preserved under derived extension of scalars.
\end{proof}

\begin{definition}\label{def:constructible-L}
For a finite $H$-polyhedron $T$, denote by $L_H^{\mathrm{sh}}(T)$ the projective symmetric $L$-theory spectrum of the category of $H$-equivariant real constructible perfect complexes with Verdier duality, allowing subdivisions of $T$. For a closed $H$-invariant subpolyhedron $S\subset T$, define $L_H^{\mathrm{BM}}(T\setminus S)$ as the $L$-theory spectrum of the Verdier quotient by the full subcategory of complexes supported on $S$, equipped with the induced duality.
\end{definition}

The localization sequence is
\[
L_H^{\mathrm{sh}}(S)\to L_H^{\mathrm{sh}}(T)\to L_H^{\mathrm{BM}}(T\setminus S).
\]
To apply this sequence to Rees families, we first describe localization on a triangulation, before specializing the parameters.

Put $N=|T|\setminus|S|$ and $A=C(Q_{\mathrm{par}},\R)$ for a compact parameter polyhedron $Q_{\mathrm{par}}$, so that $A=\R$ when $Q_{\mathrm{par}}$ is a point. Choose a common invariant subdivision of the pair $(T,S)$. Denote by $P(T)$ the face poset of this subdivision, with arrows from faces to cofaces, and set
\[
\mathcal C_{T,A}=\operatorname{Fun}\bigl(P(T),\operatorname{Perf}(A)\bigr)^H,
\]
where the superscript denotes equivariant diagrams. Write $\mathcal C_{S,A}$ for the full subcategory of diagrams supported on $S$ and $\mathcal C_{N,A}$ for the category of equivariant diagrams on $P(T)\setminus P(S)$. For the open inclusion $j:N\hookrightarrow |T|$, the restriction functor $j^*$ has left adjoint $j_!$ given by extension by zero and right adjoint $Rj_*$ given by finite right Kan extension. Since $j^*j_!\simeq\id$ and $\ker j^*=\mathcal C_{S,A}$, we have an equivalence
\begin{equation}\label{eq:finite-poincare-quotient}
\mathcal C_{T,A}/\mathcal C_{S,A}\simeq\mathcal C_{N,A}.
\end{equation}

We compute Verdier duality using $A$-duality on the finite costalk and link complexes. It preserves $\mathcal C_{S,A}$, and the natural isomorphism $j^*\mathbb D_T\simeq\mathbb D_Nj^*$ is compatible with biduality. Since $2$ is invertible in $A$, the symmetric Poincar\'e functor is given by $F\mapsto\operatorname{map}(F,\mathbb DF)^{hC_2}$, with the involution induced by biduality. Under \eqref{eq:finite-poincare-quotient}, the induced Poincar\'e functor is the one associated with Verdier duality on $\mathcal C_{N,A}$. Thus \eqref{eq:finite-poincare-quotient} is a Poincar\'e--Verdier quotient, and we have $\mathbb D_Tj_!\simeq Rj_*\mathbb D_N$.

For Verdier duality on constructible complexes, we refer to \cite[Construction~1 and Proposition~3]{Lurie11a}. Applying \cite[Corollary~4.4.5]{CDH23} to the quotient and passing to the filtered colimit over subdivisions, we obtain the localization sequence. The effect of shifting the duality on $L$-theory is described in \cite[Corollary~4.4.6]{CDH23}. For the nonequivariant construction on polyhedra, see also \cite[p.~2 and Propositions~4--5]{Lurie11b}.

\begin{proposition}\label{prop:equivariant-realization}
For a finite $H$-simplicial complex $T$, there is a natural transformation
\begin{equation}\label{eq:spatial-realization}
\Phi_{H,T}:L_H^{\mathrm{sh}}(T)[1/2]\to\KU_H^{\mathrm{BM}}(T)[1/2]
\end{equation}
induced by the maps in \eqref{eq:periodic-L-K}, with the following properties:
\begin{enumerate}
\item It commutes with proper piecewise linear (PL) pushforward on finite models, localization, and restriction to invariant open complements of subpolyhedra. After homotopy localization, it is functorial on finite $H$-CW spaces.
\item It respects exterior products, induction, restriction by trace, and conjugation.
\item For finite diagrams over continuous parameter spaces, the resulting families preserve the specified isotropic reductions and homotopies from graphs.
\item On a smooth oriented support, the realization of a flat coefficient with parallel pairing is locally the scalar orientation tensored with the full coefficient representation, with its given parallel transport.
\end{enumerate}
\end{proposition}

\begin{proof}
(1) We first construct the map $\Phi_{H,T}$ and establish its functoriality. Let $\mathcal O_H$ be the orbit category. An $H$-equivariant constructible perfect complex on $H/L$ is a perfect $\R[L]$-complex, with duality given by \eqref{eq:group-ring-form}. Pushforward along $H/J\to H/L$ is orthogonal induction. Thus the value of the constructible theory on an orbit is $E_H(H/L)=L(\R[L])$. Consider the derived coend
\begin{equation}\label{eq:orbit-assembly}
\operatorname{Map}_H(-,T)_+\otimes_{\mathcal O_H}^{\mathbf L}E_H.
\end{equation}
We construct the counit from \eqref{eq:orbit-assembly} to $L_H^{\mathrm{sh}}(T)$ using proper pushforward.

We begin with proper PL maps on common finite subdivisions, for which pushforward preserves constructibility. In the interval bordism of \cite[Remark~2, Lemma~3 and Proposition~4]{Lurie11b}, equip the interval with the trivial $H$-action and the pullback with its original equivariant structure. We thus obtain pushforward after homotopy localization. By equivariant simplicial approximation, the mapping spaces in \eqref{eq:orbit-assembly} is computed by PL singular simplices. For a chain of orbits $O_0\to\cdots\to O_q$ and a PL simplex $u:O_q\times\Delta^r\to T$, consider the two proper pushforwards
\[
E_H(O_0)\xleftarrow{\sim}L_H^{\mathrm{sh}}(O_0\times\Delta^r)\to L_H^{\mathrm{sh}}(T),
\]
where the left map is induced by projection and the right map by the composite to $T$. The left map is an equivalence by the interval bordism. The internal faces compose adjacent orbit maps, the first face applies the map on coefficients, and the last face composes with the map to $T$. These operations agree with the composition laws for proper pushforward. Inverting the projection in the functor category, we obtain the counit together with its composition homotopies. On an orbit, this is the Yoneda equivalence.

On $H/L\times D^d$, both the coend theory and the constructible theory have absolute value $L(\R[L])$ by homotopy invariance and relative value $\Sigma^dL(\R[L])$ by localization at the boundary. Since the interval bordism commutes with shifts of duality, the relative equivalence respects the prescribed pairing on the cell. By excision, attaching a cell induces a map between the corresponding cofiber sequences. It follows from induction on the cells that the counit is an equivalence for every finite $H$-polyhedron and every finite pair. For a family over a compact polyhedron $Q$, the same argument applies with $L(C(Q,\R[L]))$ as the value on $H/L$.

Under \eqref{eq:periodic-L-K}, the coefficient functor maps $H/L$ to $K(\C[L])$, with induction on orbit maps. The analytic equivariant $K$-homology spectrum
\[
\operatorname{map}_{\mathrm{KK}^H}(C_0(T),\C)
\]
of \cite[Definition~1.14, Theorem~1.15 and Corollary~1.24]{BEL25} has the same orbit coefficients. Indeed, a cycle over $C(H/J)$ splits into Hilbert modules indexed by the cosets in $H/J$. By precomposing with $C(H/L)\to C(H/J)$, we take the direct sum of these Hilbert modules over each fiber of $H/J\to H/L$. Over the identity coset of $L$, the resulting module and its operators are induced from $J$ to $L$. We thereby obtain an equivalence of the coefficient functors on $\mathcal O_H$.

For a finite metrizable cell pair, the action of $H$ is proper and the closed subcomplex is second countable. By \cite[Proposition~1.12(1)]{BEL25}, the pair is split-closed, so the analytic theory satisfies excision by \cite[Theorem~1.15(3)]{BEL25}. By induction over the relative cells, we identify the coend for $K(\C[L])$ with genuine equivariant $K$-homology. Then we define $\Phi_{H,T}$ by inverting the constructible counit, applying the map of coends induced by \eqref{eq:periodic-L-K}, and composing with the analytic equivalence.

For the finite pair $(T,S)$ considered above, analytic localization is of the form
\begin{equation}\label{eq:finite-bm-localization}
\KU_H^{\mathrm{BM}}(N)\simeq\operatorname{cofib}\bigl(\KU_H(|S|)\to\KU_H(|T|)\bigr).
\end{equation}
Both counits and the comparison on orbits commute with proper pushforward, localization and restriction to invariant open complements. In particular, for a proper $H$-equivariant PL map $f:T\to T'$ between finite $H$-polyhedra, we have a homotopy-commutative square
\[
\begin{tikzcd}[column sep=large,row sep=large]
L_H^{\mathrm{sh}}(T)[1/2] \arrow[r,"\Phi_{H,T}"] \arrow[d,"f_*"'] & \KU_H^{\mathrm{BM}}(T)[1/2] \arrow[d,"f_*"]\\
L_H^{\mathrm{sh}}(T')[1/2] \arrow[r,"\Phi_{H,T'}"'] & \KU_H^{\mathrm{BM}}(T')[1/2].
\end{tikzcd}
\]
The homotopy is induced by the two counits and the comparison on orbit coefficients. After homotopy localization, the same construction is functorial on finite $H$-CW spaces.

(2) By Lemmas~\ref{lem:trace-duality} and~\ref{lem:periodic-comparison}, induction, restriction by trace and conjugation are compatible with the Grothendieck--Witt cofiber diagrams used in the comparison. For exterior products, we use the multiplicative structure of the coefficient comparison. At a change of stabilizer, compatibility with tensor products follows from the isometry \eqref{eq:trace-projection}. Restriction along the diagonal accounts for the diagonal action.

(3) The preceding operations apply to finite diagrams of cones. A map between cones includes the off-diagonal entry representing the specified homotopy, and this entry is preserved under matrix composition. Thus the construction respects the given isotropic reductions and the homotopies from their graphs at the spectrum level.

For a compact polyhedron $Q$, we have
\[
K(C(Q,\C[L]))\simeq\operatorname{Map}(Q_+,K(\C[L])). 
\]
Since a finite relative cell spectrum $V$ is dualizable, for any spectrum $E$ there is a natural equivalence
\[
V\wedge\operatorname{Map}(Q_+,E)\simeq\operatorname{Map}(Q_+,V\wedge E).
\]
Applying this equivalence on the orbit cells, we interpret realization with coefficients in $C(Q,\R[L])$ as a family of realizations over $Q$. Evaluation at a point and restriction to a face are induced by the corresponding homomorphisms of coefficient algebras. Hence a path or a higher simplex of such data restricts to the prescribed family on each face.

(4) On a contractible star, we use parallel transport to trivialize the flat local system as a representation of the stabilizer. The cell pairing is then the tensor product of the scalar Poincar\'e pairing with the group-ring form of this representation. The local identifications are related on overlaps by the original parallel transport. This proves the assertion on a smooth support. 
\end{proof}

We write $\Phi_H$ when the space is understood.

\begin{remark}
Aligholi's conjecture on the equivariant Hodge index relates the equivariant Hodge--Chern and signature classes; see \cite[Conjecture~1.6 and \S\S5--6]{Ali26} for the conjecture and localization at fixed points. Here the self-dual Rees families give a comparison for intermediate extensions on finite root covers.
\end{remark}


\subsection{Comparison of equivariant self-dual complexes}

The Rees deformation in \S\ref{sec:paired} relates the intersection complex on $M$ to flat coefficients on the intersections $C_J$, with the geometric orientation on each $C_J$. For the index calculation, however, we shall use the signature symbol.

\begin{definition}\label{def:signature-orientations}
For an $H$-equivariant real bundle $(E,b)$ with a nondegenerate form, write $\beta_H(E,b)$ for the equivariant class obtained by choosing an $H$-invariant metric in the definition of $\beta(E,b)$ in \S\ref{sec:paired}. If $b$ is symmetric, this class is $[E^+_\C]-[E^-_\C]$; if $b$ is alternating, it is $[E_\C^{J=-i}]-[E_\C^{J=+i}]$, with $b(x,y)=g(x,Jy)$.

Let $N$ be a smooth stably complex $H$-manifold of real dimension $2d$. We define its geometric orientation $u_{g,H}(N)$ as the image under $\Phi_H$ of the oriented constant Poincar\'e object in degree $2d$, and its signature orientation by
\begin{equation}\label{eq:signature-unit}
u_{s,H}(N)=2^{-d}\beta^d[D_{\mathrm{sig},N}],
\end{equation}
where $\beta$ is the Bott generator and $[D_{\mathrm{sig},N}]$ is the class of the signature symbol. By the equivariant Clifford symbol calculation, we have
\[
[D_{\mathrm{sig},N}]=\lambda_1(T^*N)\cap[D_{\mathrm{Spin}^c,N}],
\]
where $\lambda_1(E)=\sum_j[\Lambda^j E]$ and $[D_{\mathrm{Spin}^c,N}]$ is the Dirac class of the stable complex structure. We allow stabilization by trivial complex bundles and compare the two orientations in $\KU_H^{\mathrm{BM}}(N)_\Q$.
\end{definition}

To apply the comparison in even half-dimension with symmetric coefficients, we take the product with a surface carrying a flat symplectic plane bundle of nonzero index.

Fix a closed oriented surface $\Sigma$ of genus two. A cocompact Fuchsian representation of $\pi_1(\Sigma)$ lifts to $\mathrm{SL}_2(\R)$. The circle of rays of the resulting flat symplectic plane bundle $(K,q)$ has Euler number $\pm1$ \cite[\S2.2, Example~2.10 and Remark~2.11]{Mann15}. With the compatible complex structure described above, we thus have $\int_\Sigma c_1(K)=\pm1$. By Meyer's formula \cite[\S\S2.1--2.2, (2.1)]{RW24},
\begin{equation}\label{eq:surface-scalar}
s:=\sigma_q(\Sigma,K)=-4\int_\Sigma c_1(K)=\pm4\ne0.
\end{equation}
We keep this orientation and equip $\Sigma$ and $K$ with the trivial $H$-action. Then $\kappa=\Phi_1([K[1],q])\in\KU_0(\Sigma)_\Q$ has index $s$. When taking the product with $K[1]$, we multiply the pairing on the tensor product of the two complexes by $-1$. The resulting coefficient pairing is symmetric, and the half-dimension $p+1$ is even.

Put $\mathcal P_M=\IC'_M(\widetilde{\mathbb V}_\R)[p]$ and denote by $q_{\mathcal P_M}$ the pairing induced by $Q$ and integration.

Write $\widetilde{\mathcal E}$ for the pullback of the Deligne extension. On $C_J$, denote by $I_J^M$ the image of the product of the residues indexed by $J$, with the convention that the empty product is the identity. Define its filtration and equivariant class by
\begin{equation}\label{def:slice-coefficients}
F_J^a I_J^M=I_J^M\cap F^{a-|J|}(\widetilde{\mathcal E}|_{C_J}),\quad J_J^M=\sum_a(-1)^a[\Gr_{F_J}^a I_J^M]\in\KU_H^0(C_J).
\end{equation}
The action on $J_J^M$ is the given action of the root group. Let $(E_{h,J},s_J)$ denote the smooth real bundle with form constructed in Proposition~\ref{prop:hodge-cap}.

\begin{definition}\label{def:equivariant-classes}
Put $X_M=M\times\Sigma$ and denote by $A_H\in\KU_H^{\mathrm{BM}}(X_M)_\Q$ the image under $\Phi_H$ in degree zero of
\[
(\mathcal P_M\boxtimes K[1],-q_{\mathcal P_M}\boxtimes q).
\]
For $C_J\ne\varnothing$ and $I_J^M\ne0$, put $a=|J|$ and $t=p-a=\tfrac12\dim_\R C_J$. We define the contribution of $C_J\times\Sigma$ with respect to its geometric orientation by
\begin{equation}\label{eq:Theta-g}
\Theta_{J,H}^g=\begin{cases}
\mu_{t+1}^{-1}\,\beta_H(E_{h,J}\boxtimes K,s_J\otimes q)\cap u_{g,H}(C_J\times\Sigma),& a\ \text{even},\\
-\bigl(\mu_t^{-1}\beta_H(E_{h,J},s_J)\cap u_{g,H}(C_J)\bigr)\boxtimes\kappa,& a\ \text{odd}.
\end{cases}
\end{equation}
On an oriented point, $u_{g,H}$ is the point unit. We define $\Theta_{J,H}^s$ by the same formula with $u_{s,H}$ in place of $u_{g,H}$. If $C_J=\varnothing$ or $I_J^M=0$, we set $\Theta_{J,H}^g=\Theta_{J,H}^s=0$. Denote by $j_J:C_J\hookrightarrow M$ the inclusions and set
\[
B_H^g=\sum_J(j_J\times\id_\Sigma)_*\Theta_{J,H}^g,\quad B_H^s=\sum_J(j_J\times\id_\Sigma)_*\Theta_{J,H}^s.
\]
For odd $a$, the exterior product with $\kappa$ is taken on the support before pushforward. We use the same notation for representatives in the $K$-homology space and enclose them in brackets when referring to their homotopy classes.
\end{definition}

When a Rees parameter vanishes, the coefficients on the corresponding supports carry flat connections. We now compute the realization of such a coefficient on an open complement, allowing it to vary over a parameter space.

\begin{lemma}\label{lem:flat-coefficients}
Let $(T,S)$ be a finite $H$-simplicial pair such that $N=|T|\setminus|S|$ is a smooth oriented stably complex $H$-manifold of real dimension $2d$, with $d\geq0$ even. Let $(V,q)$ be an $H$-equivariant flat real bundle on $N$ with parallel nondegenerate symmetric form $q$, and $q_{\mathrm{cur}}$ the pairing induced by $q$ and integration. Then there is a homotopy
\begin{equation}\label{eq:flat-comparison}
\Phi_{H,N}([V[d],q_{\mathrm{cur}}])\simeq\mu_d^{-1}\,\beta_H(V,q)\cap u_{g,H}(N)
\end{equation}
in genuine equivariant Borel--Moore $K$-homology, where $\Phi_{H,N}$ is obtained from \eqref{eq:spatial-realization} by localization.

The homotopy is compatible with flat isometries, orthogonal sums, induction, restriction by trace, tensoring with scalar objects, and localization diagrams for proper inclusions of supports. For continuous families on the finite model over a compact finite polyhedron $Q_{\mathrm{par}}$, it restricts to the corresponding homotopy on each face and agrees on collars with that obtained from the same diagrams and compatible choices.
\end{lemma}

\begin{proof}
We use the quotient in \eqref{eq:finite-poincare-quotient} and the localization in \eqref{eq:finite-bm-localization}, with $A=C(Q_{\mathrm{par}},\R)$. A single bundle corresponds to $Q_{\mathrm{par}}=\mathrm{pt}$. We construct the homotopy on vertex stars and make compatible choices on their intersections.

After barycentric subdivision, $S$ is full, and the open stars of vertices outside $S$ cover $N$. We group these stars into $H$-orbits. Distinct vertices in the same orbit correspond to faces of the same dimension and hence cannot belong to a single flag. Their stars are therefore disjoint, and the union of the translates of $\operatorname{St}(v)$ is $H\times_{H_v}\operatorname{St}(v)$. Intersections of these unions decompose similarly into translates of the intersections indexed by flags, with their respective stabilizers.

By contracting each star to its vertex and using parallel transport, we trivialize $V$ equivariantly with respect to the stabilizer. For a constructible perfect complex $C$ and a proper inclusion $i$ of finite cell pairs, tensor--Hom adjunction and the projection formula imply that
\[
\mathbb D(C\otimes V)\simeq\mathbb DC\otimes V^\vee,\quad i_*(C\otimes i^*V)\simeq i_*C\otimes V.
\]
Under these isomorphisms, the pairing on the star is the tensor product of the scalar pairing with $q$. Compatibility along towers of stabilizers follows from \eqref{eq:trace-dual} and \eqref{eq:trace-projection}.

Choose a positive metric on the fiber over each vertex, average it over the stabilizer, and extend it by parallel transport. Along a string of transitions, write $T_{j:i}$ for the transport from fiber $i$ to fiber $j$ and $g_i$ for the metric on fiber $i$. On the last fiber, use the metric
\[
g(\lambda)=\sum_{i=0}^k\lambda_i(T_{k:i})_*g_i,\quad \lambda\in\Delta^k.
\]
On each face, the term with zero coefficient is omitted. When the last vertex is deleted, the metric for the shorter string is transported to the last fiber by the corresponding transport map. The positive and negative spectral projections of $g(\lambda)^{-1}q$ depend continuously on $\lambda$ and are compatible with these transports. By convex interpolation, we join this family to the prescribed smooth metric used in the definition of the signed class.

On connective covers, we use the description of topological Grothendieck--Witt theory by group completion of the groupoid of forms \cite[Corollary~3.6 and Remark~3.7]{LNS23}, together with its decomposition into positive and negative parts \cite[Remark~4.2, (4.2)]{LNS23}. Passing to cofibers, we recover the comparison of Lemma~\ref{lem:periodic-comparison}. The inverse periodic comparison after inverting two and composing with complexification sends a form to the difference of its two complexified parts. With the metrics $g(\lambda)$, we represent this difference on each string of isometries, compatibly with its faces.

On each star, we tensor the scalar Verdier diagram with the constant representation of the stabilizer, allowing the representation to vary with the parameters. We use the exterior product followed by restriction along the diagonal and apply Proposition~\ref{prop:equivariant-realization}, with the isometry \eqref{eq:trace-projection} at each incidence. Thus the coefficient of the scalar orientation on each string of isometries is $\beta_H(V,q)$. The homotopy is compatible with proper inclusions and localization throughout the diagram, including the stalk--costalk pairing. Taking into account the shift $[d]$ relative to the orientation in degree $2d$, we obtain the factor $\mu_d^{-1}$ and hence \eqref{eq:flat-comparison} on the star. For $d=0$, we use the full stabilizer representation at the point.

For two invariant open unions of cells, the square obtained by localization at their closed complements is homotopy Cartesian. Applying this successively to the finite cover, we glue the homotopies on the stars to a homotopy on $N$.

Over $A$ the terms at each stabilizer are perfect by the averaging argument following \eqref{eq:group-ring-form}. Finite fibers, cofibers and duals remain perfect. Under a restriction of parameters $A\to A'$, we have
\[
A'\otimes_A^{\mathbf L}\operatorname{RHom}_A(P,A)\simeq\operatorname{RHom}_{A'}(A'\otimes_A^{\mathbf L}P,A')
\]
for every perfect $P$. Derived extension of scalars also commutes with finite fibers and cofibers. Using convexity and averaging over $H$, we extend compatible positive metrics from the collars to the parameter polyhedron. By Proposition~\ref{prop:equivariant-realization}, we obtain a continuous family of realizations over $Q_{\mathrm{par}}$. The metric simplices and localization diagrams restrict to the prescribed ones on each face and collar.
\end{proof}

We now apply the flat comparison to the root cover $M$. To this end, we choose an equivariant triangulation in which each $C_J$ is a subcomplex.

\begin{lemma}\label{lem:equivariant-cells}
The manifold $M$ admits a finite $H$-equivariant triangulation with the following properties:
\begin{enumerate}
\item Each $C_J$ is a subcomplex. After barycentric subdivision, the action has no inversions, that is, any element preserving a simplex fixes it pointwise.
\item Each closed vertex star is contained in a normal coordinate chart and in a chosen member of the cover of Lemma~\ref{lem:chain-cover}. For stars with nonempty intersection, the distinct indices of the chosen members form a chain under inclusion.
\item For a face with stabilizer $L$ and a coface with stabilizer $J\subseteq L$, the incidence map associated with the generization $u$ is given by \eqref{eq:coset-incidence}, and its Verdier dual by \eqref{eq:trace-dual}.
\end{enumerate}
\end{lemma}

\begin{proof}
(1) By Lemma~\ref{lem:finite-root-cover}, inertia along an original divisor maps diagonally into $(\mu_{r_i})^n$, while inertia along an auxiliary divisor maps to a coordinate subgroup. Since all root orders are at least two, each labelled divisor determines a nontrivial cyclic subgroup $A_i\subseteq H$. In a root chart along $C_i$, the subgroup $A_i$ acts nontrivially on the $i$th normal line and trivially on the other coordinates. Thus $C_i$ coincides locally with $M^{A_i}$. Since $C_i$ is both open and closed in $M^{A_i}$, it is a union of connected components.

By Illman's theorem \cite[Theorem~7.1]{Ill83}, the compact manifold $M$ admits a finite $H$-equivariant triangulation. After barycentric subdivision, the action has no inversions. The fixed sets of subgroups and their connected components are then subcomplexes. In particular, each $C_i$, and hence each $C_J$, is a subcomplex.

(2) By compactness, we may subdivide further so that each closed vertex star is contained in a normal chart and in a member of the chain cover. It follows from Lemma~\ref{lem:chain-cover} that the distinct indices of these members form a chain on every nonempty intersection of stars.

(3) Choose orientations on representatives of the simplex orbits. The lifts of the coface are indexed by $L/J$. The sum of the translates of $u$, with the incidence sign, is precisely the map in \eqref{eq:coset-incidence}. Taking its adjoint with respect to the orthogonal sum pairing, we obtain the trace dual of Lemma~\ref{lem:trace-duality}. The subdivision equivalences commute with these maps on each labelled subcomplex.
\end{proof}

The comparison between the cellular and logarithmic pairings on a subdivided normal circle is established in Lemma~\ref{lem:polygon-model} in the appendix. We now consider the two Rees families on the intersections of the cover.

\begin{definition}\label{def:chains-comparison}
Consider a chain $\boldsymbol I=(I_1\subsetneq\cdots\subsetneq I_s)$ for which the corresponding intersection $O_{\boldsymbol I}$ of the cover of $M$ is nonempty. We evaluate the Rees families at the parameters $t_\nu(z,\boldsymbol\lambda)$ in \eqref{eq:simplex-path}, where $0\leq z\leq1$ and $\boldsymbol\lambda\in\Delta^{s-1}$.

Denote by $A_{H,\boldsymbol I}(z,\boldsymbol\lambda)$ the realization of the original Rees family on $O_{\boldsymbol I}\times\Sigma$, with the same surface factor and sign as in the definition of $A_H$. We define $B^g_{H,\boldsymbol I}(z,\boldsymbol\lambda)$ by the formula for $B_H^g$ in Definition~\ref{def:equivariant-classes}, using the smooth polarized coefficient bundles in the Rees diagram.
\end{definition}

At $z=0$ all $t_\nu$ are equal to one, so the two families restrict to $A_H$ and $B_H^g$, respectively. At $z=1$ at least one $t_\nu$ vanishes, and the contributions of the two families on each support have the same flat coefficient.

\begin{lemma}\label{lem:zero-face-comparison}
There is a homotopy over $\Delta^{s-1}$
\[
j_{H,\boldsymbol I}(\boldsymbol\lambda):A_{H,\boldsymbol I}(1,\boldsymbol\lambda)\simeq B^g_{H,\boldsymbol I}(1,\boldsymbol\lambda)
\]
which commutes with restriction to faces and with changes of chart. On each support, this homotopy compares the diagrams with their specialized Rees connections, the links in all partially punctured charts, the costalk pairing, and the degree factors in \eqref{eq:Theta-g}.
\end{lemma}

\begin{proof}
Set $z=1$ and work over $C(\Delta^{s-1},\R)$. By Lemma~\ref{lem:chain-cover}, every active label belongs to $I_1$ and hence to every $I_\nu$. It follows from Proposition~\ref{prop:multi-rees}(4) that both arrow matrices in each such direction are divisible by $\prod_\nu t_\nu$. This product vanishes on the entire simplex, including the locus where the maximum barycentric coordinate is attained more than once.

Thus, by Theorem~\ref{thm:global-paired-family}(1)--(3), each diagram splits into the vertex complexes on their supports, with the maps \eqref{eq:costalk-P} and \eqref{eq:euler-component}. After specialization, we use \eqref{eq:cap-rees-horizontal} to identify their flat connections with the chosen bases for the target Tate twists. In a punctured direction the holonomy is $\exp(N_{i,\boldsymbol t})$, which reduces to the original $\exp(N_i)$ at $\boldsymbol t=\mathbf 1$.

On the support indexed by $J$, put $a=|J|$ and $t=p-a$. The normal trace sign is already incorporated in $s_J$. The product with $K[1]$ has the common sign $-1$, while interchanging the shifts $[t]$ and $[1]$ contributes $(-1)^t$. Since $p$ is odd, the combined sign is
\[
-(-1)^t=\begin{cases}+1,&a\text{ even},\\-1,&a\text{ odd}.\end{cases}
\]
If $a$ is even, both $s_J$ and $q$ are alternating, so their tensor product is symmetric. Moreover, $C_J\times\Sigma$ has even half-dimension $t+1$. Applying \eqref{eq:flat-comparison} on the open part of this support in the chart, with the specialized connection, we obtain the factor $\mu_{t+1}^{-1}$. If $a$ is odd, $s_J$ is symmetric and $t$ is even. We apply \eqref{eq:flat-comparison} on the chart in $C_J$, with factor $\mu_t^{-1}$, and then take the exterior product with $\kappa$. This argument also applies when $t=0$. With the signs computed above, we obtain precisely the two terms of \eqref{eq:Theta-g}.

To compare the homotopies on overlapping charts, we use the derived Hom calculation in the proof of Theorem~\ref{thm:global-paired-family}. Each transition preserves the individual supports and acts on each of them by a parallel isometry. Since the negative Hom groups vanish, the mapping spaces of the supported objects are $0$-truncated, and their higher compatibilities are determined by the coefficient maps.

We now apply Lemma~\ref{lem:flat-coefficients} to these isometries, to the tensor product with a scalar object, to orthogonal sums, and to proper inclusions of supports. For even $a$, the coefficient remains symmetric throughout after tensoring with $K$. Localization and Verdier duality apply to the whole object on the support, including its attaching and dual maps and its Euler map \eqref{eq:euler-component}. Taking the sum of the resulting homotopies, we obtain $j_{H,\boldsymbol I}$ with the stated restrictions on faces and overlaps.
\end{proof}

\begin{proposition}\label{prop:generated-comparison}
There is a homotopy $G_H:A_H\simeq B_H^g$ between the representatives in Definition~\ref{def:equivariant-classes} with the following properties.
\begin{enumerate}
\item Whenever a parameter of the source Rees family vanishes, $G_H$ compares each vertex complex on its support with \eqref{eq:Theta-g}, including the costalk maps and the mixed Euler maps in \eqref{eq:euler-component}.
\item The homotopy commutes with restriction between intersections of the cover, deletion of filtrations whose parameter is one, specialization of parameters to zero, and all the finite group actions.
\end{enumerate}
\end{proposition}

\begin{proof}
We use the same cover for both families in Definition~\ref{def:chains-comparison}. The action of $H$ carries each meridian and its endomorphism to the corresponding pair, so the filtrations of Lemma~\ref{lem:intrinsic-source} are equivariant. Choose invariant metrics on the divisors, invariant connections and invariant heights, and refine the cover by the stars of Lemma~\ref{lem:equivariant-cells}.

For $A_H$, we use Lemma~\ref{lem:polygon-model} to compare the pairings and costalks of Propositions~\ref{prop:paired-cube} and~\ref{prop:costalk} with their cellular models, including the homotopies for the attaching maps. Using the incidences \eqref{eq:coset-incidence} and the resolution of Lemma~\ref{lem:cellular-resolution}, we obtain a finite cellular representative. For $B_H^g$, specializing all parameters to one recovers the smooth filtered bundles of Proposition~\ref{prop:hodge-cap} together with their isometries from the original coefficients. Their transported connection is $g\nabla g^{-1}$, including the derivative of the change of frame.

For fixed $\boldsymbol I$ and $\boldsymbol\lambda$, consider the paths $a_{H,\boldsymbol I}(z)=A_{H,\boldsymbol I}(z,\boldsymbol\lambda)$ and $b_{H,\boldsymbol I}(z)=B^g_{H,\boldsymbol I}(z,\boldsymbol\lambda)$. Their values at $z=1$ are joined by the homotopy of Lemma~\ref{lem:zero-face-comparison}. Concatenating the three paths, we obtain
\[
G_{H,\boldsymbol I}(\,\cdot\,,\boldsymbol\lambda)=a_{H,\boldsymbol I}*j_{H,\boldsymbol I}(\boldsymbol\lambda)*\overline b_{H,\boldsymbol I},
\]
where $a*b$ traverses $a$ first and $\overline b(z)=b(1-z)$. This path joins the restrictions of $A_H$ and $B_H^g$.

For $s\geq2$, denote by $\delta_\nu:\Delta^{s-2}\to\Delta^{s-1}$ the insertion of a zero in the $\nu$th barycentric coordinate. By \eqref{eq:simplex-path}, we have
\[
t_\nu(z,\delta_\nu\boldsymbol\lambda')=1,\quad t_\mu(z,\delta_\nu\boldsymbol\lambda')=\begin{cases}t_\mu(z,\boldsymbol\lambda'),&\mu<\nu,\\t_{\mu-1}(z,\boldsymbol\lambda'),&\mu>\nu,\end{cases}
\]
where the parameters on the right are taken on the shorter chain. Thus, after spatial restriction, all three paths omit the same filtration on this face. Successive deletions commute because they are induced by the inclusions of filtration steps.

For repeated indices, we use the two rules following \eqref{eq:simplex-path}. If a cover label occurs more than once, we first add the barycentric coordinates of the corresponding stars and then evaluate $t_\nu$. Addition commutes with deletion or repetition of a star. If a filtration occurs more than once, we multiply the corresponding Rees parameters on the generator $\boldsymbol t^{\boldsymbol a}v$. This rule commutes with restriction to the other faces.

On overlaps, we compare the intrinsic filtered diagram of Theorem~\ref{thm:global-paired-family} with the smooth coefficients using Lemma~\ref{lem:geometric-transitions}. The comparison map is \eqref{eq:geometric-full-map}, with the connections transported as in \eqref{eq:two-stage-cap-connection}. Using the common augmentation and the higher maps of Lemma~\ref{lem:paired-transfer}, we compare the pairings on the cones compatibly with composition. Passing to the Rees family, we obtain a comparison of the joint filtration steps on every parameter face. At a vanishing parameter, the naturality of $j_{H,\boldsymbol I}$ with respect to the resulting flat isometries follows from Lemma~\ref{lem:zero-face-comparison}.

As in Lemma~\ref{lem:flat-coefficients}, group the stars and their intersections into invariant unions of translates, choosing one member of the invariant cover for each orbit. By excision for the closed complements, we have a homotopy pullback for two opens and hence descent for the finite cover. Since the space of paths with two prescribed ends is a homotopy fiber, its formation commutes with this homotopy limit. The local paths $G_{H,\boldsymbol I}$ therefore glue to $G_H$. Restricting to the locus where a parameter vanishes proves (1), while (2) follows from the face identities and equivariance.
\end{proof}


\subsection{Geometric and signature orientations}
The classes $B_H^g$ and $B_H^s$ have the same coefficients on each support. To compare the two orientations, we begin with the ordinary Thom class and then compute the contribution of a complex normal line bundle on which a group element acts nontrivially.

\begin{definition}\label{def:orientation-coeff}
For a complex vector bundle $E$, put $b(E)=2^{-\operatorname{rk}_\C E}\lambda_1(E^*)$. The class $b(E)$ is multiplicative under direct sums and equals one for a trivial complex line bundle. Thus $b(TX)$ is well defined for any stably complex manifold $X$.

Let $X$ be a stably complex $A$-manifold of real dimension $2d$, where $A$ is a finite group. Write $\operatorname{PD}_K^{-1}$ for the inverse of cap product with $\beta^d[D_{\mathrm{Spin}^c,X}]$. We define $c_A(X)=\operatorname{PD}_K^{-1}u_{g,A}(X)$, so that
\[
u_{g,A}(X)=c_A(X)\cap\beta^d[D_{\mathrm{Spin}^c,X}].
\]
\end{definition}

With this notation, we have $\operatorname{PD}_K^{-1}u_{s,A}(X)=b(TX)$ by \eqref{eq:signature-unit}. In ordinary $K$-theory over a finite CW complex, $b(E)$ has rank one. Hence $b(E)-1$ is nilpotent, and $b(E)$ is a unit over $\Lambda=\Z[1/2]$. We may therefore divide by $b(E)$.

\begin{lemma}\label{lem:ordinary-orientation}
For the trivial group, there is a rational homotopy $\eta:u_g\simeq u_s$ induced by a single homotopy of oriented bordism genera. This homotopy is compatible with ordinary complex Thom classes and products, and is natural in finite diagrams of supports. For a complex vector bundle $\nu$ over a finite base, the geometric Thom class satisfies
\begin{equation}\label{eq:ordinary-thom}
u_g(\nu)=b(\nu)^{-1}u_{\KU}(\nu)\quad\text{over }\Lambda,
\end{equation}
where $u_{\KU}(\nu)$ is the complex Koszul Thom class in its Bott degree.
\end{lemma}

\begin{proof}
The constant Verdier Poincar\'e complex represents the geometric orientation in $L$-theory \cite[Proposition~1 and the construction that follows]{Lurie11c}. Under $\Phi_1$, its genus agrees rationally with the normalized signature genus in \eqref{eq:signature-unit}, whose characteristic series is $L_{1/2}(x)=(x/2)/\tanh(x/2)$ \cite[Theorem~8.5(2)--(4)]{LNS23}.

Choose $\eta$ to be a homotopy of these two genera. It is then compatible with products and passage to Thom classes. For a finite diagram of supports, we cap with the coefficients and use the same homotopy on every support, thereby obtaining the required compatibility on intersections and under restriction to the boundary.

To compute the Thom class, consider first a line bundle $\nu$ with first Chern class $x$. Let $u_H(\nu)$ be its ordinary cohomological Thom class. Then we have
\[
\ch b(\nu)=\frac{1+e^{-x}}2,\quad \ch u_{\KU}(\nu)=u_H(\nu)\operatorname{td}(\nu)^{-1},
\]
and hence
\[
\ch\bigl(b(\nu)^{-1}u_{\KU}(\nu)\bigr)=u_H(\nu)\frac{2(1-e^{-x})}{x(1+e^{-x})}=u_H(\nu)L_{1/2}(\nu)^{-1}.
\]
The last expression is the Thom class associated with the genus above. By multiplicativity and the splitting principle, we obtain \eqref{eq:ordinary-thom} over $\Q$ for every complex vector bundle. The inverse is consistent with the tangent convention, since $b(TN)b(\nu)=1$ if $TN\oplus\nu$ is stably trivial.

It remains to establish the equality over $\Lambda$. Consider the universal bundle on a finite complex Grassmannian. Both classes are defined over $\Lambda$, and the Thom $K$-group of this bundle is free over $\Lambda$ by the Schubert cell decomposition and the Thom isomorphism. Since the two classes agree rationally, they agree over $\Lambda$. Pulling back along a classifying map proves the assertion on any finite base.
\end{proof}

Suppose that $i:X_0\hookrightarrow X$ has complex normal bundle $\nu$ and that the stabilizers act trivially on its normal fibers. Then \eqref{eq:ordinary-thom} takes the form
\begin{equation}\label{eq:ordinary-normal-coefficient}
i^*c_A(X)=b(\nu)c_A(X_0).
\end{equation}
Indeed, since the stabilizer acts trivially on the normal disk, the Thom factor on each stabilizer representation is the ordinary one. Both \eqref{eq:ordinary-normal-coefficient} and the product formula hold over $\Lambda$.

Consider instead a normal line bundle $L_0\otimes\C_\chi$ along a fixed component, and put $x=c_1(L_0)$. For an element $h$ with $\chi(h)\ne1$, the contribution of this line bundle to the normalized signature formula is
\[
\frac{1+\chi(h)^{-1}e^{-x}}{2(1-\chi(h)^{-1}e^{-x})}.
\]
The factor $(1+\chi(h)^{-1}e^{-x})/2$ is the Chern character of $b(L_0\otimes\C_\chi)$ at $h$, while the denominator arises from self-intersection. For the $G$-signature formula, see \cite[\S6, (6.11)--(6.12)]{AS68}. The factor $1/2$ comes from \eqref{eq:signature-unit}. We need to compute the geometric coefficient over $\Lambda$ before character localization.

\begin{lemma}\label{lem:normal-line-coeff}
Let $F$ be a closed stably complex manifold on which a finite group $A$ acts trivially. Given a line bundle $L_0$ on $F$ and a character $\chi$ of $A$, put $L=L_0\otimes\C_\chi$. Denote by $s_F:F\to T(L)$ the zero section of the total space of $L$. Then
\[
s_F^*c_A(T(L))=b(TF)\,\frac{1+[L_0^*]\chi^{-1}}2\quad\text{in }\KU_A^0(F)[1/2].
\]
\end{lemma}

\begin{proof}
For a representation line, put $v_A(\chi)=c_A(\C_\chi)|_0$. We first prove that
\begin{equation}\label{eq:character-line}
v_A(\chi)=\frac{1+\chi^{-1}}2\quad\text{in }R_\C(A)[1/2].
\end{equation}
Suppose first that $A=\mu_m$ with $m\geq2$ and that $\chi$ is faithful. Using $\chi$ to express the group elements as roots of unity, consider the action on the Fermat curve
\[
X_m=\{[x:y:z]\in\mathbb P^2:x^m+y^m=z^m\},\quad \zeta\cdot[x:y:z]=[x:\zeta y:z].
\]
For $g\ne1$ the fixed points are $[a:0:1]$ with $a^m=1$. At each of these $m$ points the tangent line has character $\chi$, and the Koszul self-intersection factor is $1-\chi(g)^{-1}$. Localizing the Poincar\'e-dual coefficient \cite[Proposition~4.1]{Seg68}, we obtain
\[
\beta^{-1}(X_m\to\mathrm{pt})_*u_{g,A}(X_m)(g)=\frac{m\,v_A(\chi)(g)}{1-\chi(g)^{-1}},\quad g\ne1.
\]
We can also compute this index from the pairing on cohomology. Degrees zero and two form a hyperbolic pair. On the chart $z=1$, the holomorphic differentials $x^ay^b\,dx/y^{m-1}$, with $a,b\geq0$ and $a+b\leq m-3$, have character $\chi^{-(b+1)}$ under inverse pullback. For $b=j-1$ there are $m-1-j$ choices of $a$. By Lemma~\ref{lem:periodic-comparison}, the contribution of a complex line with a skew form in degree two is half the Bott generator, up to sign. Thus
\[
\beta^{-1}(X_m\to\mathrm{pt})_*u_{g,A}(X_m)=\frac{\varepsilon}{2}\sum_{j=1}^{m-2}(m-1-j)(\chi^{-j}-\chi^j),\quad\varepsilon\in\{1,-1\},
\]
where $\varepsilon$ is the sign comparing the chosen generator for a skew form on a complex line with $b_\C$. The real character blocks of $\R[\mu_m]$ have zero alternating Witt group. On each pair of conjugate complex characters, the coefficient maps and Morita equivalence carry the chosen generator to the same one. Hence $\varepsilon$ is independent of both the character and $m$.

For $q=\chi(g)^{-1}\ne1$, we evaluate the two index formulas at $g$. Using the finite sum
\[
\sum_{j=1}^{m-1}(m-2j)q^j=m\,\frac{1+q}{1-q},
\]
we obtain $v_A(\chi)(g)=\varepsilon(1+\chi(g)^{-1})/2$. At the identity, the value of $v_A(\chi)$ is one. If $\varepsilon=-1$, then for $m=3$ we would have
\[
v_A(\chi)=\frac{1}{6}+\frac{1}{6}\chi^2+\frac{2}{3}\chi,
\]
which does not belong to $R_\C(\mu_3)[1/2]$. Since the geometric coefficient is defined over $\Lambda$, we must have $\varepsilon=1$.

If $\chi$ is a character of a cyclic group with image $\mu_d$, $d>1$, we use the action on $X_d$ through $\chi$. The same computation applies outside $\ker\chi$. On $\ker\chi$ the action on the disk and on the constant complex is trivial, so the value of the ordinary coefficient is one. This also covers the trivial character. For an arbitrary finite group, we obtain \eqref{eq:character-line} by restricting to the cyclic subgroup generated by each element.

We next allow the line bundle to vary over $F$. To remove the ordinary tangent factor, put
\[
a_A(F,L)=b(TF)^{-1}s_F^*c_A(T(L)).
\]
For a smooth map $f:F'\to F$ between such bases, the graph embedding $T(f^*L)\hookrightarrow F'\times T(L)$ has stable complex normal bundle pulled back from $f^*TF$. Applying the product formula and \eqref{eq:ordinary-normal-coefficient} to this embedding, we obtain
\[
b(TF')f^*\bigl(s_F^*c_A(T(L))\bigr)=f^*b(TF)s_{F'}^*c_A(T(f^*L)).
\]
Since both tangent factors are units in ordinary $K$-theory, we may divide by them to obtain $a_A(F',f^*L)=f^*a_A(F,L)$.

It therefore suffices to compute $a_A$ for the dual of the tautological line bundle $\gamma=\mathcal O(-1)$ on $F=\mathbb P^N$, with character $\chi$. Write $t=[\gamma]-1$ and put
\[
d_N=a_A(F,\gamma^*\otimes\C_\chi)-(1+[\gamma]\chi^{-1})/2.
\]
The case $N=0$ is precisely \eqref{eq:character-line}. By induction, the restriction of $d_N$ to $\mathbb P^{N-1}$ is $d_{N-1}=0$. Since $\KU_A^0(F)[1/2]=R_\C(A)[1/2][t]/(t^{N+1})$, we have $d_N=\alpha t^N$ for some $\alpha\in R_\C(A)[1/2]$.

To compute $\alpha$, embed $F$ in $X=\mathbb P(\C^{N+1}\oplus\C_\chi)$ as the hyperplane on which the last coordinate vanishes. The group acts trivially on the first summand. We claim that the two normalized indices of $X$ agree. Indeed, the projective action is trivial on cohomology, and harmonic representatives can be taken with respect to an invariant Fubini--Study metric. Thus the pushforward of the constant complex with its pairing belongs to the trivial real block, and $A$ acts trivially on both harmonic eigenspaces of the signature operator. The two indices therefore reduce to their ordinary counterparts, which agree, with the same Bott degree, by Lemma~\ref{lem:ordinary-orientation}.

For $\chi(g)\ne1$, the fixed locus consists of $F$ and $\mathbb P(\C_\chi)$. At the isolated point the tangent representation is $\C_{\chi^{-1}}^{\oplus(N+1)}$. By \eqref{eq:character-line} and multiplicativity, the contributions of this point to the two indices coincide. Away from the point, projection onto the first summand allows us to express a line as a graph, so that $X\setminus\mathbb P(\C_\chi)=T(\gamma^*\otimes\C_\chi)$. Along $F$ the self-intersection factor is $1-[\gamma]\chi^{-1}$, which is invertible at $g$. Localizing the difference of the two indices for $\langle g\rangle$ and cancelling their common Bott power, we obtain
\[
0=\operatorname{Ind}_{F}\left(\frac{b(TF)\alpha(g)t^N}{1-[\gamma]\chi(g)^{-1}}\cap[D_{\mathrm{Spin}^c,F}]\right)
=\frac{(-1)^N\alpha(g)}{1-\chi(g)^{-1}}.
\]
Here we have applied localization to the Poincar\'e-dual coefficients \cite[Proposition~4.1]{Seg68}. For the last equality, note that $\ch(t^N)=(-c_1(\mathcal O(1)))^N$, so only the constant terms of $b(TF)$, $\td(TF)$ and the inverse self-intersection factor contribute to the integral.

If $\chi(g)=1$, then $\langle g\rangle$ acts trivially on the bundle and on the coefficients of the constant complex. The ordinary comparison implies that $d_N(g)=0$, and hence $\alpha(g)=0$ in this case as well. Thus the character of $\alpha$ vanishes identically. Since the character map on $R_\C(A)[1/2]$ is injective, we conclude that $d_N=0$ over $\Lambda$.

The required formula on $F$ follows by pullback along a smooth classifying map for $L_0^*$ to a finite projective space. Since $T(L)$ retracts equivariantly onto the zero section, the formula also determines the coefficient on $T(L)$.
\end{proof}

\begin{proposition}\label{prop:normal-orientation}
\begin{enumerate}
\item Let $F$ be a closed stably complex manifold on which a finite group $A$ acts trivially. For a direct sum $E=\bigoplus_{i=1}^r(L_{0,i}\otimes\C_{\chi_i})$ of equivariant complex line bundles, write $\pi:T(E)\to F$ for the projection from its total space. The coefficient of the geometric orientation is
\[
c_A(T(E))=\pi^*\left(b(TF)\prod_{i=1}^r\frac{1+[L_{0,i}^*]\chi_i^{-1}}2\right)=b(TT(E))\quad\text{in }\KU_A^0(T(E))[1/2].
\]
In particular,
\begin{equation}\label{eq:scalar-line}
\operatorname{PD}_{K}^{-1}u_{g,A}(T(E))=b(TT(E))=\operatorname{PD}_{K}^{-1}u_{s,A}(T(E))\quad\text{in }\KU_A^0(T(E))_\Q.
\end{equation}
Both formulas hold before character localization, including the case $r=0$.
\item Let $F$ be a connected component of $(C_J)^h$ and put $A=\langle h\rangle$. The normal bundle of $F$ in $C_J$ is the direct sum of the root line bundles indexed by $i\notin J$ on which $h$ acts nontrivially. With the induced stable complex structure on $F$, the two orientations agree on a tubular neighborhood of $F$. In particular,
\[
u_{g,A}(C_J)|_F=u_{s,A}(C_J)|_F
\]
in localized equivariant $K$-homology, where the restrictions are taken on the Poincar\'e-dual coefficients. The equality also holds after capping with any equivariant coefficient bundle on $C_J$, with its given action.
\end{enumerate}
\end{proposition}

\begin{proof}
(1) For $r=0$, the action is trivial on the base and the constant coefficients, and the formula follows from Lemma~\ref{lem:ordinary-orientation}. The case $r=1$ follows from Lemma~\ref{lem:normal-line-coeff}, since the total space retracts onto the zero section. For $r\geq2$, we take the exterior product of the $r$ line bundle formulas and pull back along the diagonal $F\to F^r$. The diagonal has stable normal bundle $(r-1)TF$ with trivial $A$-action. Omitting the pullbacks from $F$, we obtain from \eqref{eq:ordinary-normal-coefficient}
\[
b(TF)^{r-1}c_A(T(E))=b(TF)^r\prod_{i=1}^r\frac{1+[L_{0,i}^*]\chi_i^{-1}}2.
\]
We may cancel $b(TF)^{r-1}$ over $\Lambda$ without inverting any factor involving a nontrivial character. Since $TT(E)$ is stably $\pi^*(TF\oplus E)$, the resulting expression is $b(TT(E))$, which is also the coefficient of the signature symbol.

(2) Work first in a root chart. The element $h$ fixes the tangential coordinates and acts on each normal coordinate by its root character. A root section on which $h$ acts nontrivially vanishes along $F$, and its derivative determines the corresponding normal line bundle. The characters are constant on the connected component $F$. Since the root sections are global, their derivatives agree on overlaps. Passing to $C_J$ removes precisely the normal directions indexed by $J$.

Taking fixed subbundles in \eqref{eq:stable-tangents}, we obtain the asserted stable complex structure on $F$. Choose an invariant metric to obtain a tubular neighborhood with this normal bundle. We apply (1) on this neighborhood, including the case where there are no moving line bundles. Capping with the given equivariant bundle and localizing at $h$, we obtain the desired equality.
\end{proof}

\begin{proposition}\label{prop:orientation-comparison}
The classes of Definition~\ref{def:equivariant-classes} satisfy
\begin{equation}\label{eq:absolute-orientation-comparison}
[B_H^g]=[B_H^s]\quad\text{in }\KU_H^{\mathrm{BM}}(X_M)_\Q.
\end{equation}
\end{proposition}

\begin{proof}
Recall the character decomposition for a finite $H$-CW complex $T$:
\begin{equation}\label{eq:fixed-character-decomp}
\KU_H^*(T)\otimes\C\simeq\bigoplus_{[h]\subset H}\bigl(\KU^*(T^h)\otimes\C\bigr)^{C_H(h)},
\end{equation}
where $[h]$ runs over conjugacy classes and $C_H(h)$ denotes the centralizer of $h$. The component at $h$ is obtained by restricting a bundle to $T^h$ and multiplying each eigenbundle by its eigenvalue. On $H/L$ this is the character map for $R_\C(L)$. Using Bott periodicity and the exact sequences in \cite[\S\S2--3]{Seg68}, one extends the isomorphism to $T$ by induction on its cells. The summand at $1$ is ordinary $K$-cohomology with $H$-invariants. Since $X_M$ is compact and stably complex, we can reduce the proof to checking equality in each of these summands by equivariant Spin$^c$ Poincar\'e duality.

At $h=1$, we forget the group action and apply Lemma~\ref{lem:ordinary-orientation}. For $|J|$ even, we compare the orientations on $C_J\times\Sigma$, whereas for $|J|$ odd we compare them on $C_J$ before taking the exterior product with $\kappa$. In either case, after capping with the signed coefficient bundle and pushing forward, we obtain the same ordinary class for both orientations. Hence their components at $1$ agree.

Fix $h\ne1$. By Proposition~\ref{prop:normal-orientation}, the two orientations agree near every component of $(C_J)^h$, also after taking the product with $\Sigma$. Capping with the full equivariant coefficient bundle, we obtain the same $h$-component for $\Theta_{J,H}^g$ and $\Theta_{J,H}^s$. After restriction to $\langle h\rangle$, proper pushforward is $R_\C(\langle h\rangle)$-linear and therefore preserves the component at $h$. Consequently, $B_H^g$ and $B_H^s$ agree in this component as well.

It follows from \eqref{eq:fixed-character-decomp} that the two classes agree over $\C$, and hence over $\Q$.
\end{proof}


\subsection{Signatures on the cover and the quotient}

Write $\Ind_H$ for pushforward to a point in equivariant $K$-homology and $\Inv_H$ for the multiplicity of the trivial representation, extended additively to $R_\C(H)$. To recover the signature on $P=M/H$, we must compare the form on $P$ with the restriction of the form on the cover to the invariant subspace. For the analogous statement concerning the intersection complex of a finite algebraic quotient, see \cite[Lemma~5.6]{CMSS12}.

\begin{lemma}\label{lem:real-quotient-pairing}
Let $\pi_M:M\to P=M/H$ be the quotient map. There is an isomorphism
\[
(R\pi_{M*}\mathcal P_M)^H\simeq\IC'_P(f^*\mathbb V_\R)[p]
\]
under which the restriction of the pushforward pairing on the left corresponds to the pairing induced by $Q$ on the right.
\end{lemma}

\begin{proof}
Choose compatible triangulations for the connected root strata of $M$ and $P$. Since the finite proper map $\pi_M$ preserves stratum dimensions, proper base change and Verdier duality imply that $R\pi_{M*}$ is $t$-exact for the middle perversity. Over $\R$, the projector $|H|^{-1}\sum_{h\in H}h$ is self-adjoint, and taking invariants is exact and commutes with duality.

Put $U_0=P\setminus f^{-1}(B)$ and write $j_0:U_0\hookrightarrow P$, $j_M:U_M\hookrightarrow M$ for the open inclusions. By proper base change and composition of direct images, the functor $(R\pi_{M*}(-))^H$ commutes with extension by zero and with derived direct image along these inclusions. By exactness, it also preserves intermediate extensions, as in the proof of \cite[Lemma~5.6]{CMSS12}. Over $U_0$, the map $\pi_M$ is a free finite cover, and $\widetilde{\mathbb V}_\R$ is the pullback of $f^*\mathbb V_\R$. Consequently,
\[
(R\pi_{M*}\mathcal P_M)^H\simeq j_{0!*}(f^*\mathbb V_\R[p])=\IC'_P(f^*\mathbb V_\R)[p].
\]

On a free fiber, put $\delta(v)=|H|^{-1/2}(v,\ldots,v)$. This map takes values in the invariant subspace, and for the direct image form we have
\[
\left(\bigoplus_{h\in H}Q\right)(\delta(v),\delta(w))=|H|^{-1}\sum_{h\in H}Q(v,w)=Q(v,w).
\]
We extend $\delta$ by intermediate extension. The two morphisms to the Verdier dual agree on $U_0$. Since the target has no nonzero subobject supported on the boundary, they agree on $P$. 
\end{proof}

Denote by $\sigma_Q(P,f^*\mathbb V_\R)$ the signature of the middle pairing on $P$. Taking hypercohomology in Lemma~\ref{lem:real-quotient-pairing}, we obtain
\begin{equation}\label{eq:quotient-middle-signature}
\Inv_H\operatorname{Sig}_H(M,\widetilde{\mathbb V},Q)=\sigma_Q(P,f^*\mathbb V_\R).
\end{equation}

We now prove the main theorem of this section. In next section, we use the signature formula to compare the evaluations of the Hirzebruch and $L$-classes on transverse framed fibers. 
Recall that $\mathbb V$ is an admissible polarized rational variation of \emph{odd} weight $w$, whose pullback to $Y$ has unipotent monodromy, and that the inertia groups along the auxiliary divisors act trivially on the coefficients. All root orders are at least two. The manifold $M=P\times_ZY$ is obtained from the transverse framed embedding $e=(f,g):P\to Z^{\mathrm{an}}\times S^{2b}$, where $\dim_\R P=2p$ with $p\geq3$ odd.

\begin{theorem}\label{thm:signature-formula}
For the root cover and transverse map considered in this section, the equivariant middle signature defined in \eqref{def:middle-signature} satisfies
\begin{equation}\label{eq:equivariant-signature}
\operatorname{Sig}_H(M,\widetilde{\mathbb V},Q)=\sum_{J\subseteq[m]}(-1)^{|J|}\Ind_H\left(J_J^M\lambda_1(T^*C_J)\cap[D_{\mathrm{Spin}^c,C_J}]\right)\quad\text{in }R_\C(H)\otimes\Q.
\end{equation}
The signature on $P$ is obtained by taking $H$-invariants:
\begin{equation}\label{eq:invariant-signature}
\sigma_Q(P,f^*\mathbb V_\R)=\Inv_H\sum_{J\subseteq[m]}(-1)^{|J|}\Ind_H\left(J_J^M\lambda_1(T^*C_J)\cap[D_{\mathrm{Spin}^c,C_J}]\right).
\end{equation}
Here $J_J^M$ denotes the alternating class of the graded residue image, with its full action by the root group. Both sums include the term corresponding to $C_\varnothing=M$.
\end{theorem}

\begin{proof}
By Propositions~\ref{prop:generated-comparison} and~\ref{prop:orientation-comparison}, we have $[A_H]=[B_H^g]=[B_H^s]$. We compute the images of the first and last classes under $\pi:M\times\Sigma\to\mathrm{pt}$. Both have the same surface factor $-s$ of \eqref{eq:surface-scalar}.

The pushforward of $A_H$ is represented by the perfect complex of hypercohomology over $\R[H]$, with its Poincar\'e pairing. Complementary degrees outside the middle form hyperbolic pairs with $H$-invariant Lagrangians and hence contribute zero by \eqref{eq:periodic-L-K}. In the middle degree of the product, the K\"unneth summands for which one factor is outside its middle degree also occur in hyperbolic pairs. The only remaining summand is
\[
H^p(M;\IC'_M(\widetilde{\mathbb V}_\R))\otimes H^1(\Sigma;K)
\]
with the tensor product of the middle forms. Each form is symmetric, since the coefficient pairing is alternating and the middle degree is odd. The action on the surface factor is trivial. Taking into account the minus sign in the pairing of $A_H$, we obtain
\begin{equation}\label{eq:source-index}
\pi_*A_H=-s\,\operatorname{Sig}_H(M,\widetilde{\mathbb V},Q)\quad\text{in }R_\C(H)\otimes\Q.
\end{equation}

For a nonempty $C_J$ with $I_J^M\ne0$, put $a=|J|$ and $t=p-a$. We claim that the contribution of this support to the pushforward of $B_H^s$ is
\begin{equation}\label{eq:support-index}
\pi_*(j_J\times\id_\Sigma)_*\Theta_{J,H}^s=-s\,\Ind_H\left(\beta_H(E_{h,J},s_J)\lambda_1(T^*C_J)\cap[D_{\mathrm{Spin}^c,C_J}]\right).
\end{equation}
Suppose first that $a$ is even. Both $s_J$ and $q$ are alternating, and $t$ is odd. Choose compatible complex structures. In the tensor product, the positive part of the symmetric form corresponds to opposite eigenvalue signs, and the negative part to equal signs. Thus
\[
\beta_H(E_{h,J}\boxtimes K,s_J\otimes q)=-\beta_H(E_{h,J},s_J)\boxtimes\beta(K,q).
\]
In the first line of \eqref{eq:Theta-g}, multiplication by $\mu_{t+1}^{-1}=2^{t+1}\beta^{-(t+1)}$ cancels the normalization of $u_{s,H}(C_J\times\Sigma)$. The signature symbol is multiplicative, and by \eqref{eq:surface-scalar} we have
\[
\int_\Sigma\beta(K,q)\lambda_1(T^*\Sigma)\cap[D_{\mathrm{Spin}^c,\Sigma}]=s.
\]
Taking into account the minus sign in the tensor product formula, we obtain \eqref{eq:support-index}.

If $a$ is odd, then $s_J$ is symmetric and $t$ is even. The minus sign now occurs in the second line of \eqref{eq:Theta-g}. The factor $\mu_t^{-1}$ cancels the normalization of $u_{s,H}(C_J)$, and the index of $\kappa$ is $s$. We thus obtain \eqref{eq:support-index} in this case as well. For $t=0$, the orientation is the point class and $\mu_0=1$, so its index is the full signed representation on the coefficient. Empty supports and zero residue images contribute zero.

Summing over $J$ and comparing with \eqref{eq:source-index}, we obtain
\[
-s\operatorname{Sig}_H(M,\widetilde{\mathbb V},Q)=-s\sum_{J\subseteq[m]}\Ind_H\left(\beta_H(E_{h,J},s_J)\lambda_1(T^*C_J)\cap[D_{\mathrm{Spin}^c,C_J}]\right)
\]
in $R_\C(H)\otimes\Q$. Since $s\ne0$, we may divide by $-s$. Substituting the equivariant identity $\beta_H(E_{h,J},s_J)=(-1)^{|J|}J_J^M$ from \eqref{eq:beta-J}, we obtain \eqref{eq:equivariant-signature}.

Finally, applying $\Inv_H$ and using \eqref{eq:quotient-middle-signature}, we obtain \eqref{eq:invariant-signature}. This completes the proof. 
\end{proof}


\section{Proof of the main theorem}\label{sec:completion}

In this section, let $Z$ be a smooth projective complex variety of dimension $n$, let $D=\sum_{i=1}^mD_i$ be a reduced SNC divisor, and let $\mathbb V$ be an admissible polarized rational variation of integer weight $w$ on $U=Z\setminus D$, with quasi-unipotent meridians. Write $j:U\hookrightarrow Z$ for the inclusion, $\mathbb V^H$ for the Hodge complex of the variation, $\mathbb V_\R$ for its underlying real local system, and $\mathbb D$ for Verdier duality. Put $M=j_{!*}(\mathbb V^H[n])$, $M'=M[-n]$, and $Q=\epsilon_wS_{\mathbb V}$, where $S_{\mathbb V}$ is the polarization with the Weil operator in the second input and $\epsilon_w=(-1)^{w(w+1)/2}$.

\begin{definition}\label{def:comparison-difference}
For $m\in K_0(\MHM(Z))$, put
\[
\Delta_Z(m)=\MHT_{1,*}(m)-L_*\Pol(m)\in H_{2*}(Z;\Q),
\]
where $\MHT_{1,*}$ denotes the normalized Hirzebruch transformation at $y=1$ (Definition~\ref{def:hodge-classes}) and $L_*\Pol$ denotes the $L$-class of the signed polarization realization (Definition~\ref{def:signed-realization}).
\end{definition}

We first show that $\Delta_Z([M'])=0$ when $w$ is odd.


\subsection{Gysin maps and signatures on fibers}

Choose root orders at least two for which the pulled-back boundary monodromies are unipotent, and take the enlarged SNC divisor and the finite root presentation $(Y,H,F_Y)$ of Lemma~\ref{lem:finite-root-cover}. Here $H$ is the finite group acting on the smooth projective variety $Y$, and $F_Y:Y\to Z$ is the finite map. Denote by $K_H^0$ and $G_0^H$ the equivariant Grothendieck groups of algebraic vector bundles and coherent sheaves, respectively, and by $G_0$ the ordinary Grothendieck group of coherent sheaves. For a vector bundle $E$, write $\lambda_1(E)=\sum_j[\Lambda^jE]$. Denote the intersections of the reduced root divisors on $Y$ by $E_J^Y$ and their inclusions by $a_J:E_J^Y\hookrightarrow Y$. Let $J_J^Y\in K_H^0(E_J^Y)$ be the class of the full filtered image of the product of residues, including its root action. Put
\begin{equation}\label{eq:A-upstairs}
A_Y=\sum_J(-1)^{|J|}(a_J)_*\bigl(J_J^Y\lambda_1\Omega_{E_J^Y}^1\bigr)\in G_0^H(Y),\quad A_0=(F_{Y*}A_Y)^H\in G_0(Z).
\end{equation}
Combining the Hodge calculation in Section~\ref{sec:hodge} with Lemma~\ref{lem:auxiliary}, we obtain
\begin{equation}\label{eq:MHC-A0}
A_0=\MHC_1([M']),\quad\MHT_{1,*}([M'])=\mathcal S_2\td_*(A_0),
\end{equation}
where $\mathcal S_2$ acts by $2^{-q}$ on $H_{2q}(Z;\Q)$. The finite pushforward and the projection to invariants in \eqref{eq:A-upstairs} are taken before applying the Chern character and the normalization.

For a smooth variety $T$ with an action of a finite group $H$, topologization of equivariant coherent sheaves defines a map $\alpha_T^H:G_0^H(T)\to\KU_{H,0}^{\mathrm{BM}}(T^{\mathrm{an}})$, which on vector bundles is given by $\alpha_T^H([E])=\For(E)\cap[D_{\mathrm{Spin}^c,T}]$. This map is natural with respect to proper maps and restriction to invariant open subsets \cite[Lemma~2.9 and Theorem~2.10]{HLP20}. Smooth projective varieties with a finite group action are linearizable. Indeed, for an ample line bundle $L$, the tensor product of its finitely many $H$-translates is again ample and admits a canonical $H$-linearization. We use this construction only for such varieties and the smooth intersections of their supports.

In this subsection, we use periodic degree-zero notation for even $K$-homology and complex Thom maps, with Bott generator $\beta\in\KU_2(\mathrm{pt})$. For a complex normal bundle of rank $c$, write $e^!=\beta^c e^!_{\mathrm{gr}}$, where $e^!_{\mathrm{gr}}$ has degree $-2c$. We equip the sphere $S^{2b}$ with its bounding stable complex structure and trivial $H$-action, and put $[S]_K=\beta^{-b}[S^{2b}]_{\KU}\in\KU_0(S^{2b})$, where $[S^{2b}]_{\KU}\in\KU_{2b}(S^{2b})$ denotes its oriented fundamental class. The homological Chern character satisfies $\ch_*([S]_K)=[S]\in H_{2b}(S^{2b};\Q)$. We take the exterior product with $[S]_K$ in topological $K$-homology after applying $\alpha_T^H$.

\begin{lemma}\label{lem:gysin-square}
Let $e=(f,g):P\to Z^{\mathrm{an}}\times S^{2b}$ be a closed framed test transverse to every intersection of the enlarged divisor, with $\dim_\R P=2p$ and complex normal rank $c=n+b-p$. Put $M=P\times_ZY$ and $C_J=M\times_YE_J^Y$, with maps $F_P:M\to P$ and $e_J:C_J\to E_J^Y\times S^{2b}$. Then:
\begin{enumerate}
\item The manifolds $M$ and $C_J$ are smooth. The normal bundle of the fiber-product embedding is the pullback of the normal bundle of $e$, with its induced complex framing and no excess bundle.
\item For $a\in G_0^H(Y)$, topologization under proper pushforward is compatible with the Gysin map for the complex normal bundle in the following sense:
\begin{equation}\label{eq:equiv-gysin}
e^!\bigl(\alpha_Z^H(F_{Y*}a)\boxtimes[S]_K\bigr)=(F_P)_*(e')^!\bigl(\alpha_Y^H(a)\boxtimes[S]_K\bigr).
\end{equation}
Here $e':M\to Y\times S^{2b}$ is the fiber-product embedding, and the equality holds in $\KU_{H,0}(P)$ under the periodic convention above. The same equality holds for $a$ supported on $E_J^Y$.
\item On each support, we have
\begin{equation}\label{eq:lambda-normal-factor}
f_J^*\lambda_1(T^*E_J^Y)=2^{n-p}\lambda_1(T^*C_J)\quad\text{in }\KU_H^0(C_J)_\Q.
\end{equation}
\end{enumerate}
\end{lemma}

\begin{proof}
(1) The fiber-product embeddings fit into the Cartesian square
\[
\begin{tikzcd}[column sep=large,row sep=large]
M \arrow[r,"e'"] \arrow[d,"F_P"'] & Y^{\mathrm{an}}\times S^{2b} \arrow[d,"F_Y\times\id"] \\
P \arrow[r,"e"'] & Z^{\mathrm{an}}\times S^{2b}.
\end{tikzcd}
\]
At $y\in Y$ over $z\in Z$, denote by $T$ the set of boundary labels through $z$ and by $T_{\mathrm{ram}}$ those with nontrivial root order. In root coordinates $z_i=t_i^{r_i}$, the image of $dF_Y$ contains the tangent space of the stratum $B_T$, while the image of $dF_Y|_{E_J^Y}$ contains the tangent space of $B_{J\cup T_{\mathrm{ram}}}$, which in turn contains $T_zB_T$ when $J\subseteq T$. The derivative on the sphere factor is the identity. Since $e$ is transverse to $B_T\times S^{2b}$, all these fiber products are transverse.

Writing $\nu_e$ and $\nu_{e'}$ for the normal bundles of $e$ and $e'$, respectively, we have
\[
\nu_{e'}\simeq F_P^*\nu_e,
\]
with the induced complex framing. In particular, the square has no excess normal bundle.

(2) The composition of the normally nonsingular correspondence representing the Gysin pullback with a complex framing and the proper correspondence for $F_Y$ is represented by this transverse fiber product. The Koszul Thom complex uses the pulled-back complex normal bundle, and the excess bundle vanishes by transversality. We first topologize $a$, using compatibility with the proper pushforward $F_Y$ \cite[Lemma~2.9]{HLP20}, and then take the exterior product with $[S]_K$. Applying the composition and exterior-product rules in equivariant bivariant $K$-theory \cite[Definition~2.28, Theorems~2.31, 2.37, 4.2]{EM10}, we obtain \eqref{eq:equiv-gysin}. Since the two Thom maps have the same complex rank $c$, their degree-zero Bott factors agree. For classes on $E_J^Y$, we use the same square after the support inclusion.

(3) By the stable tangent relation \eqref{eq:stable-tangents}, we have $TC_J\oplus\underline{\C}^{c}=f_J^*TE_J^Y\oplus\underline{\C}^{b}$. Applying $\lambda_1$ to the dual of this relation and using the fact that $\lambda_1$ of a trivial complex line bundle is $2$, we obtain $2^c\lambda_1(T^*C_J)=2^b f_J^*\lambda_1(T^*E_J^Y)$. Since $b-c=p-n$, we obtain \eqref{eq:lambda-normal-factor}. The computation remains valid for zero-dimensional $C_J$ and all original root characters, since the stabilizing planes have trivial action.
\end{proof}

\begin{proposition}\label{prop:hodge-signature-test}
Suppose that $w$ is odd. Let $e=(f,g):P\to Z^{\mathrm{an}}\times S^{2b}$ be as in Lemma~\ref{lem:gysin-square}, with $p=\frac12\dim_\R P\geq3$ odd, and write $\varepsilon:P\to\mathrm{pt}$ for the map to a point. Then
\begin{equation}\label{eq:test-identity}
\varepsilon_*e^!\bigl(\MHT_{1,*}([M'])\boxtimes[S]\bigr)=\sigma_Q(P,f^*\mathbb V_\R),\quad Q=\epsilon_wS_{\mathbb V}.
\end{equation}
\end{proposition}

\begin{proof}
Apply Lemma~\ref{lem:gysin-square} to each term of $A_Y$ in \eqref{eq:A-upstairs}, and take the projector onto the trivial isotypic component after the entire proper pushforward. On a target with trivial $H$-action, this projector commutes with the topologization map and with the Koszul complex associated with the complex framing. We thus obtain
\[
\Ind_P e^!\bigl(\alpha_Z(A_0)\boxtimes[S]_K\bigr)=\Inv_H\sum_J(-1)^{|J|}\Ind_H\left(f_J^*\For J_J^Y\,f_J^*\lambda_1(T^*E_J^Y)\cap[D_{\mathrm{Spin}^c,C_J}]\right).
\]
Using \eqref{eq:lambda-normal-factor}, we factor out $2^{n-p}$ from the sum. Since $w$ is odd, we may apply \eqref{eq:invariant-signature} to conclude that the remaining sum equals $\sigma_Q(P,f^*\mathbb V_\R)$. Hence the index on the left is $2^{n-p}\sigma_Q(P,f^*\mathbb V_\R)$.

Under the ordinary Chern character, $\alpha_Z(A_0)$ maps to $\td_*(A_0)$. Since the complex normal bundle is framed, the Todd correction in the Gysin formula is one, and the bounding sphere contributes its fundamental class. A component of $\td_*(A_0)$ in degree $2q$ contributes to the point index precisely when $q=n-p$. Thus the normalization $\mathcal S_2$ introduces a factor of $2^{-(n-p)}$, which cancels the factor $2^{n-p}$ above. In view of \eqref{eq:MHC-A0}, we obtain \eqref{eq:test-identity}. 
\end{proof}

We next compute the components of the $L$-class transformation from these signatures. For this, we need to determine the pairing on the restricted intersection complex, taking its shifts into account.

\begin{lemma}\label{lem:odd-pairing}
Suppose that $w$ is odd. Let $I_Z=\IC'_Z(\mathbb V_\R)$ be the unshifted middle-perversity intersection complex and put $P_Z=I_Z[n]$. Denote by $q_Z:P_Z\otimes P_Z\to\R_Z[2n]$ the pairing associated with $Q=\epsilon_wS_{\mathbb V}$ and integration on the smooth strata. If $S_M$ is the polarization of the perverse Hodge module $M=j_{!*}(\mathbb V^H[n])$, then
\begin{equation}\label{eq:odd-sign}
(-1)^n\epsilon_{n+w}S_M=q_Z
\end{equation}
as pairings on the full derived intersection complex, with the second-Weil-input convention. Consequently, $\Pol([M'])$ is represented by $(P_Z,q_Z)$.
\end{lemma}

\begin{proof}
On a simply connected ball where the coefficients are trivialized, the polarization of the perverse extension differs from that of the smooth variation by the sign $(-1)^{n(n-1)/2}$ \cite[Theorem~1.3]{FPS25}. The shift $[-n]$ contributes $(-1)^n$ to the Grothendieck class, while the tensor-shift map for $K[n]^d=K^{d+n}$ has sign $(-1)^{n(d-n)}$ on the first input of original degree $d$. In original degree zero, the ratio of the signed perverse form to $Q$ has exponent
\[
n+\frac{(n+w)(n+w+1)}2+\frac{n(n-1)}2-\frac{w(w+1)}2\equiv nw\equiv n\pmod2,
\]
which agrees with the exponent of the tensor-shift sign. Hence the two forms agree on the open. By tensor--Hom adjunction, we regard the two pairings as morphisms $P_Z\to\mathbb D_ZP_Z$. Their difference vanishes on the open, so its image in the perverse heart is supported on the boundary. Since the intermediate extension has no nonzero subobject supported on the boundary, the two morphisms agree on the full complex. This proves \eqref{eq:odd-sign} and the assertion about $\Pol([M'])$.
\end{proof}

\begin{lemma}\label{lem:parity}
For a pure Hodge module of weight $W$, the components of degree $2q$ of both $\MHT_{1,*}$ and $L_*\Pol$ vanish unless $W\equiv q\pmod2$. In particular, for $M'$ as above, these components can be nonzero only when $p=n-q\equiv w\pmod2$.
\end{lemma}

\begin{proof}
By duality, we have $\mathbb DM\simeq M(W)$. Under graded de Rham duality, $\MHT_{1,2q}$ acquires the sign $(-1)^q$, whereas the Tate twist $(W)$ contributes $(-1)^W$ at $y=1$ \cite[Theorem~5.18 and Corollary~5.19]{Sch11}. Hence $\MHT_{1,2q}(M)=0$ whenever these two signs differ.

For the real pairing, consider a test on a framed fiber defining the corresponding component of the $L$-class. Stabilize by a sphere of real dimension $2b$, and suppose that the test map has target dimension $2r=2(q+b)$. The stabilized form has symmetry $(-1)^{W+b}$, which becomes $(-1)^{W+b+r}=(-1)^{W+q}$ after the shift by $r$ under normal restriction. Since an alternating middle form has zero signature, the corresponding components vanish on all such framed tests. These tests detect rational homology by the stable rational cohomotopy argument recalled below. Since $W=n+w$, the condition $W\equiv q\pmod2$ is equivalent to $n-q\equiv w\pmod2$.
\end{proof}

\begin{lemma}\label{lem:rational-sphere-test}
Let $Z$ be a compact smooth real $2n$-manifold and $v\in H^{2q}(Z;\Q)$. Choose integers $b,r,h$ with $r=q+b>n$, $h=n+b$, and $4r-1>2h$. Then there exist a nonzero integer $m_v$ and a smooth map $F:Z\times S^{2b}\to S^{2r}$ such that
\[
F^*u_r=m_v(v\boxtimes u_b).
\]
Moreover, for any prescribed finite Whitney stratification of $Z$, we may choose $F$ so that its restrictions to the products of the strata with $S^{2b}$ have a common regular value.
\end{lemma}

\begin{proof}
Put $T=Z\times S^{2b}$, a finite CW complex of dimension $2h$. By the inequality $2h<4r-1$, we are in the stable range, where $[T,S^{2r}]$ has an abelian group structure and is naturally isomorphic to stable cohomotopy in degree $2r$. After tensoring with $\Q$, the Hurewicz map is an isomorphism
\[
[T,S^{2r}]\otimes\Q\xrightarrow{\ \sim\ }H^{2r}(T;\Q),\quad [F]\longmapsto F^*u_r.
\]
This follows from the stable range and the fact that the positive stable homotopy groups of spheres are torsion. The same rational cohomotopy argument is used in the definition of homology $L$-classes; see \cite[\S3.3]{AMS25}.

Since $r>n$, we have by the K\"unneth decomposition $H^{2r}(T;\Q)=H^{2q}(Z;\Q)\boxtimes u_b$. Consider the rational cohomotopy class corresponding to $v\boxtimes u_b$. Clearing its denominator in the abelian cohomotopy group, we obtain a map $F:T\to S^{2r}$ and a nonzero integer $m_v$ satisfying the required identity. By smooth approximation, we may take $F$ to be smooth without changing its homotopy class. Applying Sard's theorem to the finitely many restrictions of $F$ to the strata of $Z\times S^{2b}$, we obtain a common regular value. After composing $F$ with an orientation-preserving diffeomorphism of the target, we may take this value to be any prescribed point. The pullback identity is unchanged.
\end{proof}

\begin{lemma}\label{lem:transverse-IC}
Let $Z$ be a smooth complex manifold of dimension $n$ with an SNC divisor $D$, and let $b,r$ be nonnegative integers. Let $F:Z^{\mathrm{an}}\times S^{2b}\to S^{2r}$ be a smooth map whose restrictions to all labelled strata $D_J\times S^{2b}$ have a common regular value $z_0$. Put $P=F^{-1}(z_0)$, $p=n+b-r$, and write $f:P\to Z$ for the restriction of the first projection. Then $P$ and all $f^{-1}(D_J)$ are smooth of the expected dimensions. If $\mathbb V$ is a local system on $Z\setminus D$, put $I_Z=\IC'_Z(\mathbb V_\R)$ and $A=I_Z[n]\boxtimes\R_{S^{2b}}[b]$. For the inclusion $e:P\hookrightarrow Z^{\mathrm{an}}\times S^{2b}$, we have a natural isomorphism
\[
e^*A[-r]\simeq\IC'_P(f^*\mathbb V_\R)[p].
\]
If $b$ is even, $p$ is odd, and the coefficient is equipped with the alternating form $Q$ used above, then the restricted tensor pairing $S_e$ of \cite[Remark~3.24]{AMS25} corresponds under this isomorphism to the pairing induced by $Q$ on the slice. The construction is compatible with further transverse normal intersections and finite covering pullbacks.
\end{lemma}

\begin{proof}
At a point of $P\cap(D_J\times S^{2b})$, choose complex normal defining functions $z_j$ for the divisor components passing through that point. By transversality, the map consisting of $F$ and the real and imaginary parts of these $z_j$ is a submersion. In particular, the differentials of the $z_j$ remain independent on the tangent space of $P$. Hence the inverse images of the divisor intersections are smooth and have the expected real codimensions.

Near the chosen point, lift the coordinate vector fields on a ball about $z_0$ to vector fields in $Z\times S^{2b}$ tangent to every local divisor stratum. Such lifts exist because the combined map of $F$ and the divisor defining functions is submersive. Using a partition of unity within the affine space of such lifts, we obtain compatible vector fields on a smaller neighborhood of the compact inverse image $P$. By integrating these vector fields, we obtain a product decomposition of pairs between a neighborhood of $P$ and $P\times B^{2r}$, preserving all labelled normal divisors and their positive meridians. The normal bundle of the embedding $P\hookrightarrow Z\times S^{2b}$ is framed by the target orientation, so the product decomposition fixes the normal orientation without an additional choice.

Under this product decomposition, the pulled-back local system on the open stratum is constant along the contractible factor $B^{2r}$, with its original flat transport. The normal links, their codimensions, and the coefficient attaching maps are preserved. Since link direct images and middle truncations in the construction of the intersection complex commute with this contractible smooth factor, we see by induction over the strata that the entire intersection complex is preserved under the product decomposition. Using $n+b=p+r$, we obtain the normalized restriction $e^*A[-r]\simeq\IC'_P(f^*\mathbb V_\R)[p]$.

To compare the pairings, suppose that $b$ is even and $p$ is odd, and put $h=n+b=p+r$. Write $S_A$ for the tensor pairing on $A$ and $A_P=e^*A[-r]$. The restricted tensor pairing $S_e:A_P\otimes A_P\to\R_P[2p]$ is obtained by shifting the following composite by $[-2r]$:
\[
(A_P\otimes A_P)[2r]\simeq\R_P[r]\otimes\R_P[r]\otimes A_P\otimes A_P\to e^*A\otimes e^*A\to\R_P[2h].
\]
The middle arrow moves the second factor $\R_P[r]$ past the first copy of $A_P$, and the last arrow is $e^*S_A$. Thus, on a first input of original unshifted degree $d$, the restriction contributes the exponent $r(d-p)$. This is the pairing convention in \cite[Remark~3.24 and Example~3.25]{AMS25}.

The even sphere shift introduces no extra sign. The ambient tensor shift contributes the exponent $h(d-h)$, while the tensor shift defining the pairing on the slice contributes $p(d-p)$. The difference of the sign exponents for the restricted pairing and the pairing on the slice is therefore
\[
h(d-h)+r(d-p)-p(d-p)\equiv hr\pmod2.
\]
Since $p$ is odd, $hr=r(p+r)$ is even. Hence the two pairings agree on the open part of $P$. Viewed as a morphism from the intermediate extension to its Verdier dual, their difference has perverse image supported on the boundary and must therefore vanish. Thus the pairings agree on the entire intersection complex. Both the framed real normal bundle and the normal bundle of each complex divisor have even real rank, so interchanging their orientations introduces no sign. Changes of product charts preserve the original identification on the open stratum and induce the same map of intermediate extensions. This also proves the stated naturality.

For the evaluation on the framed fiber, write $\alpha_A$ for the self-duality associated with $S_A$ and $\alpha_F$ for the self-duality on $A_P$ induced from $e^!\alpha_A[r]$ as in \cite[(31)--(32)]{AMS25}. Using the sign-free pairing--Hom adjunction, we obtain
\begin{equation}\label{eq:framed-pairing-sign}
\alpha_{S_e}=(-1)^r\alpha_F.
\end{equation}
Indeed, the Hom-shift isomorphism in the definition of $\alpha_F$ uses the first input degree $d-h$, whereas the tensor restriction above uses $d-p$. The corresponding exponents differ by $r(h-p)=r^2\equiv r\pmod2$. The signature defining the $L$-class is the signature of $S_e$ on $H^0(P;A_P)$, or equivalently, $(-1)^r$ times the signature induced there by $\alpha_F$ \cite[Section~3.3, Remark~3.24 and Theorem~3.26]{AMS25}. Thus the pairing on the slice has the normalization required for this evaluation.
\end{proof}

\begin{lemma}\label{lem:framed-detection}
Let $v\in H^{2q}(Z;\Q)$ and choose a sufficiently large even integer $b>0$. Put $r=q+b$ and $h=n+b$, with $r>n$ and $4r-1>2h$. Then there exist a nonzero integer $m_v$ and a smooth map $F:Z^{\mathrm{an}}\times S^{2b}\to S^{2r}$ whose restrictions to all labelled boundary strata have a common regular value $z_0$, such that
\begin{equation}\label{eq:sphere-pullback}
F^*u_r=m_v(v\boxtimes u_b),
\end{equation}
where $u_b$ and $u_r$ denote the positive top cohomology generators. The fiber $P=F^{-1}(z_0)$ has real dimension $2p$, with $p=n-q$, and a complex normal framing. Put $A=P_Z\boxtimes\R_{S^{2b}}[b]$ and $A_P=e^*A[-r]$, where $e:P\hookrightarrow Z\times S^{2b}$. Then $A_P$ is the perverse intersection complex associated with the restriction of the original coefficient system. If $w$ and $p$ are odd, the restricted tensor pairing $S_e$ agrees with the pairing induced by $Q$ on $A_P$, and
\begin{equation}\label{eq:literal-L-test}
m_v\left\langle(L_*\Pol([M']))_{2q},v\right\rangle=\sigma_Q(P,f^*\mathbb V_\R).
\end{equation}
\end{lemma}

\begin{proof}
By Lemma~\ref{lem:rational-sphere-test}, we may choose a map $F$ and a nonzero integer $m_v$ satisfying \eqref{eq:sphere-pullback}, with the chosen value regular on every normal-crossing stratum. By transversality, the manifold $P$ and the restrictions of all the boundary intersections are smooth. Their common framed normal bundle has complex rank $r$, with the complex structure induced by the oriented target sphere and its stable complex framing. Using Lemma~\ref{lem:transverse-IC}, we obtain an isomorphism between the shifted normal restriction and the intermediate extension of $f^*\mathbb V_\R$ on $P$. This is an isomorphism of the full normal-crossing models, including their original coefficients and local links.

When $w$ and $p$ are odd, we use Lemma~\ref{lem:odd-pairing} to compare the ambient pairing with the tensor pairing induced by $Q$, and Lemma~\ref{lem:transverse-IC} to compare its restriction $S_e$ with the pairing on $A_P$. Both comparisons are isometries. By the pairing definition of the $L$-class and its agreement with the self-duality definition \cite[Remark~3.24 and Theorem~3.26]{AMS25}, the signature of $S_e$ is the evaluation of $L_*\Pol([M'])$ on the framed fiber. If the evaluation is instead expressed using $\alpha_F$, the factor $(-1)^r$ comes from \eqref{eq:framed-pairing-sign}. The desired equality \eqref{eq:literal-L-test} now follows from \eqref{eq:sphere-pullback}.
\end{proof}

\begin{proposition}\label{prop:odd-high}
Suppose that $w$ is odd. Then $\Delta_Z([M'])_{2q}=0$ for every $q$ with $p=n-q\geq3$. The remaining components with even $p$ vanish for both transformations separately.
\end{proposition}

\begin{proof}
For even $p$, the assertion follows from Lemma~\ref{lem:parity}. For odd $p\geq3$, take any $v\in H^{2q}(Z;\Q)$ and choose the framed fiber as in Lemma~\ref{lem:framed-detection}. By \eqref{eq:literal-L-test}, the signature $\sigma_Q(P,f^*\mathbb V_\R)$ equals $m_v\langle (L_*\Pol([M']))_{2q},v\rangle$. Here we use the restricted tensor pairing $S_e$ with the normalization in \eqref{eq:framed-pairing-sign}. On the other hand, by Proposition~\ref{prop:hodge-signature-test}, the same signature equals $m_v\langle\MHT_{1,2q}([M']),v\rangle$. Since $m_v\ne0$ and the rational Kronecker pairing on the compact smooth manifold $Z$ is nondegenerate, the two components agree.
\end{proof}


\subsection{Completion in the remaining degrees and even weights}

For odd $w$, it remains to treat the case $p=n-q=1$. We deduce this case from Proposition~\ref{prop:odd-high} by taking the product with $\mathbb P^2$ and using Lemma~\ref{lem:point-module}.

\begin{lemma}\label{lem:projective-plane}
Suppose that $w$ is odd. If $n\geq1$, then $\Delta_Z([M'])_{2n-2}=0$. Consequently, $\Delta_Z([M'])=0$ in every degree for odd $w$.
\end{lemma}

\begin{proof}
Put $X=Z\times\mathbb P^2$, $D_X=D\times\mathbb P^2$, and $\mathbb V_X=\mathbb V\boxtimes\Q_{\mathbb P^2}$, with projection $\pi:X\to Z$. The variation $\mathbb V_X$ has the same odd weight and boundary monodromies as $\mathbb V$, and its intermediate-extension complex is $M'_X=M'\boxtimes\Q_{\mathbb P^2}^H$. Since $\dim_\C X=n+2$, the value $q=n-1$ corresponds to $p=3$ on $X$. By Proposition~\ref{prop:odd-high}, we have $\Delta_X([M'_X])_{2n-2}=0$.

The derived direct image is $R\pi_*M'_X=M'\otimes R\Gamma(\mathbb P^2,\Q^H)$. Since all three cohomology groups of $R\Gamma(\mathbb P^2,\Q^H)$ occur in even degrees, its class at a point is $[\Q]+[\Q(-1)]+[\Q(-2)]$. Its Hodge character is therefore $1-1+1=1$. By proper covariance and Lemma~\ref{lem:point-module}, we obtain
\[
\pi_*\Delta_X([M'_X])=\Delta_Z\bigl([M']\,[R\Gamma(\mathbb P^2,\Q^H)]\bigr)=\Delta_Z([M']).
\]
Since proper pushforward in homology preserves degree, we obtain the vanishing of the remaining component $\Delta_Z([M'])_{2n-2}$. For $n=0$, the comparison follows from the point identity of \cite[Corollary~4.5]{AMS25}. All other degrees are covered by Proposition~\ref{prop:odd-high} and Lemma~\ref{lem:parity}.
\end{proof}

To pass to even coefficient weights, we fix once and for all a smooth projective family with a nonzero twisted Hodge character.

\begin{lemma}\label{lem:Kodaira}
There exists a smooth projective morphism $h:T\to B$ of connected smooth projective varieties, where $T$ is a surface and $B$ is a curve, such that the fibers are smooth connected curves and $\sigma(T)=48$. Let $K=R^1h_*\Q$ be the polarized rational variation of weight one and put $N_B=K^H[1]\in\MHM(B)$. Then
\begin{equation}\label{eq:Kodaira-scalar}
\chi_1\bigl([R\Gamma(B,N_B)]\bigr)=48.
\end{equation}
\end{lemma}

\begin{proof}
We use the double Kodaira fibration of Lee--L\"onne--Rollenske \cite[Proposition~2.3, Corollaries~3.9--3.10, Example~6.5 and Table~3]{LLR20} (see also \cite{CR09}). After the finite \'{e}tale base change in their construction, the triple cover defined using three graphs is a smooth connected fibration with base genus $10$, fiber genus $7$, $c_2(T)=216$ and $c_1(T)^2=576$. Locally, the branched covering has the form $(t,w)\mapsto(t,w^3)$, with projection to $t$, so both the total space and the fibers are smooth. By the ordinary signature formula, we have $\sigma(T)=(c_1(T)^2-2c_2(T))/3=48$.

By smooth projective base change, $K$ is a polarized variation of weight one on all of $B$. The Gauss--Manin class is
\[
[Rh_*\Q_T^H]=[\Q_B^H]-[K^H]+[\Q_B^H(-1)]\quad\text{in }K_0(D^b\MHM(B)).
\]
After taking derived global sections, the two constant terms cancel under $\chi_1$, since a Tate twist by $(-1)$ multiplies the character by $-1$. The shift $[1]$ in $N_B$ contributes the other minus sign. Consequently,
\[
\chi_1([R\Gamma(B,N_B)])=-\chi_1([R\Gamma(B,K^H)])=\chi_1([R\Gamma(T,\Q_T^H)])=\sigma(T),
\]
where the last equality follows from the smooth Hodge index theorem.
\end{proof}

The following is equivalent to Theorem~\ref{thm:B}.

\begin{theorem}\label{thm:SNC-final}
Let $Z$ be a smooth projective complex variety, $D$ a reduced SNC divisor, and $\mathbb V$ an admissible polarized rational variation of any integer weight with quasi-unipotent boundary monodromy. Put $M'=j_{!*}(\mathbb V^H[\dim Z])[-\dim Z]$. Then
\[
\MHT_{1,*}([M'])=L_*\Pol([M'])
\]
in all rational homology degrees.
\end{theorem}

\begin{proof}
By Lemma~\ref{lem:projective-plane}, the equality holds for every odd coefficient weight. Suppose now that $w$ is even, and consider the morphism $h:T\to B$ and the objects $K,N_B$ of Lemma~\ref{lem:Kodaira}. Put $X=Z\times B$, $D_X=D\times B$, and $\mathbb V_X=\mathbb V\boxtimes K$ on $(Z\setminus D)\times B$. The variation $\mathbb V_X$ has odd weight $w+1$, with the same quasi-unipotent boundary logarithms in the $Z$ directions. Its intermediate extension satisfies
\begin{equation}\label{eq:external-IC}
M_X=(j\times\id_B)_{!*}(\mathbb V_X^H[n+1])\simeq M\boxtimes N_B.
\end{equation}
Indeed, exterior product with a smooth Hodge module is exact for the perverse heart and commutes with the perverse image of $j_!\to j_*$. We check this on the underlying rational perverse sheaves by local trivialization along $B$, and the corresponding equality for Hodge modules follows from faithful exact realization. The weight is $(n+w)+2=(n+1)+(w+1)$, as required.

Let $\pi:X\to Z$ be the projection. By the odd-weight case, we have $\Delta_X([M_X])=0$. Using the compatibility of exterior products with proper pushforward, we obtain $R\pi_*M_X=M\otimes R\Gamma(B,N_B)$. Thus, combining Lemma~\ref{lem:point-module} with \eqref{eq:Kodaira-scalar}, we have
\[
0=\pi_*\Delta_X([M_X])=\Delta_Z\bigl([M]\,[R\Gamma(B,N_B)]\bigr)=48\,\Delta_Z([M]).
\]
Working over $\Q$, we conclude that $\Delta_Z([M])=0$. Since $[M']=(-1)^n[M]$, the desired equality follows. The zero-dimensional case follows from the point comparison. For disconnected varieties, we argue componentwise, and for sums of pure weights, we use additivity. Under a cohomological shift $[a]$, both transformations acquire the factor $(-1)^a$. By Lemma~\ref{lem:point-module}, a Tate twist $(t)$ introduces the factor $\chi_1(\Q(t))=(-1)^t$ in both transformations. This establishes the statement. 
\end{proof}


\subsection{Proof of Theorem~\ref{thm:A}}

Now we are ready to we prove the main theorem. We will proceed by induction on the dimension of supports. The reduction relies on standard results on pure Hodge modules, proper modifications, and localization. In this argument, we work with the full class of the boundary correction in the Grothendieck group of mixed Hodge modules.

\begin{lemma}\label{lem:projective-representative}
Let $Z$ be a reduced irreducible proper complex algebraic variety and let $M$ be a polarizable pure Hodge module with strict support $Z$. There exist a projective birational morphism $\pi:Y\to Z$ from a smooth projective variety $Y$ and a smooth dense open subset $U\subseteq Z$ such that $\pi$ is an isomorphism over $U$, $M|_U$ comes from a polarizable variation $\mathbb V$, and $(Y\setminus\pi^{-1}U)_{\mathrm{red}}$ is an SNC divisor.
\end{lemma}

\begin{proof}
By the classification of pure Hodge modules with strict support \cite[Theorem~3.21]{Saito90}, we may choose a smooth dense open subset $U$ on which $M$ comes from a polarizable variation. By Chow's lemma, there is a projective birational modification of $Z$ by a quasi-projective variety. Since $Z$ is proper over $\C$, this variety is also proper over $\C$ and hence projective. After shrinking $U$ if necessary, we may apply resolution and principalization in characteristic zero without modifying $U$, so that the reduced complement becomes an SNC divisor \cite{Wlo05,Stacks}. The resulting variety $Y$ is smooth and projective, with the same generic variation.
\end{proof}

\begin{proof}[Proof of Theorem~\ref{thm:A}]
We first prove that $\Delta_X(m)=0$ for every proper complex algebraic variety $X$ and every $m\in K_0(\MHM(X))$ by induction on the dimension of supports. The base case is a point, where both transformations equal $\chi_1$ \cite[Corollary~4.5]{AMS25}. Let $Z$ be an irreducible proper variety of dimension $n$ and $M$ a pure Hodge module with strict support $Z$. Choose $\pi:Y\to Z$ and $U$ as in Lemma~\ref{lem:projective-representative}. Write $j_Y:\pi^{-1}(U)\hookrightarrow Y$ for the open inclusion and $A=j_{Y,!*}(\mathbb V^H[n])$ for the corresponding Hodge module on $Y$. Put $B=(Z\setminus U)_{\mathrm{red}}$ with closed inclusion $i:B\hookrightarrow Z$, and set $K=R\pi_*A$. Since $K|_U$ and $M|_U$ coincide with the original Hodge module on $U$, localization for the open and closed inclusions yields
\begin{equation}\label{eq:boundary-correction}
\pi_*[A]=[M]+i_*\xi,\quad \xi=[i^*K]-[i^*M]\in K_0(\MHM(B)).
\end{equation}
Here the restrictions are derived, and $\xi$ includes the alternating classes of all their cohomology modules, with their weights and Tate twists. Its support has dimension less than $n$. Since both transformations commute with proper direct image \cite{Sch11,FPS25,AMS25}, applying their difference to \eqref{eq:boundary-correction} yields
\begin{equation}\label{eq:delta-induction}
\Delta_Z([M])=\pi_*\Delta_Y([A])-i_*\Delta_B(\xi).
\end{equation}
The first term of the right-hand side vanishes by Theorem~\ref{thm:SNC-final}, since $[A]=(-1)^n[A[-n]]$. The second term vanishes by the induction hypothesis. This proves the assertion for pure Hodge modules with strict support.

Every mixed Hodge module has a finite weight filtration, and each pure graded piece decomposes into finitely many summands with strict support. Each such summand is the direct image under a closed inclusion of a pure Hodge module with strict support on a reduced irreducible proper variety. A bounded complex contributes the alternating classes of its cohomology modules. Applying the preceding argument to the pure Hodge modules on these supports and using proper covariance and additivity, we conclude that $\Delta_T(m)=0$.

For the second assertion, suppose that $X$ is pure of dimension $n$ and apply the first assertion to $[\IC_X^H[-n]]$. The signed polarization realization of $\IC_X^H[-n]$ is the intersection complex with its canonical real pairing, in the conventions of \cite[Remarks~3.13 and 3.16]{AMS25}. Hence $L_*\Pol([\IC_X^H[-n]])=L_*(X)$, while by definition the Hodge side is $IT_{1,*}(X)$.

If $X$ has reduced irreducible components $X_a$ with inclusions $i_a:X_a\hookrightarrow X$, its intersection Hodge module is $\bigoplus_a(i_a)_*\IC_{X_a}^H$ with the orthogonal sum of the canonical pairings. Pure dimensionality gives a common shift $[-n]$. By proper covariance, we obtain the comparison on $X$ from that on its irreducible components. For a nonreduced variety, the constructions are those of its reduction, which has the same underlying analytic space and homology. For the empty variety, both classes vanish. This completes the proof.
\end{proof}


\appendix

\section{Holonomy comparison and homotopy transfer}

We keep using notations from \S\S\ref{subsec:normal-verdier}. 

\begin{lemma}\label{lem:holonomy-gluing}
Let $E\xrightarrow{c}F\xrightarrow{v}E$ be a coefficient diagram in one normal direction arising from a unipotent local system with logarithm $N=vc$ and real pairing $Q$. Put
\begin{equation}\label{eq:holonomy-polynomials}
h(N)=\frac{e^N-1}{N},\quad k(N)=\frac{e^N-1-N}{N^2},
\end{equation}
where the values at $N=0$ are $1$ and $1/2$, respectively. Then the comparison map from the logarithmic link to the holonomy link is $(1,h(N))$, and the correction to the pairing is the homotopy $K_N(x,y)=Q(x,k(N)y)$. These corrections extend to any number of normal directions and compose compatibly with subdivision of the normal circles and restriction to partial inversions.
\end{lemma}

\begin{proof}
Since $Nh(N)=e^N-1$ and $h(N)$ is invertible, $(1,h(N))$ is a chain isomorphism from $[E\xrightarrow{N}E]$ to $[E\xrightarrow{e^N-1}E]$. The holonomy pairing has off-diagonal entries $-Q(x,y)$ and $Q(x,e^Ny)$. Using $N^*=-N$ and the identities $h(-N)e^N=h(N)$ and $h(N)-1=Nk(N)$, we find that the pullback of the holonomy pairing differs from the logarithmic pairing by the Hom differential of $K_N$. The attaching homotopy changes by $\alpha^*K_N$, with the opposite sign on the mapping-fiber block.

The orientation is fixed by the integral formula
\[
Q(x,k(N)y)=\int_{0\leq u\leq v\leq1}Q(x,e^{(v-u)N}y)\,du\,dv.
\]
For constant sections, the formula follows by termwise integration. For forms with varying coefficients, we use covariant transport in the integrand. Applying Stokes' formula, we recover the holonomy evaluation from the two outer sides, the local product from the diagonal, and the differentials of the forms from the interior terms. We thus obtain the same Hom identity for the de Rham augmentation with its pairing.

Suppose that $f:A\to B$ and $g:B\to C$ are morphisms of complexes equipped with pairings, with homotopies $K_f$ and $K_g$ measuring the pullback of the target forms. The homotopy for the composite is
\begin{equation}\label{eq:paired-composition}
K_{gf}=K_f+f^*K_g.
\end{equation}
Its Hom differential is $(gf)^*q_C-q_A$, and the composition formula is associative. Iterating this formula on the full matrices of the pairings, we obtain the mixed attaching terms. For an interval of length $a$, put $h_a=(e^{aN}-1)/N$ and $k_a=(e^{aN}-1-aN)/N^2$. Then
\[
h_{a+b}=h_a+e^{aN}h_b,\quad k_{a+b}=k_a+k_b+h_ah_b.
\]
The second identity corresponds to partitioning the integration triangle into two smaller triangles and a rectangle. Compatibility with repeated subdivision follows from Fubini's theorem, and the assertion in all normal directions follows by taking ordered tensor products with their Koszul signs. Since the form and transport preserve the isotropic subdiagrams and their orthogonal quotients, the corrections vanish on the former and descend to the latter.
\end{proof}

Let $\mathcal P$ be the realization in Proposition~\ref{prop:paired-cube}, and put $t=p-r$ and $\mathcal X=\mathcal P[t]$. Write $i_C:C\to T$ and $j_C:T\setminus C\to T$ for the closed and open inclusions, respectively. We use the shifted models
\[
K=K_\varnothing[t]=i_C^*\mathcal X,\quad F=j_C^*\mathcal X,\quad L=\operatorname{Tot}_{\check C}(K_O:O\ne\varnothing)[t]=i_C^*Rj_{C*}F.
\]
Denote the restriction map by $\alpha:K\to L$ and put $Z=\fib(\alpha)$. From the localization triangle, we obtain $Z\simeq i_C^!\mathcal X$.

For the dual link, put
\[
L^{\mathbb D}=i_C^*Rj_{C*}\mathbb D_{T\setminus C}F.
\]
Using Verdier duality and the localization triangles, we obtain
\begin{equation}\label{eq:dual-link}
\mathbb D_CL\simeq i_C^!Rj_{C!}\mathbb D_{T\setminus C}F\simeq L^{\mathbb D}[-1].
\end{equation}
Dualizing the triangle $Z\to K\to L\to Z[1]$, we obtain
\begin{equation}\label{eq:dual-gluing-triangle}
\mathbb D_CL\to\mathbb D_CK\to\mathbb D_CZ\xrightarrow{\alpha^{\mathbb D}}\mathbb D_CL[1]\simeq L^{\mathbb D},
\end{equation}
where $\alpha^{\mathbb D}$ denotes the connecting morphism.

Write $\Phi:\mathcal X\to\mathbb D_T\mathcal X$ for the pairing on $\mathcal X$, and put
\[
\kappa=i_C^*\Phi:K\to\mathbb D_CZ,\quad
\ell=i_C^*Rj_{C*}(j_C^*\Phi):L\to L^{\mathbb D},\quad
\theta=i_C^!\Phi:Z\to\mathbb D_CK.
\]
By symmetry of $\Phi$, we have $\kappa=(\mathbb D_C\theta)\operatorname{can}_K$, where $\operatorname{can}_K:K\to\mathbb D_C\mathbb D_CK$ is the biduality map.

\begin{lemma}\label{lem:paired-transfer}
There is a chain homotopy equivalence, compatible with the pairings up to homotopy, between the coordinatewise realization of $\mathcal X$ and the complex
\begin{equation}\label{eq:deepest-pair}
Rj_{C*}F\oplus i_{C*}K\oplus i_{C*}L[-1],\quad
d=\begin{pmatrix}d&0&0\\0&d&0\\-\operatorname{res}&\alpha&-d\end{pmatrix}.
\end{equation}
After the one-circle holonomy augmentation, we transfer the full pairing to \eqref{eq:deepest-pair} by finite contractions on a common expansion. The resulting attaching homotopy $H:K\to L^{\mathbb D}[-1]$ satisfies
\[
\alpha^{\mathbb D}\kappa-\ell\alpha=dH+Hd.
\]
The higher comparison maps obtained in this way are compatible with composition and restriction to parameter faces of the same finite diagram.
\end{lemma}

\begin{proof}
By Verdier duality, we have $\mathbb D_Ci_C^*Rj_{C*}F\simeq i_C^!j_{C!}\mathbb D_{T\setminus C}F$. Applying $i_C^*$ to the localization triangle for $j_{C!}\mathbb D_{T\setminus C}F$, we find that the middle term vanishes, so the first term is $L^{\mathbb D}[-1]$. This proves \eqref{eq:dual-link}. Dualizing the triangle $Z\to K\xrightarrow{\alpha}L\to Z[1]$, we obtain \eqref{eq:dual-gluing-triangle}, with the sign determined by the displayed fiber differential. In particular, the ordinary dual of $\alpha$ is the first map $\mathbb D_CL\to\mathbb D_CK$, whereas $\alpha^{\mathbb D}$ has source $\mathbb D_CZ$ and target $L^{\mathbb D}$.

We start with the iterated fibers of \eqref{eq:elementary-fiber} and their pairings in \eqref{eq:elementary-adjoint}--\eqref{eq:one-costalk}. In flat circle frames, write $K_i=[E\xrightarrow{c_i}F]$, $B_i=[E\xrightarrow{N_i}E]$, and let $B_i^g$ be the equally shifted cochains of the given local system on a circle with one vertex and one edge. Its differential is $e^{N_i}-1$. By Lemma~\ref{lem:holonomy-gluing}, the comparison map is $u_i=(1,h(N_i)):B_i\to B_i^g$. For $a_i=(1,v_i):K_i\to B_i$, the geometric attaching map is $u_ia_i$, whose edge component is $h(N_i)v_i$. These formulas act on the coefficients in every remaining direction.

For two normal directions, the link is $\fib(K_{\{1\}}\oplus K_{\{2\}}\to K_{\{1,2\}})$, with edge differential given by the second restriction minus the first. For any number of normal directions, put
\[
U_{O,S}=\prod_{i\in O\cap S}h(N_i)\big|_{M_{S\setminus O}}
\]
on the summand indexed by $e_S$. When inverting $i$, we use the identity if $i\notin S$ and $h(N_i)v_i$ if $i\in S$. Thus the two maps from the closed term to the intersection on $e_{\{1,2\}}$ are both $h(N_1)h(N_2)v_1v_2$ and cancel in the augmented edge differential. Every edge square commutes because the other factors intertwine the inclusion. The internal differentials commute with $U$ since $h(N_i)N_i=e^{N_i}-1$ in an inverted direction. Hence $U$ is an isomorphism of the entire augmented Boolean diagram, including its \v{C}ech signs.

The sections of the realization in one normal direction over the whole disk are
\[
W_i=\fib\bigl(\partial_i:B_i^g\oplus K_i\to B_i^g\bigr),\quad
\partial_i(b,x)=-b+u_ia_ix.
\]
Restriction to the puncture is the projection onto $b$. Thus the maps $s_i(x)=(u_ia_ix,x,0)$ and $u_i$ define a strictly commuting comparison between $K_i\to B_i$ and $W_i\to B_i^g$, and the closed quotient is $\fib(-1_{B_i^g})$. On a polygon with $m$ equal edges, the punctured comparison repeats the vertex and sends $y$ to the constant edge $h_{1/m}(N_i)y$. For the differential $e^{N_i/m}x_j-x_{j+1}$, decompose the sequences into their constant and mean-zero parts. On the latter, $1-s$ is invertible, where $s$ is the cyclic shift. Hence $e^{N_i/m}-s$ has an inverse expressed as a finite series in the nilpotent $e^{N_i/m}-1$. Using this inverse, we contract the complement equivariantly under rotation. On constant sequences, $h_{1/m}(N_i)$ is invertible. All contractions use scalar inverses and polynomials in the nilpotents.

For the coordinate open indexed by $O$, apply the puncture construction in the directions in $O$ and the whole-disk construction in the remaining directions. In one disk, the sections of the open direct image are the sections over the punctured disk, while those of the closed direct image are the closed coefficients. Derived sections in successive product variables compose and preserve the displayed fibers, with the other variables still treated as sheaf variables. By induction, we obtain a comparison of all coordinate-open sections and restriction maps with the augmented $K_O$ diagram. Apply the same induction to both inputs of the pairing. At each step, use the homotopy $K_{N_i}$ of Lemma~\ref{lem:holonomy-gluing} and its pullback along $a_i$, with the fiber sign. The operators intertwine the remaining arrows, whose adjoints are given by \eqref{eq:elementary-adjoint}. Hence the calculation applies to the preceding fiber matrices, including their off-diagonal entries. Using \eqref{eq:paired-composition}, we compare the full iterated pairings and obtain every attaching face by restriction. For subdivided edges, we use the same integration triangles.

For nontrivial normal line bundles, we work with angular forms on the circle bundles. After realizing the angles in $V\subseteq O$, the connection is $\nabla_V=\pi^*\nabla-\sum_{i\in V}\eta_iN_i$, with square $\sum_{i\notin V}\Omega_iN_i$. The remaining internal differential is $d_{\overline V}-\sum_{i\notin V}\Omega_iJ_i$. Thus the total differential squares to zero at every step. For $r$ punctured directions, the map $\omega e_S\mapsto(-1)^{ru+(r+1)|S|}\omega\wedge\eta_S$, for a basic $u$-form $\omega$, compares the logarithmic model with invariant angular forms shifted by $[r]$. Under this isomorphism, the differential $(-1)^rD$ consists of the base differential, exterior multiplication by $N_i$, and $-\Omega_iJ_i$. Apply this comparison in each punctured variable, with the remaining complexes as coefficients. To contract all angular forms onto the invariant ones, denote by $R_t$ the rotation through $t$ turns and by $X$ its infinitesimal generator, and put
\[
P=\int_0^1R_t^*\,dt,\quad G=\int_0^1(t-1/2)R_t^*\,dt.
\]
Rotations act in the pulled-back coefficient frame. For the unshifted differential, we obtain $\mathcal L_XG=1-P$ and $GP=PG=0$ by integration by parts, and $[D,\iota_X]=\mathcal L_X-N_i$ by the covariant Cartan identity. If $N_i^m=0$, it follows that
\[
H_i=\iota_XG\sum_{j=0}^{m-1}(N_iG)^j,\quad DH_i+H_iD=1-P.
\]
Indeed, $(1-P-N_iG)\sum_j(N_iG)^j=1-P$. The shifted homotopy has the same shift sign as the differential, and these intrinsic operators commute in the graded sense with the remaining variables. Radial transport retracts the punctured disk onto its circle. With the displayed sign convention, the map $u_i$ is obtained by edge integration in the terminal frame, and the two-input integral is that of Lemma~\ref{lem:holonomy-gluing}. We thus obtain a single geometric augmentation on the circle bundle. For changes of frame, we use the same forms and the full gauge \eqref{eq:cartan-change}, and for restrictions to nonsaturated spatial opens, we use the common sheaf resolution. The construction therefore also applies when the normal line bundle has no polygon subbundle.

For the finite transfer, choose normalized cellular resolutions on a product chart with this geometric augmentation. For a strict diagram $X$ on their finite face poset, let $A=Rj_{C*}j_C^*X$ be the augmented cochains on open cofaces, with unit $\eta:X\to A$. Consider the map
\[
\theta:X\to Y=\fib(A\oplus i_{C*}X|_C\to i_{C*}A|_C),\quad
\theta(x)=(\eta x,x|_C,0),
\]
where the fiber arrow is $(-\operatorname{res},\eta|_C)$. On a closed simplex, the change of variable $a'=a-\eta x$ identifies the quotient with $\fib(-1_A)$. On an open simplex, the augmented coface resolution is contracted by prepending the initial simplex. These inclusions and the disk comparisons above are degreewise split with termwise contractible quotients. Resolve a quotient diagram $D'$ by the normalized bar construction, in which a chain $\sigma_0<\cdots<\sigma_k$ contributes $D'_{\sigma_0}[k]$ tensored with the linearized representable at $\sigma_k$. The signed internal differential $d$ and the local contraction $h$ satisfy $dh+hd=1$, while the bar differential $\delta$ lowers the chain length. Hence $S=1+\delta h$ has a finite inverse, $(d+\delta)S=Sd$, and $H=ShS^{-1}$ contracts the resolved quotient. Since appending the evaluation simplex contracts the bar augmentation, the transfer on resolved diagrams represents the original comparison. The same formula applies to the \v{C}ech totalization of the Boolean diagram, where $\delta$ raises its bounded \v{C}ech degree. For two opens, replace $h$ by $hdh$ if necessary so that $h^2=0$. Then $H=h-h\delta h$, whose second term maps the vertex terms to the intersection edge.

In a graded splitting of a resolved inclusion with quotient differential $d'$ and off-diagonal block $b$, the contraction is given by $p(x,u)=x-bHu$, $i(x)=(x,0)$ and $s(x,u)=(0,Hu)$. The contraction identities follow from $d_Xb+bd'=0$. To change the link model in the deepest fiber, denote the geometric restriction by $r_g:Rj_{C*}F\to i_{C*}L_g$, and write $i_L,p_L,h_L$ for the link contraction. Denote the closed comparison by $i_K$. By strictness of the augmentation, $\alpha_g i_K=i_L\alpha$. Use $p_Lr_g$ as the small restriction. The inclusion of fibers is
\[
i_{\mathrm{fib}}(a,k,l)=(a,i_Kk,i_Ll-h_Lr_ga).
\]
The chain-map identity for its third row follows from $1-i_Lp_L=dh_L+h_Ld$. The quotient consists of the contractible closed and link quotients with a triangular differential, so we may apply the same finite contraction. We thus obtain a common finite expansion with closed column $K_\varnothing$ and link column the augmented $K_O$. Apply the construction also to the dual diagram and restrict the full pairing matrix along these comparisons, including the closed-to-dual-intersection component. These formulas use the contraction data already constructed. Coefficient restriction and derived specialization commute with the finite projective formulas. For spatial restrictions, we use the same cochains and augmentations, and compare smaller resolutions by their augmentations and the transfer below.

If $\Phi_{\mathrm{exp}}$ is the pairing on the expanded complex, put $\Phi_{\mathrm{sm}}=\mathbb D(i)\Phi_{\mathrm{exp}}i$. Since $i$ is a homotopy equivalence, the transferred pairing is closed and perfect, and it carries the symmetric refinement. Express its target in terms of the dual recollement model
\[
Rj_{C*}\mathbb D_{T\setminus C}F\oplus i_{C*}\mathbb D_CZ\oplus i_{C*}L^{\mathbb D}[-1],
\]
with attaching map $\alpha^{\mathbb D}$. On the geometric coface resolutions of $X$ and $\mathbb D_TX$, we use a strict representative of the pairing from the projective bar source to obtain a commuting square of augmented restriction diagrams. Its closed and link components represent $i_C^*\Phi$ and $i_C^*Rj_{C*}(j_C^*\Phi)$, and the target arrow is determined by localization as in \eqref{eq:dual-gluing-triangle}. Changing to circle or fiber coordinates transports the entire square, including its homotopy entries. Write $a,a'$ for its attaching arrows and $f_K,f_L$ for the components, so that $a'f_K-f_La=\partial H_g$. The homotopy $H_g$ is zero in the natural square and becomes the transported off-diagonal entry after a change of model. Using primes for the target contractions, we write the transferred homotopy as
\[
H_{\rm sm}=p'_LH_gi_K-p'_La'h'_K f_Ki_K+p'_Lf_Lh_La i_K.
\]
From the two contraction identities, its Hom differential is $(p'_La'i'_K)(p'_Kf_Ki_K)-(p'_Lf_Li_L)(p_La i_K)$. The last term includes the intersection correction in the link contraction. Thus, from the $K$-column and the $L^{\mathbb D}[-1]$-row of the transferred pairing, we obtain $H$ satisfying $\alpha^{\mathbb D}\kappa-\ell\alpha=dH+Hd$.

For a composable string of maps $f_1,\ldots,f_k$ between expanded complexes, with contractions $(i_j,p_j,h_j)$, the transferred component of degree $1-k$ is
\[
F_k=(-1)^{k-1}p_kf_kh_{k-1}f_{k-1}\cdots h_1f_1i_0.
\]
In computing the Hom differential $\partial u=d_{\mathrm{target}}u-(-1)^{|u|}u\,d_{\mathrm{source}}$, the only contributions come from the $h_j$. Replacing $h_j$ by $1-i_jp_j$ in the displayed product has coefficient $(-1)^j$, since there are $k-1-j$ odd factors to its left. The identity term composes $f_{j+1}$ with $f_j$, whereas $i_jp_j$ splits the string into two shorter transferred maps. For $k=2$, we obtain $\partial F_2=F_1(f_2)F_1(f_1)-F_1(f_2f_1)$. Restricting the same contraction matrices to a normal or parameter face, we have
\[
\rho^*F_k(f_k,\ldots,f_1)=F_k(\rho^*f_k,\ldots,\rho^*f_1).
\]
On the common cubical expansion, a reordering acts by the Koszul permutation of the homogeneous factors. To transfer these permutations, we use the same $F_k$ on strings of them. We thus obtain the homotopies for the braid relations on the contracted models from their composition identities.
\end{proof}

We now use the preceding two lemmas to compare the logarithmic and cellular models on a subdivided normal circle.

For a single normal disk, consider the quivers $E\xrightarrow{c}F\xrightarrow{v}E$ and $E'\xrightarrow{c'}F'\xrightarrow{v'}E'$ with pairings $a,b$ satisfying \eqref{eq:elementary-adjoint}. Write $N=N_E=vc$, $N_F=cv$, $N'_E=v'c'$ and $N'_F=c'v'$.

Subdivide the normal circle into $m\geq3$ edges, choosing $m$ divisible by the order of the root action. Put $\delta=1/m$, $T=e^{\delta N}$ and $T'=e^{\delta N'_E}$. In the formulas below, $h_\delta(x)=(e^{\delta x}-1)/x$ is understood via its power series when evaluated on nilpotent endomorphisms. The differential on the cochains of the $m$-gon is
\begin{equation}\label{eq:polygon-differential}
(dx)_j=Tx_j-x_{j+1},\quad j\in\Z/m\Z,
\end{equation}
and the attaching map sends $x$ to $(x)_j$ on vertices and $f$ to $(h_\delta(N)vf)_j$ on edges. Since $h_\delta(N)vc=T-1$, the attaching map is a chain map.

\begin{lemma}\label{lem:polygon-model}
Under the comparison with the logarithmic link, the cellular pairing and its attaching homotopy are chain homotopic to the corresponding ones in Lemma~\ref{lem:holonomy-gluing}. These comparisons are compatible with subdivision, rotations by the root group, and puncturing, and agree on intersections for any number of normal directions.
\end{lemma}

\begin{proof}
The two components of the polygon trace, pairing a vertex with an edge of the opposite complex and an edge with a vertex, respectively, are
\[
-\sum_j a(x_{j+1},y_j),\quad \sum_j a(z_j,T'y_j).
\]
Using $a(Tx,T'y)=a(x,y)$, we see that the terms in the differential cancel by telescoping around the polygon. For the attaching term, put
\begin{equation}\label{eq:polygon-attaching}
b_m(f,g)=m\,b(f,h_\delta(N'_F)g).
\end{equation}
From the relations $v'N'_F=N'_Ev'$ and $c'N'_E=N'_Fc'$ we obtain
\[
v'h_\delta(N'_F)=h_\delta(N'_E)v',\quad c'h_\delta(N'_E)=h_\delta(N'_F)c'.
\]
Substituting these identities into \eqref{eq:elementary-adjoint} and using $h_\delta(-N'_F)e^{\delta N'_F}=h_\delta(N'_F)$, we find that the Hom differential of $b_m$ is the pullback of the polygon trace. With the fiber convention in \eqref{eq:elementary-fiber}, the off-diagonal entry is therefore $-b_m$.

The map from the logarithmic link to the polygon complex is $(x,y)\mapsto((x)_j,(h_\delta(N)y)_j)$. It commutes with the attaching maps. Using the circle contraction in Lemma~\ref{lem:paired-transfer}, we contract the mean-zero complement equivariantly under rotations. Integration along an edge is performed after transporting the integrand to its terminal vertex. As in Lemma~\ref{lem:holonomy-gluing}, we integrate the pairing over the corresponding triangle to obtain the homotopy with coefficient $k_\delta(N)=(e^{\delta N}-1-\delta N)/N^2$. From the three boundary terms we recover the two traces and the attaching term in \eqref{eq:polygon-attaching}.

Under subdivision, these triangles split into smaller triangles, and the homotopies compose according to \eqref{eq:paired-composition}. Root rotations preserve both the integrals and the given action on coefficients. Applying the construction successively in the normal directions and using Lemma~\ref{lem:paired-transfer}, we obtain compatibility on intersections.
\end{proof}


\end{document}